\documentclass[11pt,oneside,reqno]{article}
\usepackage[width=15.7cm,height=24cm,centering]{geometry}
\usepackage{amsmath,amsthm,amssymb,color,bm}
\usepackage[authoryear]{natbib}
\usepackage{booktabs}
\RequirePackage[colorlinks,citecolor=blue,urlcolor=blue,linkcolor=blue]{hyperref}
\hypersetup{bookmarksdepth=3,bookmarksopen=true,bookmarksopenlevel=1,
  pdftitle={Optimal widths of simultaneous confidence intervals for high-dimensional means},
  pdfauthor={Zi-Yao Su},
  pdfsubject={Gaussian critical values and minimax excess width under marginal moment bounds}}

\numberwithin{equation}{section}
\allowdisplaybreaks[4]
\theoremstyle{plain}
\newtheorem{theorem}{Theorem}[section]
\newtheorem{proposition}{Proposition}[section]
\newtheorem{lemma}{Lemma}[section]

\newtheorem{remark}{Remark}[section]

\theoremstyle{definition}

\makeatletter
\renewcommand\section{\@startsection {section}{1}{\z@}%
{-2.8ex \@plus -.8ex \@minus -.2ex}%
{1.0ex \@plus.2ex}%
{\center\small\sc\mathversion{bold}}}
\makeatother

\newcommand{\R}{\mathbb R}
\newcommand{\E}{\mathbb E}
\newcommand{\Prb}{\mathbb P}
\newcommand{\one}{\mathbf 1}
\newcommand{\eps}{\varepsilon}
\newcommand{\dd}{\,\mathrm d}
\newcommand{\cP}{\mathcal P_d(q,K)}
\newcommand{\rate}{\Delta_{n,d}}
\newcommand{\hR}{\widehat R}
\newcommand{\sn}[1]{\lVert #1\rVert_\infty}
\newcommand{\pp}{\partial}
\newcommand{\sgnmax}{\mathcal M}
\newcommand{\cI}{\mathcal I}
\newcommand{\cK}{\mathcal K}
\newcommand{\Uavg}{\mathsf U}
\newcommand{\Lavg}{\mathsf L}
\newcommand{\av}{\mathsf A}
\DeclareMathOperator{\Var}{Var}
\DeclareMathOperator{\Cov}{Cov}
\DeclareMathOperator{\Corr}{Corr}
\DeclareMathOperator{\diag}{diag}
\DeclareMathOperator{\tr}{tr}
\DeclareMathOperator{\Ent}{Ent}

\DeclareMathOperator{\med}{med}
\DeclareMathOperator{\rank}{rank}
\DeclareMathOperator{\Bern}{Bernoulli}
\renewcommand{\le}{\leqslant}
\renewcommand{\ge}{\geqslant}

\begin{document}

\title{Optimal widths of simultaneous confidence intervals\\for high-dimensional means}
\author{Zi-Yao Su}
\date{\it The Chinese University of Hong Kong}
\maketitle

\noindent{\bf Abstract:} Strong correlations can substantially reduce the width of simultaneous confidence intervals for $d$ means. We ask how much of this reduction can be achieved from $n$ independent observations when the covariance matrix is unknown and the observations need not be Gaussian.

Each population has its own Gaussian benchmark. In a Gaussian model with the same correlation matrix $R$, intervals extending $c_R$ standard errors on either side of each sample mean cover all $d$ means with probability $p$.

For example, suppose each coordinate has standardized fourth moment at most $K$, with $K>1$ fixed and known. We seek a single procedure that guarantees simultaneous coverage of at least $p$ for every sample size. Since the widths depend on the data, we also require that, for large $n$, all half-widths be at most $c_R+r$ standard errors with probability at least $1-1/n$. For $d\ge n$ and $\log d=o(n)$, we show that the smallest $r$ attainable uniformly over this class is of order
\[
\frac{(\log d)^{3/4}}{n^{1/4}}.
\]
Thus the excess width can vanish if and only if $\log d=o(n^{1/3})$. The threshold is unchanged if we require only that the percentage increase over $c_R$ vanish.

More generally, for fixed $q>2$ and a known bound $K>1$ on each standardized absolute $q$th moment, we determine the minimax rates for additive and relative excess widths. For $\log d=o(n)$, a single procedure attains both rates, even when $R$ is singular.

The key step is to compare actual and Gaussian coverage at a single critical value. We show that widening the intervals raises Gaussian coverage by enough to offset the possible loss in passing to the actual distribution.

\medskip



\section{Introduction}\label{sec:intro}

Suppose we measure 1,000 variables on each of $n$ independently sampled individuals. We want intervals that cover all 1,000 population means with probability at least 95\%. Assume for now that the sample means are jointly Gaussian with known standard errors.

The usual 95\% intervals extend about 1.96 standard errors on either side of each sample mean. If the estimation errors are identical when measured in standard errors, the intervals either all cover or all miss. Their simultaneous coverage is then 95\%. Under independence it drops to $0.95^{1000}$, which is virtually zero. To restore 95\% simultaneous coverage, we must increase the common half-width to about 4.05 standard errors.

By \citeauthor{Sidak}'s inequality \citeyearpar[Corollary~1]{Sidak}, this larger half-width suffices for any correlation matrix. In the first case it more than doubles the necessary width.

If we knew the correlations in this example, we could choose the common half-width to give exactly 95\% simultaneous coverage. We ask how closely we can approach this benchmark when both the variances and the correlations are unknown and the observations need not be Gaussian.

For $d$ variables with population correlation matrix $R$, consider the corresponding Gaussian model. The errors of the sample means, divided by their respective standard errors, form a vector $G_R\sim N(0,R)$. All $d$ intervals cover precisely when the largest absolute standardized error is at most the common half-width in standard error units. Our benchmark at confidence level $p\in(0,1)$ is therefore the Gaussian critical value $c_R$ defined by
\[
\Prb\left\{\max_{1\le j\le d}|G_{R,j}|\le c_R\right\}=p.
\]

Suppose, for example, that the standardized fourth moment of each variable is bounded by a known constant $K>1$. We require simultaneous coverage of at least $p$. We also require that, with probability tending to one, every half-width be at most $c_R+r_n$ standard errors for some $r_n\to0$. We show that a single procedure can meet both requirements uniformly over all such populations if and only if
\[
\log d=o(n^{1/3}).
\]

Consider now the percentage increase over $c_R$. In our example, adding 0.2 standard errors to the half-width makes the intervals about 10\% wider in the first case and only 5\% wider in the second. Under independence this percentage tends to zero as $d$ grows, since $c_R$ tends to infinity. We might therefore expect a vanishing relative excess width to be attainable in higher dimensions.

Yet the threshold is unchanged. The same procedure must work for populations in which $c_R$ stays bounded as $d$ grows. For these populations, a vanishing percentage of $c_R$ also vanishes in standard error units. Our lower bound holds for such populations even if we allow coverage to fall short of $p$ by an amount tending to zero.

To state the result more generally, suppose that the absolute $q$th moment of each standardized variable is bounded by $K$, where $q>2$ may be arbitrarily close to two. We impose this bound on each variable separately. A bound independent of $d$ on the same moment of the largest absolute standardized observation would exclude even independent standard normal variables as $d$ grows. We also consider $q=\infty$, by which we mean that the standardized variables are bounded in absolute value by $K$. Throughout, we allow arbitrary dependence among the variables measured on the same individual, including singular correlation matrices.

Our first result gives the sharp dimension threshold for each of these moment conditions. We require asymptotic simultaneous coverage of at least $p$ and, for every fixed $\eps>0$, a probability tending to one that all half-widths are at most $(1+\eps)c_R$ standard errors. Theorem~\ref{th:main} shows that both requirements can be met uniformly over the population class if and only if
\[
\log d=o(n^{\gamma_q}),\qquad
\gamma_q=\frac{q-2}{2q-2}\quad(2<q<\infty),
\qquad
\gamma_\infty=\frac12.
\]
The same condition characterizes the possibility of a vanishing additive excess width.

To prove necessity, we construct populations in which the measurements on each individual are nearly identical. Occasional deviations make one mean larger than the others. At the threshold, the data do not reliably reveal which mean is larger.

At the threshold $\log d\asymp n^{\gamma_q}$, a fixed number of extra standard errors nevertheless suffices. Our second result determines how rapidly the required excess width shrinks below this threshold and grows above it. To specify a rate, we also need to specify how often the intervals may exceed their target width. For example, suppose that we require simultaneous coverage of at least $p$ and allow a probability of at most $1/n$ that any half-width exceeds $c_R+r$ standard errors. For $d\ge n$ and $\log d=o(n)$, the smallest $r$ attainable uniformly over the class is of order
\[
\left(\frac{\log d}{n^{\gamma_q}}\right)^{1-1/q},
\]
where $1/\infty=0$. With the relative target $(1+r)c_R$, the optimal $r$ has the same order up to and including the threshold. When $\log d/n^{\gamma_q}\to\infty$, both allowances grow, but the relative one is smaller by a logarithmic factor.

Dividing the additive bound by $c_R$ cannot explain this logarithmic improvement. At the 95\% confidence level, for example, $c_R$ can remain below two no matter how many means we consider. Dividing by $c_R$ then improves the bound by at most a factor of two. We must therefore obtain a sharper additive bound for populations with small $c_R$. Such an improvement is impossible over the full class, where the additive rate is already optimal. We construct a single procedure that adapts to the unknown $c_R$ and attains both optimal rates.

At a given confidence level, $c_R$ depends on the population only through its correlation matrix $R$. A natural way to estimate it is to replace $R$ by the sample correlation matrix $\hR$. At the 95\% level, for example, we could draw vectors from $N(0,\hR)$, record the largest absolute coordinate of each draw and take the 95th percentile of the resulting maxima. For fixed $d$, joint asymptotic normality and consistent covariance estimation justify this approach \citep{HBW}.

When $d$ grows with $n$, accurate normal approximations for the individual sample means do not ensure an accurate approximation for the maximum. \citet{CCK13,CCK17} developed Gaussian and bootstrap approximations for maxima in growing dimensions. \citet{BCCK} used such approximations to control both simultaneous coverage and interval width.

Under the fourth moment condition, \citet[Theorem~5.1]{Free} show that their two-sided bootstrap test is asymptotically valid for $\log d=o(n^{1/9})$ in the absence of contamination. We retain the mean vectors that the test does not reject, with the convention in Remark~\ref{rem:moment-bounds} when an estimated standard deviation vanishes. In this range, simultaneous coverage tends to $p$ and the additive excess width tends to zero in probability. In Appendix~\ref{app:rectangle}, we combine results of \citet{Barrier} and \citet{Robust} to extend both conclusions to $\log d=o(n^{1/5})$.

The exponent $1/5$ is sharp for a related Gaussian approximation problem. For a one-sided maximum, \citet[Theorem~3.1]{Barrier} shows that $\log d=o(n^{1/5})$ is necessary in his model for approximating its distribution uniformly over the underlying populations and all thresholds. Thus, when $\log d\asymp n^{1/4}$, such a uniform approximation is impossible, yet simultaneous confidence intervals with vanishing excess width are still attainable.

The distinction between approximating an entire distribution and ensuring coverage at one prescribed level helps explain how we reach the exponent $1/3$. Suppose a small increase in half-width raises Gaussian coverage from 95\% to 96\%. We can then afford to lose one percentage point in passing to the actual distribution. The same increase in width, however, may yield a much smaller gain for another correlation matrix.

To see how we account for this, suppose for now that the variances and correlations are known and the standardized observations are bounded. Increasing the half-width by $u$ standard errors raises Gaussian coverage above $p$ by
\[
\Prb\left\{c_R<\max_{1\le j\le d}|G_{R,j}|\le c_R+u\right\}.
\]
We use this same probability to control the error in the comparison. Following \citet{GZ}, we pass gradually from the Gaussian vector to the standardized errors of the sample means, keeping the covariance matrix fixed. We allow the critical value to increase along the way, offsetting part of the loss in coverage. We bound the remaining loss by a fraction of the Gaussian probability above. A total increase of order $\log(2d)/\sqrt n$ standard errors suffices (Lemma~\ref{lem:sum}).

Estimating the correlations might appear to require a much larger adjustment. With 1,000 variables measured on just 100 individuals, the sample correlation matrix, whenever defined, has rank at most 99 even if $R$ is the identity. Some linear combinations of the measurements then have zero sample variance despite having positive population variance. Fortunately, we need only estimate a single quantile of the largest absolute Gaussian coordinate. By studying the fluctuations of this quantile directly, we show that estimating the correlations leaves the order of the required adjustment unchanged for $d\ge n$ and $\log d=o(\sqrt n)$ (Lemma~\ref{lem:emp}).

With only a finite moment bound, we must also account for extreme observations. In a sample of 100 individuals, changing a single measurement by ten standard deviations shifts the corresponding sample mean by one standard error. We limit this influence by clipping standardized observations to $[-A,A]$, replacing values outside this interval by the nearer endpoint. Raising $A$ reduces the bound on the clipping bias, which in standard error units is $K\sqrt n A^{1-q}$. The adjustment to the critical value, however, grows as $A\log(2d)/\sqrt n$. Taking $A=(n/\log(2d))^{1/q}$ balances the two terms and gives the optimal additive rate for $d\ge n$ and $\log d=o(n)$. To implement this choice, we first estimate location and scale by winsorizing each variable at empirical quantiles, following \citet{Robust}.

This calculation leaves room for improvement when the variables are strongly correlated. Imagine that we measure just ten variables and record each one 100 times. The factor $\log(2d)$ in the preceding adjustment increases from $\log(20)$ to $\log(2000)$, although repeating a variable cannot change the largest absolute estimation error.

To assess the fluctuations of the clipped averages while preserving these repetitions, we use random signs. We set the clipping thresholds on one part of the sample so that, given these thresholds, the remaining observations are independent. We assign each remaining individual an independent sign, equally likely to be $+1$ or $-1$, and multiply all of that individual's clipped measurements by this sign. The resulting averages fluctuate around zero, and the 100 copies of each variable still agree. We use the typical size of the largest absolute value of these averages to set the widths of additional intervals.

The clipping level that gives the best width bound depends on the unknown correlations. We therefore construct intervals at several clipping levels and include the intervals based on the full sample among the candidates. We choose the confidence levels so that, with probability at least $p$, all candidate intervals cover their respective means. This allows us to report the shortest interval for each mean.

The benefit extends to measurements that are close but not identical. When $c_R$ is small, only a limited number of standardized variables can be far apart from one another in mean square. In the proof, we group similar variables together and study the differences within each group. Their small variances allow us to exploit the logarithmic term in Bennett's inequality. The resulting sharper bound on the fluctuations lets us clip less and reduce the bias as well. This accounts for the logarithmic improvement in the excess width.

To see why these rates cannot be improved further, recall the populations in which one mean exceeds all the others. Write the two means as $a$ and $a+t$, and suppose that $t>0$ is known. If we knew $a$, we could cover every mean with the interval $[a,a+t]$, however difficult it might be to identify the coordinate with the larger mean. If we knew which coordinate had the larger mean, we could shift a confidence interval for $a$ by $t$ in that coordinate without increasing its length.

When both are unknown, suppose first that we report the same interval $[L,U]$ for every mean. Simultaneous coverage requires $a\in[L,U-t]$. The interval available to cover $a$ is therefore shorter by $t$, or empty. We show that if a procedure using different intervals could reliably avoid this loss, the interval with the largest midpoint would identify the coordinate with the larger mean. Combining this observation with a sharp bound on the width needed to cover $a$ alone yields the matching lower bounds.

Section~\ref{sec:results} presents our main results and compares them with earlier work. Section~\ref{sec:upper} constructs intervals attaining the optimal additive rate. Section~\ref{sec:adaptive} shows how to attain both optimal rates with a single procedure. Section~\ref{sec:lower} establishes the lower bounds.

All logarithms are natural. We write $u\lesssim v$ if $u\le Cv$ for some positive constant $C$, and $u\asymp v$ if both $u\lesssim v$ and $v\lesssim u$. Subscripts indicate dependence of the constants on particular parameters. Positive constants such as $c$ and $C$ may change from line to line.

\section{Main results}\label{sec:results}

Let $X_1,\ldots,X_n$ be independent observations from a common distribution $P$ on $\R^d$, where $d\ge2$. We seek simultaneous confidence intervals for the coordinates of the unknown mean vector $\mu=(\mu_1,\ldots,\mu_d)^\top$. The marginal variances $0<\sigma_j^2<\infty$ and the correlation matrix $R$ are also unknown. We allow arbitrary dependence among the coordinates of each $X_i$. In particular, $R$ may be singular.

To ensure that our moment conditions do not depend on the units of measurement, we state them in terms of the standardized observations
\[
Z_i=(Z_{i1},\ldots,Z_{id})^\top,\qquad
Z_{ij}=\frac{X_{ij}-\mu_j}{\sigma_j}.
\]
For $K>1$ and $2<q\le\infty$, let $\mathcal P=\mathcal P_d(q,K)$ consist of all such distributions satisfying
\[
\begin{cases}
\displaystyle\max_{j\le d}\E_P|Z_{ij}|^q\le K,
&2<q<\infty,\\[2mm]
\displaystyle\|Z_i\|_\infty\le K\quad P\text{-almost surely},
&q=\infty.
\end{cases}
\]
Here $\|x\|_\infty=\max_{j\le d}|x_j|$. For finite $q$, we impose no separate moment bound on $\|Z_i\|_\infty$. The confidence level $p=1-\alpha\in(0,1)$, the moment order $q$ and the bound $K$ are fixed and known.

A measurable procedure reports an interval $I_j$ for each $\mu_j$. Writing $I=\prod_{j=1}^d I_j$, simultaneous coverage is the event $\{\mu\in I\}$. We allow empty or unbounded intervals and denote the length of $I_j$ by $|I_j|$. To compare half-widths across coordinates, we measure each in units of the standard error $\sigma_j/\sqrt n$ of the corresponding sample mean. The largest standardized half-width is then
\[
W_P(I)=\max_{j\le d}\frac{\sqrt n\,|I_j|}{2\sigma_j}.
\]
We use the true standard errors to assess width, just as we use the true means to assess coverage.

For each $P\in\mathcal P$, we compare $W_P(I)$ with the Gaussian critical value associated with its correlation matrix $R$. For $G_R\sim N(0,R)$, write
\[
c_R(u)=Q_u(\|G_R\|_\infty),\qquad
0<u<1,\qquad c_R=c_R(p),
\]
where $Q_u(Y)=\inf\{t:\Prb(Y\le t)\ge u\}$. Since $\|G_R\|_\infty$ has no atoms even when $R$ is singular, this critical value gives exact simultaneous coverage $p$ in the Gaussian model of the Introduction. We use $c_R$ as the benchmark even when the corresponding Gaussian distribution lies outside $\mathcal P$, as it does for $q=\infty$.

The smallest possible value of $c_R$ is the two-sided critical value for a single mean,
\[
z_{\alpha/2}=\Phi^{-1}(1-\alpha/2)=\Phi^{-1}\left(\frac{1+p}{2}\right),
\]
where $\Phi$ is the standard normal distribution function. The subscript $\alpha/2$ denotes the upper tail probability.

To assess how well a procedure can adapt to the unknown $c_R$, we first consider what it could achieve if it were given an upper bound $s$ on $c_R$. We therefore introduce the classes
\[
\mathcal P(s)=\{P\in\mathcal P:c_R\le s\},
\qquad z_{\alpha/2}\le s\le\infty.
\]
In particular, $\mathcal P(\infty)=\mathcal P$.

Since the widths of the reported intervals may depend on the sample, we also specify how often they may exceed their target. For $0<\beta<1$, we require simultaneous coverage of at least $p$ and allow a probability of at most $\beta$ that any half-width exceeds $c_R+r$ standard errors. The minimax additive excess width is the infimum of all $r\ge0$ for which a single procedure meets both requirements throughout $\mathcal P(s)$,
\begin{equation}\label{eq:radius}
r^+_{n,d}(\beta;s)=
\inf\left\{r\ge0:\exists I,\quad
\begin{aligned}
&\inf_{P\in\mathcal P(s)}
\Prb_P(\mu\in I)\ge p,\\
&\sup_{P\in\mathcal P(s)}
\Prb_P\{W_P(I)>c_R+r\}\le\beta
\end{aligned}
\right\}.
\end{equation}
We define the minimax relative excess width $r^\times_{n,d}(\beta)$ over the full class by setting $s=\infty$ in \eqref{eq:radius} and replacing $c_R+r$ by $(1+r)c_R$.

Separate requirements on coverage and length also arise in the literature on confidence bands. \citet[Theorem~15]{GW} impose probability bounds on both quantities, and \citet[Section~1]{Band} studies quantiles of maximum length over subclasses. In \eqref{eq:radius}, the benchmark varies with the distribution. We therefore measure the excess over each population's own critical value before taking the supremum over the class.

The definition in \eqref{eq:radius} allows a different procedure for each pair $(s,\beta)$. Procedures may use independent randomization, which is included in the probabilities. We write $W_P$ for $W_P(I)$ when the procedure is clear. Unless otherwise specified, extrema over $P$ are taken over $\mathcal P$.

Two logarithms enter the general expression for the optimal excess width. The largest possible Gaussian critical value is of order $\sqrt{\log(2d)}$. The other logarithm also reflects the probability with which we require all $d$ widths to meet their targets. For example, it suffices to keep the probability of exceeding the target below $\beta/d$ for each coordinate. The corresponding logarithm, $\log(2d/\beta)$, is of order $\log(2nd)$ throughout the range of $\beta$ in Theorem~\ref{th:main}(ii). When $d\ge n$, the two logarithms are comparable. When $d$ is fixed, only the second grows with $n$.

We write $\rate$ for the optimal order of the additive excess width over the full class. To describe the corresponding rate over $\mathcal P(s)$, we introduce a function $\psi$ of the upper bound $s$. With $1/\infty=0$, define
\begin{equation}\label{eq:rates}
\begin{aligned}
\rate
&=\sqrt{\log(2d)}\left(\frac{\log(2nd)}{n}\right)^{1/2-1/q},\\[2mm]
\psi(s)
&=\frac{\rate}
{\{\log(e+\rate/s)\}^{1-1/q}},
\qquad \psi(\infty)=\rate.
\end{aligned}
\end{equation}

The ratio $\rate/s$ compares the additional width required over the full class with the upper bound on the Gaussian benchmark. As long as this ratio remains bounded, $\psi(s)$ and $\rate$ have the same order. If the ratio tends to infinity, the additional width allowed by the full-class rate is much larger than the Gaussian benchmark for every population in $\mathcal P(s)$. In this case $\psi(s)$ is smaller than $\rate$ by a logarithmic factor.

The rate $\rate$ tends to zero precisely when $\log d=o(n^{\gamma_q})$. Part (i) of the following theorem shows that this condition remains necessary even if we require only a vanishing relative excess width and impose the coverage requirement asymptotically. Part (ii) gives the optimal rates under the probability guarantees in \eqref{eq:radius} and its relative counterpart.

\newpage
\begin{theorem}\label{th:main}
\leavevmode\raisebox{1.1\baselineskip}[0pt][0pt]{\pdfbookmark[2]{Dimension thresholds and optimal excess width}{main}}\textup{(i)} \textbf{Dimension thresholds.}
Let $d=d_n\ge2$. There exists a sequence of procedures $I=I_{n,d}$ satisfying
\begin{equation}\label{eq:first}
\begin{aligned}
\liminf_{n\to\infty}\inf_P
\Prb_P(\mu\in I)&\ge p,\\
\sup_P\Prb_P\{W_P(I)>(1+\eps)c_R\}
&\longrightarrow0
\quad\text{for every }\eps>0
\end{aligned}
\end{equation}
if and only if
\begin{equation}\label{eq:threshold}
\log d=o(n^{\gamma_q}),\qquad
\gamma_q=
\begin{cases}
\displaystyle\frac{q-2}{2q-2},&2<q<\infty,\\[2mm]
\displaystyle\frac12,&q=\infty.
\end{cases}
\end{equation}

If $1+\eps$ in \eqref{eq:first} is replaced by some fixed $M<\infty$, the necessary and sufficient condition becomes $\log d=O(n^{\gamma_q})$, where $M$ may depend on the constant in this growth bound.

In fact, when $\log d/n^{\gamma_q}\to\infty$, even the largest attainable worst-case probability of covering all the means while meeting this relaxed width requirement tends to zero. More precisely, for every fixed $M<\infty$,
\begin{equation}\label{eq:far}
\frac{\log d}{n^{\gamma_q}}\longrightarrow\infty
\quad\Longrightarrow\quad
\sup_I\inf_P
\Prb_P\{\mu\in I,\ W_P(I)\le Mc_R\}
\longrightarrow0.
\end{equation}

\smallskip\noindent
\textup{(ii)} \textbf{Optimal excess width and adaptation.}
Suppose that $\log d=o(n)$. For all sufficiently large $n$, the following bounds hold uniformly over
\[
(2nd)^{-3}\le\beta\le n^{-1/2+1/q}.
\]

Over the full class $\mathcal P$, the minimax additive and relative excess widths satisfy
\begin{equation}\label{eq:global}
\begin{aligned}
r^+_{n,d}(\beta;\infty)&\asymp\rate,\\
r^\times_{n,d}(\beta)&\asymp
\frac{\rate}
{\{\log(e+\rate)\}^{1-1/q}}.
\end{aligned}
\end{equation}

More generally, for every fixed $s_0>z_{\alpha/2}$, the minimax additive excess width over $\mathcal P(s)$ satisfies
\begin{equation}\label{eq:localrate}
r^+_{n,d}(\beta;s)\asymp\psi(s)
\end{equation}
uniformly over the same range of $\beta$ and all $s_0\le s\le\infty$.

A single procedure, given neither $s$ nor $\beta$, attains all these rates up to constant factors. Specifically, there exists a procedure $I$ satisfying
\begin{equation}\label{eq:profile}
\begin{aligned}
\inf_P\Prb_P(\mu\in I)&\ge p,\\
\sup_P\Prb_P\{W_P(I)>c_R+C\psi(c_R)\}
&\le(2nd)^{-3}.
\end{aligned}
\end{equation}
The coverage guarantee holds for every $n\ge1$ and $d\ge2$. The width bound holds for all sufficiently large $n$ under $\log d=o(n)$.

The constants in \textup{(ii)} depend only on $p,q,K$, except that the lower bound constant in \eqref{eq:localrate} may also depend on $s_0$.

The necessity assertions in \textup{(i)}, including \eqref{eq:far}, and the lower bounds in \textup{(ii)} remain valid even for randomized procedures told that all marginal variances are one and that $R$ is positive definite. The correlations remain unknown.
\end{theorem}

The width guarantee in \eqref{eq:profile} has a simple consequence. Measured in standard errors, the allowance $C\psi(c_R)$ increases with $c_R$. Measured as a fraction of the Gaussian critical value, the allowance $C\psi(c_R)/c_R$ decreases with $c_R$. Thus the two allowances are largest at opposite ends of the range of $c_R$.

To describe this range, observe that $\|G_R\|_\infty\ge|G_{R,1}|$. For the upper bound, \citeauthor{Sidak}'s inequality \citeyearpar[Corollary~1]{Sidak} for symmetric rectangles shows that the critical value is largest under independence. Consequently,
\begin{equation}\label{eq:range}
\begin{aligned}
z_{\alpha/2}\le c_R
&\le\Phi^{-1}\left(\frac{1+p^{1/d}}2\right)\\
&\le\Phi^{-1}\left(1-\frac{1-p}{2d}\right)\\
&\lesssim_p\sqrt{\log(2d)},
\end{aligned}
\end{equation}
where the last two inequalities follow from the union bound and the standard normal tail bound. \citeauthor{Sidak}'s inequality extends to singular $R$ by continuity. The lower endpoint and the first upper bound are attainable even for $q=\infty$, by taking the coordinates to be identical or independent Rademacher random variables, respectively.

The behavior of the relative allowance suggests looking for a matching lower bound among populations with small $c_R$. At the 95\% confidence level, for example, it suffices to consider populations for which $z_{\alpha/2}\le c_R\le2$, where $z_{\alpha/2}\approx1.96$. On this class, a relative allowance $r$ amounts to at most $2r$ standard errors. Under the assumptions of Theorem~\ref{th:main}(ii), the additive lower bound in \eqref{eq:localrate} therefore requires $2r\gtrsim\psi(2)$. This already gives the order of the relative lower bound in \eqref{eq:global}.

More generally, the same argument works for any fixed $s>z_{\alpha/2}$, however close to $z_{\alpha/2}$, with a constant that may depend on $s$. At $s=z_{\alpha/2}$, however, all standardized coordinates agree up to signs. Indeed, two coordinates with absolute correlation strictly less than one would already require a larger Gaussian critical value. Remark~\ref{rem:boundary} shows how the problem at this endpoint reduces to inference for a single mean and why the lower bound in \eqref{eq:localrate} can fail.

The following proposition shows that two ingredients suffice to establish all the rates in Theorem~\ref{th:main}(ii). These are the adaptive upper bound in \eqref{eq:profile} and the additive lower bound in \eqref{eq:localrate}.

\begin{proposition}[Additive and relative excess widths]\label{prop:reduction}
For every $0<\beta<1$ and \mbox{$z_{\alpha/2}\le s<\infty$},
\[
\frac{r^+_{n,d}(\beta;s)}{s}
\le r^\times_{n,d}(\beta).
\]

Suppose further that $\log d=o(n)$ and that a procedure satisfies \eqref{eq:profile}. Then, for all sufficiently large $n$ and every $(2nd)^{-3}\le\beta<1$,
\[
\begin{aligned}
r^+_{n,d}(\beta;s)&\le C\psi(s),
&&z_{\alpha/2}\le s\le\infty,\\
r^\times_{n,d}(\beta)&\le C\frac{\psi(z_{\alpha/2})}{z_{\alpha/2}}.
\end{aligned}
\]

Together with the lower bound in \eqref{eq:localrate}, these inequalities imply \eqref{eq:global} and \eqref{eq:localrate} in the range of Theorem~\ref{th:main}(ii). The procedure in \eqref{eq:profile} also establishes both sufficiency assertions in Theorem~\ref{th:main}(i).
\end{proposition}

\begin{proof}
Suppose that a procedure satisfies the coverage and relative width requirements over $\mathcal P$ with relative allowance $r$. For every $P\in\mathcal P(s)$,
\[
(1+r)c_R=c_R+rc_R\le c_R+rs.
\]
The same procedure therefore satisfies the coverage and additive width requirements over $\mathcal P(s)$ with additive allowance $rs$. Taking the infimum over $r$ proves the first assertion.

For the upper bounds, we verify the two monotonicity properties of $\psi$ used above. Differentiating \eqref{eq:rates} gives, for $s>0$ and $x=\rate/s$,
\[
0<\frac{s\psi'(s)}{\psi(s)}
=\frac{(1-1/q)x}{(e+x)\log(e+x)}<1.
\]
It follows that $\psi(s)$ is increasing and $\psi(s)/s$ is decreasing.

Let $I$ be the procedure in \eqref{eq:profile}. For each $P\in\mathcal P(s)$, we have $z_{\alpha/2}\le c_R\le s$. Hence, with probability at least $1-(2nd)^{-3}$,
\[
\begin{aligned}
W_P-c_R
&\le C\psi(c_R)\\
&\le C\psi(s).
\end{aligned}
\]
For the relative excess width, the lower bound $c_R\ge z_{\alpha/2}$ gives, with the same probability for each $P\in\mathcal P$,
\[
\begin{aligned}
\frac{W_P-c_R}{c_R}
&\le C\frac{\psi(c_R)}{c_R}\\
&\le C\frac{\psi(z_{\alpha/2})}{z_{\alpha/2}}.
\end{aligned}
\]
Together with the coverage guarantee in \eqref{eq:profile}, these inequalities give the asserted upper bounds.

In the range of Theorem~\ref{th:main}(ii), the lower bound in \eqref{eq:localrate} now gives the matching additive rates, including the rate over the full class upon taking $s=\infty$.

For the relative lower bound, we cannot apply \eqref{eq:localrate} at $s=z_{\alpha/2}$. Taking $s_0=s=2z_{\alpha/2}$ instead and using the monotonicity of $\psi$, we obtain
\[
\begin{aligned}
r^\times_{n,d}(\beta)
&\ge\frac{r^+_{n,d}(\beta;2z_{\alpha/2})}{2z_{\alpha/2}}\\
&\gtrsim\frac{\psi(2z_{\alpha/2})}{2z_{\alpha/2}}\\
&\ge\frac12\frac{\psi(z_{\alpha/2})}{z_{\alpha/2}}.
\end{aligned}
\]
This matches the upper bound. Since $z_{\alpha/2}$ is a fixed positive constant,
\[
\frac{\psi(z_{\alpha/2})}{z_{\alpha/2}}
\asymp_p
\frac{\rate}{\{\log(e+\rate)\}^{1-1/q}},
\]
which proves \eqref{eq:global}.

It remains to derive the two sufficient conditions on the dimension. When $2d<n$, both $\log(2d)$ and $\log(2nd)$ are at most $2\log n$. When $2d\ge n$, we have $\log(2d)\le\log(2nd)\le2\log(2d)$. Since $\gamma_q(1-1/q)=1/2-1/q$, it follows from \eqref{eq:rates} that
\begin{equation}\label{eq:power}
\begin{aligned}
\rate
&\lesssim n^{-1/2+1/q}(\log n)^{1-1/q}=o(1),
&&2d<n,\\[2mm]
\rate
&\asymp n^{-1/2+1/q}(\log d)^{1-1/q}\\
&=\left(\frac{\log d}{n^{\gamma_q}}\right)^{1-1/q},
&&2d\ge n.
\end{aligned}
\end{equation}

Both dimension conditions in Theorem~\ref{th:main}(i) imply $\log d=o(n)$. Since $\psi(c_R)\le\rate$ and $c_R\ge z_{\alpha/2}$, \eqref{eq:profile} gives, for all sufficiently large $n$,
\[
\sup_P\Prb_P
\left\{
\frac{W_P(I)}{c_R}>
1+C\frac{\rate}{z_{\alpha/2}}
\right\}
\le(2nd)^{-3}.
\]
By \eqref{eq:power}, the factor $1+C\rate/z_{\alpha/2}$ tends to one if $\log d=o(n^{\gamma_q})$ and remains bounded if $\log d=O(n^{\gamma_q})$. Together with the coverage guarantee in \eqref{eq:profile}, this proves both sufficiency assertions. Section~\ref{sec:lower} establishes necessity.
\end{proof}

The distinction between the sample sizes covered by the two guarantees in \eqref{eq:profile} is important. For very small samples, the procedure may return $\R^d$. Some allowance for unbounded intervals is unavoidable when the variances are unknown. For example, with four observations, any procedure guaranteeing 95\% simultaneous coverage throughout $\mathcal P$ must, for some $P\in\mathcal P$, report at least one unbounded interval with probability at least 20\% (Remark~\ref{rem:boundary}).

Our construction uses exact conditional Gaussian quantiles and theoretical constants that have yet to be calibrated for numerical use.

\begin{remark}[Coverage and width of bootstrap intervals]\label{rem:moment-bounds}
Even when the widths of a collection of intervals are already close to the Gaussian benchmark, obtaining a finite-sample coverage guarantee may require further analysis. Consider the intervals $J=\prod_{j=1}^d J_j$ obtained by inverting the two-sided bootstrap test of \citet{Free} without contamination. If any estimated standard deviation vanishes, we set $J=\R^d$. In the dimension range of their Theorem~5.1(1), the probability of this event tends uniformly to zero (Appendix~\ref{app:rectangle}). Since the rejection probability at the true mean vector converges uniformly to $1-p$, simultaneous coverage tends to $p$.

When all estimated standard deviations $\widehat\sigma_j$ are positive, the intervals are centered at the coordinatewise winsorized means $\widehat\mu_j$. With $\hR$ denoting the estimated correlation matrix, the largest standardized half-width is
\[
W_P(J)=c_{\hR}
\max_{1\le j\le d}\frac{\widehat\sigma_j}{\sigma_j}.
\]
Thus, to determine how close the width is to $c_R$, it suffices to control the errors in estimating the standard deviations and the Gaussian critical value. Coverage also depends on the distribution of the errors in the interval centers.

Consider the case of bounded standardized fourth moments. In Proposition~\ref{prop:rect}, we extend the asymptotic coverage guarantee for these same intervals to $\log d=o(n^{1/5})$ and establish a width bound in this range. Specifically,
\[
\begin{aligned}
\sup_{P\in\mathcal P}
\Prb_P\{|W_P(J)-c_R|>C\rate\}
&\le(2nd)^{-3},\\
\sup_{P\in\mathcal P}
\left|\Prb_P(\mu\in J)-p\right|
&=o(1),
\end{aligned}
\]
where the first inequality holds for all sufficiently large $n$. The first bound already meets the width requirement in \eqref{eq:radius} at the optimal rate over the full class. The second allows the coverage probability to approach $p$ from below.

To guarantee coverage of at least $p$ for every sample size, we also study a modification of these intervals in Appendix~\ref{app:rectangle}. We increase the critical value to account for errors in Gaussian approximation and covariance estimation. For $d\ge n$ in the same dimension range, the resulting upper bound on the additive excess width is of order
\[
\frac{(\log d)^{5/4}}{n^{1/4}}
\asymp\sqrt{\log d}\,\rate.
\]

The procedure in Theorem~\ref{th:main} guarantees coverage of at least $p$ for every sample size while retaining the optimal order
\[
\rate\asymp
\frac{(\log d)^{3/4}}{n^{1/4}}
\]
for the additive excess width. Both procedures have the same upper bound $(2nd)^{-3}$ on the probability of exceeding their respective target widths for all sufficiently large $n$. Moreover, the procedure in Theorem~\ref{th:main} achieves vanishing excess width throughout the larger range $\log d=o(n^{1/3})$.

The factor $\sqrt{\log d}$ measures the difference between the two width bounds. Our comparison leaves open whether the bootstrap intervals themselves require an adjustment of this magnitude. Appendix~\ref{app:rectangle} also treats other moment orders and compares several Gaussian multiplier procedures.
\end{remark}

\begin{remark}[From coverage error to interval width]\label{rem:prob-to-width}
To see where the factor $\sqrt{\log d}$ in Remark~\ref{rem:moment-bounds} comes from, continue to suppose that $q=4$, $d\ge n$ and $\log d=o(n^{1/5})$. In Appendix~\ref{app:rectangle}, covariance estimation contributes only a term of order $\rate$ to the width bound. We can therefore isolate the source of the larger term by treating the covariance matrix as known.

{\interlinepenalty=10000\postdisplaypenalty=10000 Let
\[
T=\max_{j\le d}
\frac{\sqrt n\,|\widehat\mu_j-\mu_j|}{\sigma_j}
\]
be the largest absolute error of the winsorized means in standard error units, and write $M_R=\|G_R\|_\infty$. The Gaussian approximation used in Appendix~\ref{app:rectangle}, obtained from \citet[Theorem~B.1]{Barrier}, gives
\[
\sup_{t\in\R}
\left|\Prb_P(T\le t)-\Prb(M_R\le t)\right|
\le\eps,
\]
where
\[
\begin{aligned}
\eps
&=C\log(2nd)\left(\frac{\log(2nd)}{n}\right)^{1/4}\\
&=C\frac{\log(2nd)}{\sqrt{\log(2d)}}\rate\\
&\asymp\sqrt{\log(2d)}\,\rate.
\end{aligned}
\]
The factor $\sqrt{\log(2d)}$ is already present in the probability bound. Whether it persists in the width adjustment depends on the distribution of the Gaussian maximum near its critical value.\par}

Since $\eps=o(1)$, we may use the critical value $c_R(p+\eps)$ to ensure coverage of at least $p$ for sufficiently large $n$. The additional half-width
\[
c_R(p+\eps)-c_R
\]
is the length of the interval immediately to the right of $c_R$ that contains probability $\eps$ under the distribution of $M_R$.

Consider first independent Gaussian coordinates. A single coordinate exceeds $c_{I_d}$ in absolute value with probability $1-p^{1/d}$, which is of order $1/d$. At this threshold, the standard normal density is of order $\sqrt{\log(2d)}/d$. Any of the $d$ coordinates can attain the maximum, and the probability that all the others lie within the threshold is $p^{1-1/d}$. Consequently, the density of $M_{I_d}$ is of order $\sqrt{\log(2d)}$ at its $p$-quantile. The same estimate holds at quantiles with levels in a fixed neighborhood of $p$. Thus
\[
c_{I_d}(p+\eps)-c_{I_d}
\asymp_p\frac{\eps}{\sqrt{\log(2d)}}
\asymp\rate.
\]
The concentration of the maximum near its critical value cancels the factor $\sqrt{\log(2d)}$ in the probability bound.

{\interlinepenalty=10000\postdisplaypenalty=10000 Now suppose that all coordinates share a common random component. Following \citet[Example~1.2]{He}, let
\[
G_{R,j}=\frac{g_0+g_j}{\sqrt2},
\qquad 1\le j\le d,
\]
where $g_0,g_1,\ldots,g_d$ are independent standard normal random variables. All pairwise correlations are $1/2$.\par\nopagebreak[4]

Conditional on $g_1,\ldots,g_d$, the event $M_R\le t$ requires the single random variable $g_0$ to lie in the interval
\[
-\sqrt2t-\min_{j\le d}g_j
\le g_0\le
\sqrt2t-\max_{j\le d}g_j.
\]
Increasing $t$ by $u$ moves each endpoint outwards by $\sqrt2u$, regardless of the number of coordinates. The length of the interval therefore increases by at most $2\sqrt2u$, even if the interval was initially empty. Since the standard normal density is bounded by $1/\sqrt{2\pi}$,
\[
\Prb(t<M_R\le t+u)
\le\frac{2u}{\sqrt\pi}.
\]
Together with \eqref{eq:increment}, which gives a matching lower bound at $t=c_R$ for small $u$, this yields
\[
c_R(p+\eps)-c_R
\asymp_p\eps
\asymp\sqrt{\log(2d)}\,\rate.
\]\par}

Thus the same bound on the Gaussian approximation error leads to increases in the critical value that differ by a factor of order $\sqrt{\log(2d)}$. The actual approximation error may be considerably smaller than this bound.

In the proof of Lemma~\ref{lem:sum}, we control the remaining error in the Gaussian comparison by a fraction of the probability gained as we increase the critical value. When a given increase in width adds little Gaussian probability, as in the second example, the resulting error bound is correspondingly smaller. Section~\ref{sec:upper} applies this comparison to clipped averages and obtains an additive excess width of order $\rate$ uniformly over all correlation matrices, even when the variances and correlations are unknown.
\end{remark}

\section{An additive bound using all observations}\label{sec:upper}

The Gaussian critical value $c_R$ in Remark~\ref{rem:prob-to-width} depends on the unknown correlations. To turn it into a half-width for coordinate $j$, we also need the standard error $\sigma_j/\sqrt n$. We estimate both quantities from the same observations that determine the centers of the intervals.

Suppose first that $\sn{Z_i}\le K$ and that we center each interval at the sample mean $\bar X_j$. With half-widths $x\sigma_j/\sqrt n$, simultaneous coverage is the event
\[
 \max_{j\le d}\frac{\sqrt n\,|\bar X_j-\mu_j|}{\sigma_j}
 =\left\|\frac{1}{\sqrt n}\sum_{i=1}^n Z_i\right\|_\infty\le x .
\]
When we estimate the widths, some intervals may turn out too short. To allow for this possibility, we choose $x$ so that the fixed half-widths give coverage above $p$. The next lemma tells us how much to increase $x$ above $c_R$ and how much coverage we gain.

\begin{lemma}[Quantiles of a sum]\label{lem:sum}
Let $\xi_1,\ldots,\xi_N$ be independent centered vectors in $\R^d$ with $\sn{\xi_i}\le\delta$ almost surely and $\sum_i\E\xi_{ij}^2=1$ for every $j$. For $S=\sum_i\xi_i$ and $R=\Cov(S)$,
\begin{equation}\label{eq:sum}
 \begin{aligned}
 \Prb\{\sn S\le c_R+C_p\delta\log(2d)\}
 &\ge p+c_p\min\{\delta\log(2d),1\},\\
 \Prb\{\sn S\le c_R-C_p\delta\log(2d)\}
 &\le p-c_p\min\{\delta\log(2d),1\},
 \end{aligned}
\end{equation}
where $c_p,C_p>0$ depend only on $p$.
\end{lemma}

In the bounded case above, take $\xi_i=Z_i/\sqrt n$ and $\delta=K/\sqrt n$. At $x=c_R+C_pK\log(2d)/\sqrt n$, the first inequality in \eqref{eq:sum} gives coverage of at least $p+c/\sqrt n$. Replacing the fixed half-widths by estimated ones can lead to a loss of coverage only if some estimated half-width falls below $x\sigma_j/\sqrt n$. If this happens with probability at most $c/\sqrt n$, coverage is still at least $p$. No independence between the centers and the widths is needed.

We next bound the change in the critical value when we replace $R$ by a sample correlation matrix. A difficulty arises when two coordinates are nearly identical. The comparison bounds of \citet[Theorem~2.2]{LMas} and \citet[Proposition~5]{Geom} involve relative errors in the variances of pairwise sums and differences as well as in the marginal variances.

For example, let
\[
 X_{i1}=U_i,\qquad X_{i2}=U_i(1-2B_i),
\]
where the $U_i$ are independent Rademacher random variables and the $B_i$ are independent $\Bern(n^{-2})$ random variables, independent of the $U_i$. Both coordinates have unit variance, whereas
\[
 \Var(X_{i1}-X_{i2})=4\E B_i=\frac4{n^2}.
\]
With probability $(1-n^{-2})^n\to1$, all the $B_i$ vanish. The two columns then coincide, so the variance estimate for their difference is zero, with relative error one. Yet we can still estimate the Gaussian critical value accurately.

\begin{lemma}[Sample correlations]\label{lem:emp}
Under the assumptions of Lemma~\ref{lem:sum}, let
\[
 v_j=(\xi_{1j},\ldots,\xi_{Nj})^\top,\qquad
 v_j^\circ=v_j-N^{-1}(\one^\top v_j)\one ,
\]
where $\one$ is the vector of ones. We use $|v|$ for the Euclidean norm of a vector $v$. When all $v_j^\circ$ are nonzero, let $\hR$ be the Gram matrix of the unit vectors $v_j^\circ/|v_j^\circ|$. If $t\ge\log(2Nd)$ and $\delta\sqrt t\le c_p$, then with probability at least $1-e^{-5t}$ all $v_j^\circ$ are nonzero and
\begin{equation}\label{eq:emp}
 \begin{aligned}
 \max_j\left(\big||v_j^\circ|-1\big|+|v_j^\circ-v_j|\right)
 &\le C\delta\sqrt t,\\
 |c_{\hR}-c_R|&\le C_p\delta\sqrt{t\log(2d)} .
 \end{aligned}
\end{equation}
\end{lemma}

In the example, take $\xi_i=X_i/\sqrt n$, $\delta=1/\sqrt n$ and $t=\log(4n)$. Then, with probability tending to one,
\[
 |c_{\hR}-c_R|\le C_p\sqrt{\frac{\log(4n)}n}.
\]
More generally, the first bound in \eqref{eq:emp} controls the estimated scales and the effect of centering. The second controls the critical value directly, even if $\hR$ is singular.

Appendix~\ref{sec:emp} uses both sides of \eqref{eq:sum} to locate the estimated Gaussian critical value $c_{\hR}$ and prove Lemma~\ref{lem:emp}. Appendices~\ref{sec:sum}--\ref{sec:middle} prove Lemma~\ref{lem:sum}.

With only a finite moment bound, a single large observation can affect both the center of an interval and its width. We first limit its effect on the estimated scales and correlations by winsorizing each column at two empirical quantiles, following \citet[Section~3.1, (7)--(8)]{Robust}. This also gives preliminary estimates $m_j$ of the means.

The preliminary estimate $m_j$ of the mean need only locate a clipping interval for column $j$. An error small compared with $\sigma_j$ will suffice. For the center of the confidence interval, however, we must control the bias on the much finer scale of the standard error $\sigma_j/\sqrt n$. We therefore return to the original observations and clip them at a level chosen for this purpose.

To relate the errors of the preliminary estimates to \eqref{eq:rates}, write
\[
 \eta=\left(\frac{\log(2nd)}n\right)^{1/2-1/q},\qquad \rate=\sqrt{\log(2d)}\,\eta .
\]
The preliminary estimates will have errors of order $\eta$ in units of the population standard deviations. We use $\log(2nd)$ here because we want these bounds to hold in all columns with failure probability at most $(2nd)^{-3}$.

Write $[x\pm h]=[x-h,x+h]$ and let $[x]_J$ be the projection of $x$ onto a nonempty closed interval $J$. Fix a small $\kappa>0$ and a large $C_*>0$, both depending only on $p,q,K$. If $\log(2nd)>\kappa n$, we return $I^0(p)=\R^d$. Otherwise, for $q<\infty$, let
\[
 r=\lceil 2\log(2nd)\rceil,\qquad
 V_{ij}=[X_{ij}]_{[X_{(r+1)j},\,X_{(n-r)j}]} ,
\]
where $X_{(1)j}\le\cdots\le X_{(n)j}$ are the order statistics in column $j$. We take $\kappa$ small enough that $2r<n$ whenever $\log(2nd)\le\kappa n$. For $q=\infty$, we simply set $V_i=X_i$. The preliminary estimates are
\[
 m=\frac1n\sum_i V_i,\qquad
 \widehat\Sigma=\frac1n\sum_i(V_i-m)(V_i-m)^\top,\qquad
 \widehat\sigma_j=\widehat\Sigma_{jj}^{1/2}.
\]
If any $\widehat\sigma_j$ vanishes, we return $I^0(p)=\R^d$. Otherwise, let $\hR$ be the correlation matrix obtained from $\widehat\Sigma$.

For $q<\infty$, the balance between clipping bias and the adjustment in \eqref{eq:sum} described in the Introduction suggests $A=(n/\log(2d))^{1/q}$. We clip the original observations at a distance $A\widehat\sigma_j$ from $m_j$. With $\bar Y_j=n^{-1}\sum_iY_{ij}$, our intervals $I^0(p)=\prod_j I^0_j(p)$ are given by
\begin{equation}\label{eq:interval}
 \begin{aligned}
 Y_{ij}&=
 \begin{cases}
 [X_{ij}]_{[m_j\pm A\widehat\sigma_j]},&q<\infty,\\
 X_{ij},&q=\infty,
 \end{cases}\\
 I^0_j(p)&=\left[\bar Y_j\ \pm\
 \frac{\widehat\sigma_j}{\sqrt n}\{c_{\hR}+C_*\rate\}\right].
 \end{aligned}
\end{equation}
Here $c_{\hR}$ is the exact conditional Gaussian quantile. To see that it is well defined even for singular $\hR$, take the inner products of a standard Gaussian vector in $\R^n$, independent of the data, with the unit vectors
\[
 \left(\frac{V_{ij}-m_j}{\sqrt n\,\widehat\sigma_j}\right)_{i=1}^n,
 \qquad 1\le j\le d.
\]
Their Gram matrix is $\hR$, so the resulting vector has conditional distribution $N(0,\hR)$ \citep[Remark~2.2, (11)--(12)]{RobTest}. The conditional probability of $[-x,x]^d$ is measurable in the data by integration. Taking the infimum over rational $x\ge0$ at which this probability is at least $p$ gives a measurable $c_{\hR}$ \citep[Section~4.2]{Geom}.

\begin{proposition}[Bound on the additive excess width using the full sample]\label{prop:additive}
There exist constants $\kappa,C_*,C>0$ depending only on $p,q,K$ such that the rule $I^0(p)$ in \eqref{eq:interval} satisfies
\begin{equation}\label{eq:base}
 \begin{aligned}
 \inf_P\Prb_P(\mu\in I^0(p))&\ge p &&(n\ge1,\ d\ge2),\\
 \sup_P\Prb_P\{W_P(I^0(p))>c_R+C\rate\}
 &\le (2nd)^{-3} &&(\log(2nd)\le\kappa n).
 \end{aligned}
\end{equation}
\end{proposition}

\begin{proof}
Coverage is automatic for $\log(2nd)>\kappa n$. In the rest of the proof $\log(2nd)\le\kappa n$. Since $\log(2nd)\ge\log(4n)$, we may assume that $n$ is as large as needed by choosing $\kappa$ small enough.

We first analyze the average we would obtain by clipping at $\mu_j\pm A\sigma_j$. These endpoints are fixed, so the rows remain independent. In standardized units the clipped observations are
\[
 T_{ij}^{(A)}=[Z_{ij}]_{[-A,A]},\qquad
 s_{Aj}^2=\Var(T_{ij}^{(A)}),\qquad R_A=\Corr(T_i^{(A)}).
\]
For $q=\infty$ we take $A=K$, so $T_i^{(A)}=Z_i$. For a scalar random variable $Y$, write $\|Y\|_r=(\E|Y|^r)^{1/r}$ for $1\le r<\infty$, with $\|Y\|_\infty$ the essential supremum of $|Y|$.

Clipping affects both the mean and the Gaussian critical value. For the mean, the choice of $A$ gives, when $q<\infty$,
\begin{equation}\label{eq:fixed}
 \begin{aligned}
 \sqrt n\max_j|\E T_{ij}^{(A)}|
 &\le K\sqrt n A^{1-q}\\
 &= K A \log(2d)/\sqrt n\\
 &= K\sqrt{\log(2d)}\,(\log(2d)/n)^{1/2-1/q}\le K\rate .
 \end{aligned}
\end{equation}
For the critical value, we compare the standardized coordinates before and after clipping. For finite $q$,
\[
 \|T_{ij}^{(A)}-Z_{ij}\|_2
 \le K^{1/2}A^{1-q/2}\lesssim\eta .
\]
The left side is zero for $q=\infty$. Centering is a contraction in $L^2$, so $|s_{Aj}-1|\lesssim\eta$ and $s_{Aj}\ge1/2$ for small $\kappa$. In particular,
\[
 \left\|\frac{T_{ij}^{(A)}-\E T_{ij}^{(A)}}{s_{Aj}}-Z_{ij}\right\|_2
 \le |s_{Aj}-1|+\|T_{ij}^{(A)}-Z_{ij}\|_2\lesssim\eta .
\]
The two families of unit vectors in this display have Gram matrices $R_A$ and $R$. Applying \eqref{eq:lip} in their joint $L^2$ span, with the distance between corresponding vectors at most $C\eta\le1/4$, gives
\begin{equation}\label{eq:pop}
 |c_{R_A}-c_R|\lesssim\sqrt{\log(2d)}\,\eta=\rate .
\end{equation}

We can now apply Lemma~\ref{lem:sum} to
\[
 \xi_{ij}=\frac{T_{ij}^{(A)}-\E T_{ij}^{(A)}}{\sqrt n\,s_{Aj}},
 \qquad \delta_A=\frac{4A}{\sqrt n}.
\]
Indeed, $\sn{\xi_i}\le\delta_A$, the sum has covariance $R_A$, and $n^{-1/2}\lesssim\delta_A \log(2d)\lesssim\rate$. With probability at least $p+c/\sqrt n$, we therefore have
\begin{equation}\label{eq:centerA}
 \begin{aligned}
 \sqrt n\sn{\bar T^{(A)}}
 &\le(\max_j s_{Aj})\{c_{R_A}+C_p\delta_A \log(2d)\}+\sqrt n\max_j|\E T_{ij}^{(A)}|\\
 &\le(1+C\eta)(c_R+C\rate)+C\rate\le c_R+C\rate .
 \end{aligned}
\end{equation}
Here we used \eqref{eq:fixed} for finite $q$, the absence of bias for $q=\infty$, and $\eta c_R\lesssim\rate$ by \eqref{eq:range}.

We next compare the estimated clipping thresholds with the fixed thresholds. By Lemma~\ref{lem:preliminary} in Appendix~\ref{app:construction}, there is an event $\mathcal G$ of probability at least $1-(2nd)^{-3}$ on which
\begin{equation}\label{eq:scale}
 \begin{aligned}
 \max_j\left\{\frac{|m_j-\mu_j|}{\sigma_j}
        +\left|\frac{\widehat\sigma_j}{\sigma_j}-1\right|\right\}
 &\lesssim\eta,\\
 |c_{\hR}-c_R|&\lesssim\rate .
 \end{aligned}
\end{equation}
For finite $q$, on the same event, at most $C\log(2nd)$ observations in each column satisfy $|Z_{ij}|>A/2$. We show why this count matters.

On $\mathcal G$, all estimated standard deviations are positive. Write $\widetilde Y_{ij}=(Y_{ij}-\mu_j)/\sigma_j$. For finite $q$, the two endpoints used to clip $Z_{ij}$ to obtain $\widetilde Y_{ij}$ are
\[
 \frac{m_j-\mu_j}{\sigma_j}\ \pm\ A\frac{\widehat\sigma_j}{\sigma_j}.
\]
By \eqref{eq:scale} and $A\ge1$, each endpoint moves by at most $CA\eta\le A/2$ from its fixed position. Observations with $|Z_{ij}|\le A/2$ are therefore unchanged by either clipping rule. For every other observation the two clipped values differ by at most $CA\eta$ (compare \citealp[proof of Lemma~7.4]{DevPub}). Consequently,
\begin{equation}\label{eq:reuse}
 \begin{aligned}
 \sqrt n\sn{\overline{\widetilde Y}-\bar T^{(A)}}
 &\le\frac{CA\eta}{\sqrt n}\max_j\sum_i\one_{\{|Z_{ij}|>A/2\}}\\
 &\lesssim\frac{A \log(2nd)}{\sqrt n}\eta\lesssim\rate .
 \end{aligned}
\end{equation}
The last step follows from
\[
 \frac{A \log(2nd)}{\sqrt{n\log(2d)}}
 =\left(\frac{\log(2d)}n\right)^{1/2-1/q}
   +\frac{\log n}{n^{1/2-1/q}\{\log(2d)\}^{1/2+1/q}}\lesssim1 .
\]
For $q=\infty$, the two averages agree. In either case the comparison holds for every sample in $\mathcal G$, even though the endpoints and the averages are computed from the same observations.

It remains to check that the estimated widths cover this change in the centers. On $\mathcal G$, $\widehat\sigma_j/\sigma_j\in[1/2,2]$ and
\[
 \left|\frac{\widehat\sigma_j}{\sigma_j}c_{\hR}-c_R\right|
 \le 2|c_{\hR}-c_R|+C\eta c_R\le C\rate .
\]
Thus every standardized half-width satisfies
\[
 c_R+(C_*/2-C)\rate
 \le \frac{\widehat\sigma_j}{\sigma_j}(c_{\hR}+C_*\rate)
 \le c_R+(2C_*+C)\rate .
\]
The upper bound proves the width assertion. By \eqref{eq:centerA} and \eqref{eq:reuse}, on the intersection of $\mathcal G$ with the event in \eqref{eq:centerA} we have
\[
 \sqrt n\sn{\overline{\widetilde Y}}\le c_R+C\rate .
\]
Choosing $C_*$ large enough makes the lower bound on every half-width at least this large. For small enough $\kappa$, the probability gained in \eqref{eq:centerA} suffices, since
\begin{align*}
 \Prb_P(\mu\in I^0(p))
 &\ge p+c/\sqrt n-\Prb_P(\mathcal G^c)\\
 &\ge p+c/\sqrt n-(2nd)^{-3}\ge p .
\end{align*}
\end{proof}

By the argument following \eqref{eq:power}, Proposition~\ref{prop:additive} already proves both sufficiency assertions in Theorem~\ref{th:main}\textup{(i)}. Section~\ref{sec:adaptive} improves the width bound when $c_R$ is small compared with $\rate$.

\begin{remark}[Unbounded intervals and the case $s=z_{\alpha/2}$]\label{rem:boundary}
The rule in \eqref{eq:interval} can return unbounded intervals for small samples. To see why this possibility is needed when the variances are unknown, we adapt the argument of \citet[Theorem~3]{EHe}. Under $P_0$ all entries of a row equal a common Rademacher random variable $X$. Under $P_M$ they equal $X+MB$, where $B\sim\Bern(1/2)$ is independent of $X$. The pairs $(X,B)$ are independent across rows. The largest absolute standardized value under $P_M$ is
\[
 \frac{1+M/2}{\sqrt{1+M^2/4}}\longrightarrow1 .
\]
Thus for every fixed $q$ and $K>1$ both distributions belong to $\mathcal P$ for large $M$, including when $q=\infty$.

Under $P_M$ the first mean is $M/2$. Yet with probability $2^{-n}$ all the $B_i$ vanish, in which case the sample has distribution $P_0^n$. Any procedure with coverage at least $p$ throughout $\mathcal P$ must therefore satisfy
\[
 2^{-n}\Prb_{P_0}(M/2\notin I_1)\le1-p .
\]
Letting $M\to\infty$ gives $\Prb_{P_0}(\sup I_1=+\infty)\ge1-2^n(1-p)$. This lower bound is positive whenever $2^n(1-p)<1$.

When the variances are known, Chebyshev's inequality and a union bound give simultaneous coverage of at least $p$ for every $n$ with finite intervals centered at the sample means and half-widths $\sigma_j\sqrt{d/\{n(1-p)\}}$.

A different issue arises at $s=z_{\alpha/2}$. Every $P\in\mathcal P(z_{\alpha/2})$ satisfies $|R_{1j}|=1$ for all $j$. Otherwise a nonsingular bivariate Gaussian density would give
\[
 \Prb(|G_{R,1}|\le z_{\alpha/2},\ |G_{R,j}|\le z_{\alpha/2})<p,
\]
contrary to $c_R=z_{\alpha/2}$. Hence $X_{ij}=a_j+b_jX_{i1}$ almost surely with $|b_j|=\sigma_j/\sigma_1>0$.

We can therefore use \eqref{eq:base} with $d=2$ on two copies of the first column. Let $I_1$ be the resulting interval for $\mu_1$. Any two rows with distinct first entries determine every $a_j,b_j$. The intervals $a_j+b_jI_1$ then cover all the means whenever $I_1$ covers $\mu_1$, and their standardized half-widths are identical. If the first column is constant, we return $\R^d$, since the rule for $d=2$ already returns $\R^2$ in that case.

For example, taking $d=n$ and using $(4n)^{-3}\le n^{-1/2+1/q}$ gives
\[
 r^+_{n,n}(n^{-1/2+1/q};z_{\alpha/2})\lesssim
 \{\log(4n)/n\}^{1/2-1/q}=o(\psi(z_{\alpha/2})),
\]
since $\Delta_{n,n}\to0$ and $\psi(z_{\alpha/2})\sim\Delta_{n,n}=\sqrt{\log(2n)}\,\{\log(2n^2)/n\}^{1/2-1/q}$.
This explains the restriction $s_0>z_{\alpha/2}$ in \eqref{eq:localrate}.

For a single mean, the available guarantees on coverage and length depend on what is known about the population. \citet[Theorems~2.1, 4.1 and~4.2]{RW} study finite-sample coverage and asymptotically efficient length under known bounded support. \citet[Propositions~3.4 and~3.5]{DGG} obtain finite-sample validity and asymptotic exactness under a known upper bound on kurtosis. Their general recalibration argument (Proposition~2.2(ii)) does not quantify the resulting excess width. \citet[Proposition~11]{WR} study quantiles of interval length under a known variance bound and separate constraints on the two tail probabilities.
\end{remark}

\section{Adaptation to the Gaussian critical value}\label{sec:adaptive}

When $\rate\le c_R$, the allowance $\rate$ in \eqref{eq:base} is already of order $\psi(c_R)$. We therefore focus on populations for which the full-sample bound allows an excess width larger than the benchmark itself.

For finite $q$, increasing the clipping level by a factor $h^{1/q}$ with $h>1$ reduces the bias bound in \eqref{eq:fixed} by a factor $h^{1-1/q}$. The adjustment in Lemma~\ref{lem:sum}, however, increases with the bound on each summand. To retain the gain from the smaller bias, we set the widths using the observed fluctuations of averages with independent random signs. This also helps for $q=\infty$, when there is no clipping bias.

We choose the clipping thresholds on one part of the sample so that, conditional on this part, the clipped observations in the remaining rows are independent. Using fewer observations increases the standard errors by a constant factor. We can afford this increase when $c_R\lesssim\psi(c_R)$. For populations with a larger critical value we keep the full-sample intervals available.

The choice of $h$ that gives the desired width depends on the unknown $c_R$. We therefore construct intervals for several values of $h$ and report the shortest interval in each coordinate, including the full-sample interval among the choices. Two facts make this possible. If every candidate covers the mean vector, so does the selection. To bound its width, on the other hand, it suffices to find one candidate whose intervals are all sufficiently short.

For Gaussian or bounded symmetric observations, \citet[Theorems~2.1 and~3.2]{ABR} study resampling bounds and a quantile method under symmetry. \citet[Theorems~4.2--4.3 and~7.3--7.4]{Zin} changes the signs of residuals. Under symmetry and additional moment and dimension conditions, the critical values based on all sign patterns are asymptotically equivalent to the population quantiles for $0<\alpha<1/2$. For bounded observations, \citet[Theorem~22]{MS} obtain confidence bounds without symmetry using exchangeable weights that sum to zero. Sums with random signs also arise in mean estimation under general norms \citep[Theorem~1]{Est}. Here the observations may be asymmetric. We use signs to bound the expected maximum fluctuation of the clipped averages and estimate its size by repeatedly drawing independent random signs.

We reserve half of the error probability $\alpha=1-p$ for the full-sample intervals whenever we use additional candidates. The other half is divided equally between inaccurate preliminary estimates and failure of any of the additional candidates when the estimates are accurate.
We use \eqref{eq:base} at levels $p$ and $1-\alpha/2$ with a common choice of $\kappa,C_*$, taking the smaller cutoff and the larger constant. In $I^0(1-\alpha/2)$ the Gaussian critical value is $c_{\hR}(1-\alpha/2)$.

We use $2t$ rows for preliminary estimates and $m$ rows for the averages with random signs, where
\[
 t=\lfloor n/4\rfloor,\qquad m=n-2t .
\]
Since $c_R\ge z_{\alpha/2}$, there is no need for additional intervals if $\rate\le z_{\alpha/2}$. We also need enough observations for the preliminary estimates to be accurate in all columns. With
\[
 K_0=\begin{cases}K^{1/(q-2)},&q<\infty,\\ K,&q=\infty,\end{cases}
\]
the two conditions for using additional intervals are
\begin{equation}\label{eq:activate}
 \rate>z_{\alpha/2},\qquad 3d e^{-t/(24K_0^2)}\le\alpha/4 .
\end{equation}
The second condition implies $t\ge24K_0^2\log(12d/\alpha)>24K_0^2\log(2d)$. We check both conditions before seeing the data and return $I=I^0(p)$ if either fails.

Otherwise, we form $I^0(1-\alpha/2)$ using all $n$ rows and one candidate $I^{(h)}$ for each integer
\[
 1\le h\le J=\lfloor\log(e+\rate/z_{\alpha/2})\rfloor .
\]
This range includes $\lfloor\log(e+\rate/c_R)\rfloor$ for every possible $c_R$. In each column $j$, we take the shortest of
\[
 I^0_j(1-\alpha/2),\ I^{(1)}_j,\ldots,I^{(J)}_j,
\]
breaking ties in the displayed order. These finitely many comparisons are measurable even for infinite lengths. The selected intervals $I_j$ may come from different candidates and have different centers. We report $I=\prod_j I_j$ (compare \citealp[Proposition~2.2]{ABR} for the minimum of two thresholds for Gaussian data).

For the additional candidates a rough estimate of each scale suffices. The difference of two observations removes the unknown mean. We estimate scale by an upper quantile of the absolute differences, so that a single extreme observation has little influence when the sample is large. In column $j$, let $u_j$ be the median of the first $2t$ observations, averaging the two middle values. Put $D_{ij}=|X_{2i,j}-X_{2i-1,j}|$ for $1\le i\le t$, and order them as $D_{[1]j}\ge\cdots\ge D_{[t]j}$. We take
\[
 s_j=2K_0D_{[\lceil t/(8K_0^2)\rceil]j}.
\]
If any $s_j=0$, all additional candidates are $\R^d$. Otherwise, we relabel the remaining $m$ observations from $1$ to $m$ and put
\[
 A_h=\begin{cases}
  8\max\{1,nh/\log(2d)\}^{1/q},&q<\infty,\\
  2K+4,&q=\infty,
 \end{cases}
 \qquad Y_{ij}^{(h)}=\left[\frac{X_{ij}-u_j}{s_j}\right]_{[-A_h,A_h]} .
\]
For finite $q$, $A_h$ increases with $h$. For $q=\infty$ the same clipping level works throughout.

In each draw we give every row an independent random sign, using the same sign for all coordinates of that row. This preserves any repetitions among the columns. Let $\epsilon_{ik}$ be independent Rademacher random variables, independent of the data, for $1\le i\le m$ and $1\le k\le N=2\lceil16\log(2nd)\rceil+1$. We may use the same draws for different $h$. To estimate a typical maximum over the signs we take the median
\[
 M_h=\med_{1\le k\le N}
 \left\|\frac1{\sqrt m}\sum_{i=1}^m\epsilon_{ik}Y_i^{(h)}\right\|_\infty .
\]
Repeating the draws makes it unlikely that an unusually large maximum in one draw will inflate the width.

Two allowances are needed in addition to $M_h$. The first accounts for random fluctuations. We use a variance bound $V_h$ and choose $x_h$ so that $3V_h/x_h^2=\alpha/(4J)$, the error probability allocated to one candidate. The second, $B_h$, bounds the clipping bias. Explicitly,
\[
 V_h=110+\frac{2A_h^2\log(2d)}{m},\qquad
 x_h=\sqrt{\frac{12JV_h}{\alpha}},\qquad
 B_h=\begin{cases}
 2\sqrt m\,K(4/A_h)^{q-1},&q<\infty,\\
 0,&q=\infty .
 \end{cases}
\]
With $\bar Y^{(h)}$ the average of the $m$ clipped rows, the intervals are
\begin{equation}\label{eq:signCI}
 I^{(h)}_j=\left[u_j+s_j\bar Y_j^{(h)}\ \pm\
          \frac{s_j}{\sqrt m}\{2M_h+3x_h+B_h\}\right].
\end{equation}

\begin{lemma}[Coverage for every sample size]\label{lem:cov}
For every $n\ge1$ and $d\ge2$, the selected intervals satisfy
\[
 \inf_{P\in\mathcal P}\Prb_P(\mu\in I)\ge p .
\]
\end{lemma}
\begin{proof}
If \eqref{eq:activate} fails, the result follows from \eqref{eq:base}. Otherwise we first control the preliminary estimates. Lemma~\ref{lem:rough} in Appendix~\ref{app:construction} gives
\begin{equation}\label{eq:pilot}
 \begin{aligned}
 \mathcal E&=\left\{|u_j-\mu_j|\le2\sigma_j,\quad
   \sigma_j/2\le s_j\le16K_0^2\sigma_j,\ j\le d\right\},\\
 \Prb_P(\mathcal E^c)&\le 3d e^{-t/(24K_0^2)}\le\alpha/4.
 \end{aligned}
\end{equation}
Fix a realization of the first $2t$ rows in $\mathcal E$. Until we average over these rows, all probabilities and expectations refer to the remaining observations and the signs.

Fix $h$ and write $Y=Y^{(h)}$, $A=A_h$, $a_j=\sigma_j/s_j$ and $b_j=(\mu_j-u_j)/s_j$. Before clipping, the standardized observation is $a_jZ_{ij}+b_j$, where $a_j\le2$ and $|b_j|\le4$. Its second moment is at most $20$. For $q=\infty$ it lies in $[-A,A]$. For finite $q$, $A\ge8$, so clipping changes the observation by at most $2|Z_{ij}|\one_{\{|Z_{ij}|>A/4\}}$. Thus
\begin{equation}\label{eq:bias}
 \max_j\E Y_{ij}^2\le20,\qquad
 \sqrt m\max_j|\E Y_{ij}-b_j|\le B_h .
\end{equation}

It remains to control the fluctuations of the averages. For a single draw of independent signs $\epsilon_i$, independent of the data, put
\[
 T_h=\sqrt m\,\sn{\bar Y-\E Y_1},\qquad
 U_h=\left\|m^{-1/2}\sum_i\epsilon_iY_i\right\|_\infty .
\]
Let $Y_i'$ be independent copies of the $Y_i$. Even if $Y_i$ has an asymmetric distribution, $Y_i-Y_i'$ has the same law as its negative. We can therefore insert a random sign in front of each difference without changing the law of their sum. By Jensen's inequality and symmetrization,
\begin{align*}
 \E T_h
 &\le \E\left\|m^{-1/2}\sum_i(Y_i-Y_i')\right\|_\infty\\
 &=\E\left\|m^{-1/2}\sum_i\epsilon_i(Y_i-Y_i')\right\|_\infty\\
 &\le2\E U_h .
\end{align*}
For this comparison with uncentered signed sums see \citet[(7.8)]{He} and the argument after (C.4) in \citet{CCKK}. For centered sums see \citet[p.~4]{Est}.

The variance of each of $T_h$ and $U_h$ is at most $V_h$ by Lemma~\ref{lem:variance} in Appendix~\ref{app:construction}. To use the observed median $M_h$ in place of $\E U_h$, we only need to control the chance that it is too small. If $M_h<\E U_h-x_h$, more than half the draws fall below $\E U_h-x_h$. Markov's inequality applied to this fraction bounds the probability by twice the corresponding probability for one draw, even though the draws share the same observations (compare \citealp[Lemma~20 and Corollary~21]{MS}). By Chebyshev's inequality,
\begin{align*}
 \Prb(T_h>2M_h+3x_h)
 &\le\Prb(T_h>\E T_h+x_h)+\Prb(M_h<\E U_h-x_h)\\
 &\le\Prb(T_h>\E T_h+x_h)+2\Prb(U_h<\E U_h-x_h)\\
 &\le 3V_h/x_h^2=\alpha/(4J).
\end{align*}
By \eqref{eq:bias}, whenever $T_h\le2M_h+3x_h$ all intervals in \eqref{eq:signCI} cover their respective means. Averaging over the first $2t$ rows gives
\[
 \Prb_P\{\mathcal E,\ \mu\notin I^{(h)}\}\le\alpha/(4J).
\]
Each of these bounds is simultaneous over the coordinates. Thus the union bound is over the $J$ candidates, even if the selection varies by coordinate. By \eqref{eq:base} at level $1-\alpha/2$ and \eqref{eq:pilot},
\begin{align*}
 \Prb_P(\mu\notin I)
 &\le\Prb_P(\mu\notin I^0(1-\alpha/2))+\Prb_P(\mathcal E^c)
   +\sum_{h=1}^J\Prb_P\{\mathcal E,\ \mu\notin I^{(h)}\}\\
 &\le \frac\alpha2+\frac\alpha4+J\frac\alpha{4J}=\alpha .
 \qedhere
\end{align*}
\end{proof}

We now turn to the width. For any one candidate, each selected interval is at most as long as the corresponding interval of that candidate. In the proof we can therefore compare with a different candidate for each $P$.

\begin{proposition}[Control of the excess width]\label{prop:width}
Suppose $\log d=o(n)$. For all sufficiently large $n$, the selected intervals satisfy
\[
 \sup_{P\in\mathcal P}\Prb_P\{W_P(I)>c_R+C\psi(c_R)\}\le(2nd)^{-3}.
\]
\end{proposition}
\begin{proof}
For large $n$, $\log(2nd)\le\kappa n$ at both levels $p$ and $1-\alpha/2$, and $3de^{-t/(24K_0^2)}=o((2nd)^{-3})$. The second condition in \eqref{eq:activate} then holds.

Suppose first that $\rate\le c_R$, so that $\psi(c_R)\asymp\rate$. If $\rate\le z_{\alpha/2}$, \eqref{eq:base} applies to $I=I^0(p)$. Otherwise the full-sample candidate uses the higher level $1-\alpha/2$. Since $\sn{G_R}$ is a $1$-Lipschitz function of a standard Gaussian vector, the Gaussian Poincar\'e inequality gives $\Var(\sn{G_R})\le1$. Chebyshev's inequality puts both fixed quantiles within a constant of the mean. Consequently,
\[
 c_R(1-\alpha/2)-c_R\lesssim_p 1\lesssim_p\rate ,
\]
where the last step uses $\rate>z_{\alpha/2}$. Applying \eqref{eq:base} to $I^0(1-\alpha/2)$ proves the desired bound in this case.

It remains to consider $z_{\alpha/2}\le c_R<\rate$. By \eqref{eq:power}, $2d\ge n$ eventually, and $\log(2nd)=o(n)$ gives
\begin{equation}\label{eq:growth}
 \log n\le \log(2d),\qquad \log(2nd)\le2\log(2d),\qquad \rate\le\sqrt{\log(2d)} .
\end{equation}
With $x=\rate/c_R>1$, choose
\begin{equation}\label{eq:choose}
 h=\lfloor\log(e+x)\rfloor,\qquad
 T=\rate/h^{1-1/q}\asymp\psi(c_R),\qquad 1\le h\le J .
\end{equation}
This is a choice for the proof alone. At this value of $h$, the bias is at most of order $T$, whereas a direct use of the summand bound in Lemma~\ref{lem:sum} would give an adjustment of order $Th$.

Indeed, $h\ge\tfrac12\log(e+x)$, $nh/\log(2d)\ge1$ and $m\asymp n$. Writing $A=A_h$ and using \eqref{eq:growth}, we obtain
\begin{align*}
 \frac{c_R}{T}&=\frac{h^{1-1/q}}{x}\lesssim 1,\\
 \frac{A\log(2d)}{\sqrt m}
 &\asymp n^{-1/2+1/q}\{\log(2d)\}^{1-1/q}h^{1/q}
 \asymp\rate h^{1/q}=Th .
\end{align*}
These relations include $q=\infty$, for which $A=2K+4$ and $B_h=0$. For finite $q$,
\[
 B_h\lesssim\sqrt n\left(\frac{\log(2d)}{nh}\right)^{1-1/q}
 = n^{-1/2+1/q}\{\log(2d)\}^{1-1/q}h^{-1+1/q}\asymp T .
\]
The allowance for considering $J$ candidates also fits within this bound. Since $x_h\lesssim_p\sqrt J(1+A\sqrt{\log(2d)/m})$, $\rate\le\sqrt{\log(2d)}$, and $J\lesssim_p\log(e+\rate)$,
\begin{equation}\label{eq:grid}
 \begin{aligned}
 \frac{x_h}T
 &\lesssim_p\frac{\sqrt J h^{1-1/q}}{\rate}+\frac{\sqrt J h}{\sqrt{\log(2d)}}\\
 &\le\frac{2J^{3/2}}{\rate}\lesssim_p1 .
 \end{aligned}
\end{equation}
On $\mathcal E$, we can now use $B_h\lesssim T$ and \eqref{eq:grid} in \eqref{eq:signCI}. By \eqref{eq:pilot},
\begin{align*}
 W_P(I)&\le W_P(I^{(h)})\\*
 &=\sqrt{\frac nm}\,\bigg(\max_j\frac{s_j}{\sigma_j}\bigg)
    (2M_h+3x_h+B_h)\\*
 &\lesssim M_h+T .
\end{align*}
It suffices to show $\Prb_P(\mathcal E\cap\{M_h>CT\})=o((2nd)^{-3})$, taking $M_h=0$ if undefined.

\pdfbookmark[2]{A covering of the clipped coordinates}{cover}
We fix a realization of the first $2t$ rows in $\mathcal E$ and write $Y=Y^{(h)}$, $a_j=\sigma_j/s_j$ and $b_j=(\mu_j-u_j)/s_j$. We group columns using the conditional $L^2$ pseudometric
\[
 \rho(j,k)=\|Y_{1j}-Y_{1k}\|_2 .
\]
For each column we decompose the signed sum into the sum for a representative column and the difference between the two sums. This grouping is used only in the proof.

Let $\mathcal N$ be the set of representatives. For one draw of the signs, write
\[
 S=\max_{j\in\mathcal N}\left|\frac1{\sqrt m}\sum_i\epsilon_iY_{ij}\right| .
\]
With high probability over the remaining observations, we will show that the expectation over the signs satisfies
\[
 \E_\epsilon S\lesssim_p c_R+A\sqrt{\frac{\log(2nd)\log(2|\mathcal N|)}{m}} .
\]
Since $A\log(2d)/\sqrt m\asymp Th$ and $\log(2nd)\le2\log(2d)$, we want $\log(2|\mathcal N|)\lesssim \log(2d)/h^2$. A smaller set makes this easier, but increases the possible distance from a column to its representative.

To relate the number of representatives to $c_R$, let $G_R\sim N(0,R)$ and $g_0\sim N(0,1)$ be independent of one another and of the data. The Gaussian vector $H$ with coordinates $H_j=a_jG_{R,j}+b_jg_0$ has the same second moments as the observations before clipping, including the contribution of their means. Since projection onto $[-A,A]$ is odd and $1$-Lipschitz, it contracts both sums and differences (compare \citealp[comparison preceding (D.3)]{CCKK}). Using $\E\sn{G_R}\le c_R+C_p$ as above, we get
\begin{equation}\label{eq:metric}
 \begin{aligned}
 \|Y_{1j}\pm Y_{1k}\|_2^2
 &\le \|a_jZ_{1j}\pm a_kZ_{1k}\|_2^2+(b_j\pm b_k)^2
 =\E(H_j\pm H_k)^2,\\
 \E\sn H&\le2\E\sn{G_R}+4\E|g_0|\lesssim_p c_R .
 \end{aligned}
\end{equation}

For a radius $r$, choose representatives successively in index order, adding a coordinate whenever its distance from every representative already chosen exceeds $r$. Let $\pi(j)$ be the first representative within distance $r$ of $j$. Distinct representatives satisfy $\E(H_j-H_k)^2\ge r^2$. The Sudakov--Fernique inequality, applied with independent standard normals $g_j$, therefore gives
\[
 r\sqrt{\log|\mathcal N|}
 \lesssim\frac r{\sqrt2}\E\max_{j\in\mathcal N}g_j
 \le\E\max_{j\in\mathcal N}H_j\lesssim_p c_R .
\]
The left side is zero if there is only one representative. Since $h^2\le J^2\lesssim_p \log(2d)$ by \eqref{eq:growth}, the desired size bound follows on taking
\begin{equation}\label{eq:net}
 r=\frac{c_Rh}{\sqrt{\log(2d)}},\qquad
 \log(2|\mathcal N|)\lesssim_p \log(2d)/h^2 .
\end{equation}

We next verify the comparison for the representatives. To include both signs, index them by $v=(j,\tau)$ with $j\in\mathcal N$ and $\tau=\pm1$, and put $Y_{iv}=\tau Y_{ij}$ and $H_v=\tau H_j$. The squared differences $D_i=(Y_{iv}-Y_{iw})^2$ lie in $[0,4A^2]$. Convexity gives
\[
 \E e^{D_i/(4A^2)}\le\exp\{(e-1)\E D_i/(4A^2)\}.
\]
By Markov's inequality, \eqref{eq:metric}, and a union bound over at most $(2d)^2$ pairs, except on an event of probability at most $(2d)^2(2nd)^{-10}\le(2nd)^{-8}$,
\[
 \frac1m\sum_i(Y_{iv}-Y_{iw})^2
 \le(e-1)\E(H_v-H_w)^2+\frac{40A^2\log(2nd)}m\qquad\text{for all }v,w .
\]

Fix a sample on which these inequalities hold. With both signs included, $S=\max_v m^{-1/2}\sum_i\epsilon_iY_{iv}$. We compare this maximum with a Gaussian one using independent standard normals $g_i',g_v''$, independent also of $H$ \citep[(7.8)--(7.9) and the comparison following (7.9)]{He}. The term $A\sqrt{20\log(2nd)/m}\,g_v''$ adds exactly $40A^2\log(2nd)/m$ to the variance of the difference for each distinct pair. Jensen's inequality conditional on the signs of $g_i'$ and then the Sudakov--Fernique inequality give
\begin{align*}
 \E_\epsilon S
 &\le\sqrt{\pi/2}\,\E_{g'}\max_v\frac1{\sqrt m}\sum_i g_i'Y_{iv}\\
 &\le\sqrt{\pi/2}\,\E\max_v
   \left\{\sqrt{e-1}\,H_v+A\sqrt{20\log(2nd)/m}\,g_v''\right\}\\
 &\lesssim c_R+A\sqrt{\frac{\log(2nd)\log(2|\mathcal N|)}m}\\
 &\lesssim c_R+\frac{A\log(2d)}{h\sqrt m}\lesssim T ,
\end{align*}
where the last two steps use \eqref{eq:metric} and \eqref{eq:net}. Thus $\Prb_\epsilon(S>CT)\le1/8$ for large $C$ by Markov's inequality. Given the data, the $N$ sign vectors are independent. Hoeffding's inequality bounds the probability that at least half their maxima exceed $CT$ by $e^{-2N(3/8)^2}\le(2nd)^{-9}$.

We return to conditioning only on the first $2t$ observations. The remaining task is to bound the differences between columns and their representatives. For each $j$, the summands $\epsilon_i(Y_{ij}-Y_{i,\pi(j)})$ are independent and centered. They are bounded in absolute value by $2A$ and have variance at most $r^2$.

The small variance is useful here because it enters a logarithm in Bennett's inequality \citep[Theorem~2.9]{Book}. For related estimates of expected maxima see \citet[proof of Lemma~E.5]{CCKK} and \citet[Theorem~3.3(ii)]{Dup}. Applying the inequality to both signs and using
\[
 \int_0^v\log(1+y)\dd y\ge(v/2)\log(1+v),
 \qquad v=\frac{2Au}{\sqrt m\,r^2},
\]
in the exponent $\{mr^2/(4A^2)\}\int_0^v\log(1+y)\dd y$ gives, for $u>0$,
\begin{equation}\label{eq:bennett}
 \Prb\left(\left|\frac1{\sqrt m}\sum_i\epsilon_i
        (Y_{ij}-Y_{i,\pi(j)})\right|>u\right)
 \le 2\exp\left\{-c\frac{u\sqrt m}{A}
        \log\left(1+\frac{Au}{\sqrt m\,r^2}\right)\right\}.
\end{equation}
At $u=CT$, the factor outside the logarithm in \eqref{eq:bennett} has order $\log(2d)/h$ for fixed $C$. The logarithm supplies the missing factor $h$. Indeed, since $A\log(2d)/\sqrt m\asymp Th$ and $r=c_Rh/\sqrt{\log(2d)}$,
\begin{align*}
 \frac{T\sqrt m}{A}&\asymp\frac{\log(2d)}{h},\\*
 \frac{AT}{\sqrt m\,r^2}
 &\asymp\frac{T^2}{c_R^2 h}=x^2 h^{2/q-3}.
\end{align*}
By \eqref{eq:choose}, $x>1$ and $x\ge e^h-e$. Thus $\log(1+x^2 h^{2/q-3})\gtrsim h$, including bounded $h$. Taking $C$ sufficiently large, we obtain
\begin{align*}
 c\frac{CT\sqrt m}{A}\log\left(1+\frac{CAT}{\sqrt m\,r^2}\right)
 &\gtrsim C\frac{\log(2d)}{h}\log(1+x^2 h^{2/q-3})\\*
 &\gtrsim C\log(2d)\ge12\log(2nd) .
\end{align*}
A union bound over the $dN$ pairs of columns and draws shows that every difference is at most $CT$ in absolute value except on an event of probability at most $2dN (2nd)^{-12}\le(2nd)^{-8}$.

Whenever this bound holds and a majority of draws have $S\le CT$, the triangle inequality gives $M_h\le2CT$. Averaging over the preliminary observations and including the probability of failure of the empirical bounds gives
\[
 \Prb_P\{W_P(I)>c_R+C\psi(c_R)\}
 \le \Prb_P(\mathcal E^c)+2(2nd)^{-8}+(2nd)^{-9}
 \le(2nd)^{-3}.
\]
\end{proof}

Lemma~\ref{lem:cov} gives coverage for every sample size, and Proposition~\ref{prop:width} gives the width bound for large $n$. Together they prove \eqref{eq:profile}.

\section{Lower bounds}\label{sec:lower}

The procedure in Section~\ref{sec:adaptive} can use different centers and different widths for different coordinates. We now show why even this freedom cannot improve the rates in Theorem~\ref{th:main}. Throughout this section the procedures may be randomized and may use the knowledge that all marginal variances are one and that $R$ is positive definite. The correlations are unknown.

Consider a population in which one coordinate, indexed by $J$, has a larger mean than all the others. In the construction below, a common rescaling puts the mean vector in the form
\[
 \sqrt n\,\sigma\mu=a\one+t e_J ,
\]
where $e_J$ is the $J$th coordinate vector, $a$ is unknown, $t>0$ is the shift, and $\sigma>0$ is a deterministic normalizing constant. The factor $\sigma$ will be close to one. Write
\[
 \widetilde I_j=\sqrt n\,\sigma I_j,\qquad
 H=\tfrac12\max_j |\widetilde I_j|=\sigma W_P(I).
\]
To cover $\mu$, the intervals $\widetilde I_j$ must all contain $a$ after we move the $J$th interval to the left by $t$.

Suppose first that the intervals are bounded and nonempty. Let $x_j$ be the midpoint of $\widetilde I_j$ and let $\widehat J$ be the first index with largest midpoint. If $\widehat J\ne J$, the interval $\widetilde I_{\widehat J}$ requires $a\ge x_{\widehat J}-H$, while the shifted interval $\widetilde I_J-t$ requires $a\le x_J+H-t$. Since $x_{\widehat J}\ge x_J$, the interval left for $a$ has length at most $(2H-t)_+$. In this case at most one point remains if $2H=t$, and the two inequalities are incompatible if $2H<t$. When $\widehat J=J$, the intersection has length at most $2H$. We have proved
\begin{equation}\label{eq:intersection}
 \begin{aligned}
 \mu\in I&\iff a\in I_0:=\bigcap_{j=1}^d
          (\widetilde I_j-t\one_{\{j=J\}}),\\
 |I_0|&\le(2H-t\one_{\{\widehat J\ne J\}})_+ .
 \end{aligned}
\end{equation}
If some interval is empty or unbounded, set $\widehat J=1$. The bound still holds since then $I_0$ is empty or $H$ is infinite. The index $\widehat J$ can be computed from the reported intervals alone, without knowing $a$, $t$ or $\sigma$.

Two sources of uncertainty are essential. If the data do not reveal $J$, the loss of length in \eqref{eq:intersection} occurs with appreciable probability. To make this loss affect coverage, the data must also leave enough uncertainty about $a$. We first construct a common component for which the probability of covering $a$ is bounded, up to an error of order $n^{-1/2}$, by the standard normal probability of a centered interval of the same length. We then introduce the shift without allowing the Gaussian benchmark to increase enough to offset the loss.

A Gaussian location family would give a natural model for the uncertainty about $a$, but it need not satisfy the moment bound, even for finite $q$. We use a distribution on three points instead. For $v>1$, let the common component $W$ have distribution
\begin{equation}\label{eq:ternary}
 p_\theta(\pm v)=\frac{1+\theta^2\pm v\theta}{2v^2},\qquad
 p_\theta(0)=1-\frac{1+\theta^2}{v^2}.
\end{equation}
For $\theta$ near zero the probabilities are positive, and
\[
 \E_\theta W=\theta,\qquad \E_\theta W^2=1+\theta^2,
 \qquad \Var_\theta W=1 .
\]
At $\theta=0$, $\E_0|W|^q=v^{q-2}$ for finite $q$. Thus by choosing $v$ sufficiently close to one, we leave room in the moment bound for the perturbation. For $q=\infty$ we take $v<K$.

The third support point lets us vary the mean while keeping the variance fixed. The score at zero is $W$ itself, so the Fisher information there equals one. For large $n$ we give $\theta$ a density proportional to $(1-\sqrt n\,\theta^2)_+^4$ on $[-n^{-1/4},n^{-1/4}]$ and set $a=\sqrt n\,\theta$. Given $\theta$, draw $W_1,\ldots,W_n$ independently from \eqref{eq:ternary}. We use $\Prb$ for the joint distribution including the prior.

\begin{lemma}[Uncertainty about the mean of the common component]\label{lem:post}
Let $\mathcal D$ be generated by $W_1,\ldots,W_n$ together with any auxiliary random variables jointly independent of $(\theta,W_1,\ldots,W_n)$. For every $\mathcal D$-measurable interval $I_0$ and every event $D\in\mathcal D$,
\begin{equation}\label{eq:post}
 \Prb(a\in I_0,D)\le \E[\one_D F_0(|I_0|/2)]+Cn^{-1/2},
 \qquad F_0(x)=\max\{2\Phi(x)-1,0\},
\end{equation}
where $F_0$ is the distribution function of the absolute value of a standard normal random variable, with $F_0(+\infty)=1$.
\end{lemma}

In particular, $F_0(z_{\alpha/2})=p$. An interval of half-width $z_{\alpha/2}$ can therefore cover $a$ with average probability at most $p+Cn^{-1/2}$, even if it is chosen after seeing all the $W_i$. We need the stated error bound because the shift $t$ in \eqref{eq:intersection} will tend to zero for fixed $d$ and may also vanish as $d$ grows. The event $D$ in \eqref{eq:post} will let us restrict attention to samples on which the intervals are sufficiently short. Appendix~\ref{app:lowerdetails} gives the proof.

To make the larger mean hard to locate, we alter the observations on a small random fraction of the rows. A rare outcome alone would cause a problem with our moment condition. For example, the two-point laws in the proof of \citet[Theorem~5.1]{Kuch} have an outcome of probability $w_n=\lambda/n$ for fixed $\lambda>0$. Their standardized absolute $q$th moments, for finite $q>2$, satisfy
\[
 \frac{w_n(1-w_n)^q+(1-w_n)w_n^q}{\{w_n(1-w_n)\}^{q/2}}
 \sim w_n^{1-q/2}\longrightarrow\infty .
\]
That work bounds the absolute central moment \citep[Theorems~4.1 and~5.1]{Kuch}. Here the common component supplies a variance of one before any perturbation is added.

Mixing over shifts of one coordinate also appears in lower bounds for confidence bands \citep[proof of Theorem~2]{GW}. For related perturbations of a few rows or a block in Gaussian approximation, see \citet[proof of Proposition~E.1]{Fang}, \citet[(F.14)]{CCKK} and \citet[(A.4)--(A.10)]{Barrier}. Our perturbations must preserve all marginal variances and conceal the shifted coordinate from a procedure that sees the entire sample.

Assume for now that $\log d=o(n)$, and fix $s_0>z_{\alpha/2}$. We construct distributions in $\mathcal P(s)$ uniformly over $s_0\le s\le\infty$. Independently of $(\theta,W_1,\ldots,W_n)$, choose $J$ uniformly from $\{1,\ldots,d\}$. In each row a Bernoulli variable $B$ with success probability $\pi_n$ indicates whether the row is to be perturbed. For a generic row put
\[
 X_k=\frac{W+ABV_k}{\sigma},\qquad
 b=A\sqrt{\pi_n},\qquad \sigma=\sqrt{1+b^2/2}.
\]
Here $A$ is the size of the perturbation and $V_k$ its direction, with $V_k=0$ allowed. Given $(\theta,J)$ the rows are independent, the indicators are independent of $J$, and the indicators and marks together with $J$ are independent of $(\theta,W_1,\ldots,W_n)$.

On unmarked rows ($B=0$) set $V=0$. On marked rows the unshifted coordinates have a symmetric marginal distribution $P_*$. The coordinate $J$ has distribution $P_u$ with mean $u>0$. We adjust its second moment slightly to keep the variance unchanged after averaging over $B$. The two distributions are given by
\[
 \begin{array}{c|ccc}
 &-1&0&1\\ \hline
 P_*&1/4&1/2&1/4\\[2pt]
 P_u&(1/2+\pi_n u^2-u)/2&1/2-\pi_n u^2&(1/2+\pi_n u^2+u)/2 .
 \end{array}
\]
All moments and norms of a row are conditional on $(\theta,J)$. For the shifted coordinate,
\[
 \E BV_J=\pi_n u,\qquad
 \Var(BV_J)=\pi_n(1/2+\pi_n u^2)-(\pi_n u)^2=\pi_n/2.
\]
For $k\ne J$ the corresponding mean and variance are zero and $\pi_n/2$. Thus $\Var(X_k)=1$ for all $k$, and the shift on the scale of \eqref{eq:intersection} is $t=\sqrt n A\pi_n u$.

For finite $q$, the moment condition allows $A$ to be of order $\pi_n^{-1/q}$. We choose $\pi_n$ and $u$ so that the shift is of order $\psi(s)$ while the number and size of the observed changes leave $J$ hard to identify. For small fixed $\rho,\eps>0$, take
\begin{equation}\label{eq:marks}
 \begin{aligned}
 h&=\log(e+\rate/s),&
 \pi_n&=\frac{\eps\log(2nd)}{nh},&
 u&=\frac14\sqrt{\frac{\log(2d)}{\log(2nd)}},\\
 A&=\rho\pi_n^{-1/q},&
 b&=A\sqrt{\pi_n}=\rho\pi_n^{1/2-1/q},&
 \lambda&=\eps^2 e^{-2h}.
 \end{aligned}
\end{equation}
Here $h=1$ for $s=\infty$, $0<u\le1/4$ and $\pi_n=o(1)$, so the displayed probabilities are valid for large $n$. The parameter $\lambda$ will control how often otherwise similar columns receive different marks. Substitution gives
\begin{equation}\label{eq:shift}
 \begin{aligned}
 \Var(X_k)&=1,\qquad \sqrt n\,\sigma\mu=a\one+t e_J,\\
 t&=\sqrt n A\pi_n u
 =\tfrac14 b\sqrt{\eps\log(2d)/h}
 =\tfrac14\rho\eps^{1-1/q}\psi(s).
 \end{aligned}
\end{equation}
Moreover, $\|A(BV_k-\E BV_k)\|_q\le2A\pi_n^{1/q}=2\rho$ for finite $q$, and $|A(BV_k-\E BV_k)|\le2\rho$ almost surely for $q=\infty$ (since $A=\rho$). By the choice of $v$, continuity at $\theta=0$, and $\sigma\ge1$, we may fix $\rho,\varepsilon_*>0$ such that for all large $n$,
\[
 \|X_k-\mu_k\|_q\le K^{1/q}-\varepsilon_* \quad(q<\infty),\qquad
 |X_k-\mu_k|\le K-\varepsilon_* \quad\text{almost surely}\quad(q=\infty),
\]
and the same bounds hold when every $V_k$ on a marked row has distribution $P_*$.

The remaining choice is the dependence among the marks. Making the marks of the unshifted coordinates similar keeps the Gaussian critical value small. If they always agreed, however, a single different mark could reveal the shifted coordinate. We use the following two constructions.

For $2d\ge n$, draw a common mark $V_0$ from $P_*$ on each marked row. Independently for each unshifted coordinate, copy $V_0$ with probability $1-\lambda$ and draw a fresh mark from $P_*$ otherwise. The shifted coordinate always receives an independent draw from $P_u$.

For $2d<n$, use independent marks on each marked row, with the marginal distributions given above. This makes identification difficult even for fixed $d$. The resulting bound on $\sigma c_R$ is $z_{\alpha/2}+Ct$, which need not be close enough to $z_{\alpha/2}$ to detect the loss of length $t$. We therefore also use a reference population in which, on each marked row, all coordinates share a single $P_*$ draw with probability $1-\lambda$ and receive independent $P_*$ draws otherwise. Its smaller critical value imposes a more stringent width constraint. A change of measure transfers this constraint to the alternatives.

We allow a classifier $\widehat J$ to observe the $W_i$, the indicators and marks, including any common marks, and the independent randomization used by the procedure. This information determines the sample and the reported intervals. The classifier is given neither $J$ nor $R$. In contrast, when applying Lemma~\ref{lem:post} we may include $J$ in $\mathcal D$, since knowing which interval to shift leaves the posterior distribution of $a$ unchanged.

Recall $H=\sigma W_P(I)$ and set
\[
 h_0=z_{\alpha/2}+t/32,\qquad c_1=\rho\eps^{1-1/q}/1024 .
\]
For $r\le c_1\psi(s)$, \eqref{eq:shift} and $\sigma\le2$ give $\sigma r\le t/128$ for large $n$.

\begin{lemma}[A shift in one unknown coordinate]\label{lem:shift}
There are constants $\rho,\eps>0$ and $C\ge1$ depending only on $p,q,K,s_0$ such that, for all sufficiently large $n$, the alternatives just constructed belong to $\mathcal P(s)$ and have positive definite correlation matrices for every $(\theta,J)$ in the support of the prior. For every rule satisfying the width constraint in \eqref{eq:radius} with $0<\beta\le n^{-1/2+1/q}$ and $r\le c_1\psi(s)$, the joint distribution including the prior satisfies
\begin{equation}\label{eq:testing}
 \begin{aligned}
 \sup_{\widehat J}\Prb(\widehat J=J)&\le
   \begin{cases}o(1),&2d\ge n,\\2/3,&2d<n,\end{cases}\\
 \Prb(H>h_0)&=o(1),\qquad \Prb(H>z_{\alpha/2}+Ct)\le\beta ,
 \end{aligned}
\end{equation}
where the first bound holds for all classifiers even without the width constraint.
\end{lemma}

We give the estimates behind Lemma~\ref{lem:shift} in Appendix~\ref{app:lowerdetails}. In the first case, the likelihood ratio for one marked row is at most $4/\lambda$ relative to the distribution in which no coordinate is shifted. The logarithm of this upper bound is of order $h$ for fixed $\eps$. We can therefore use about $\eps \log(2nd)/h$ marked rows while keeping the total log likelihood ratio small compared with $\log d$. This explains the factor $1/h$ in $\pi_n$ and hence the factor $h^{-1+1/q}$ in the shift.

For $2d\ge n$ we will also use the more precise bound $\sigma c_R\le\min\{z_{\alpha/2}+t/128,s\}$ from \eqref{eq:narrow}. This bound and the identification bound \eqref{eq:identify} apply without any restriction on interval width.

The two width bounds in \eqref{eq:testing} serve different purposes. On $\{H\le h_0\}$ an identification error costs much more length than the allowance $2(h_0-z_{\alpha/2})$. If $t$ tends to zero, the probability $o(1)$ of exceeding $h_0$ may itself be larger than $t$. We use the second bound to limit how much coverage can be recovered on this exceptional event.

\begin{proposition}[Local and global minimax lower bounds]\label{prop:local-lb}
Assume $\log d=o(n)$ and fix $s_0>z_{\alpha/2}$. For all sufficiently large $n$, uniformly over $s_0\le s\le\infty$ and $0<\beta\le n^{-1/2+1/q}$, the lower bounds in \eqref{eq:localrate} and \eqref{eq:global} hold.
\end{proposition}
\begin{proof}
We first bound the probability of simultaneous coverage on $\{H\le h_0\}$ for an arbitrary procedure. This part of the argument also gives the dimension thresholds, where the width requirement is only asymptotic.

Include $J$, the indicators, the marks and the independent randomization in $\mathcal D$ along with the $W_i$. Let $\gamma=\Prb(\widehat J=J)$ for the index of the largest midpoint. By \eqref{eq:intersection}, when $H\le h_0$ the interval for $a$ has half-width at most $h_0$ on correct identification and at most $(h_0-t/2)_+$ otherwise. Applying \eqref{eq:post} to this interval and event gives
\begin{equation}\label{eq:joint}
 \begin{aligned}
 \Prb(\mu\in I,\ H\le h_0)
 &\le \E F_0\big(h_0-(t/2)\one_{\{\widehat J\ne J\}}\big)+O(n^{-1/2})\\
 &=\underbrace{\gamma F_0(h_0)+(1-\gamma)F_0(h_0-t/2)}_{B_\gamma(t)}
   +O(n^{-1/2}).
 \end{aligned}
\end{equation}
The posterior has no atoms, so even a singleton captures no probability.

By \eqref{eq:testing}, $\gamma\le2/3$ for large $n$. When $h_0\ge t/2$, both arguments of $F_0$ are nonnegative. By concavity on $[0,\infty)$,
\begin{align*}
 B_\gamma(t)&\le F_0(h_0-(1-\gamma)t/2)\\
 &\le F_0\big(z_{\alpha/2}-(\tfrac16-\tfrac1{32})t\big)\\
 &\le p-(\tfrac16-\tfrac1{32})F_0'(z_{\alpha/2})t .
\end{align*}
When $h_0<t/2$, an identification error precludes coverage on $\{H\le h_0\}$. This case requires $2d\ge n$ eventually, since $t=o(1)$ for $2d<n$ by \eqref{eq:power} and \eqref{eq:shift}. Thus $B_\gamma(t)\le\gamma=o(1)$. In both cases,
\[
 B_\gamma(t)\le p-c_p(t\wedge1).
\]

Now suppose the procedure satisfies the width constraint with $r\le c_1\psi(s)$ and $\beta\le n^{-1/2+1/q}$. On $\{h_0<H\le z_{\alpha/2}+Ct\}$ the additional half-width is at most $Ct$. Since $F_0$ is Lipschitz, the increase in the normal probability is at most $C'(t\wedge1)$, whether or not the coordinate is identified. The event $H>z_{\alpha/2}+Ct$ has probability at most $\beta$. Applying \eqref{eq:post} on $\{H\le z_{\alpha/2}+Ct\}$ and using \eqref{eq:testing}, we get
\begin{align*}
 \Prb(\mu\in I)
 &\le \E\!\left[\one_{\{H\le z_{\alpha/2}+Ct\}}
 F_0\big(H-(t/2)\one_{\{\widehat J\ne J\}}\big)\right]+\beta+O(n^{-1/2})\\
 &\le B_\gamma(t)+C(t\wedge1)\Prb(H>h_0)+\beta+O(n^{-1/2})\\
 &\le p-c_p(t\wedge1)+o(t\wedge1)+\beta+O(n^{-1/2}).
\end{align*}

Finally, the error in \eqref{eq:post} and the allowed failure probability are both negligible compared with the loss of coverage. Indeed, $\psi$ is increasing, and the function $x/\{\log(e+x/z_{\alpha/2})\}^{1-1/q}$ is increasing and comparable to $x$ for $0<x\le1$. By \eqref{eq:shift},
\[
 t\wedge1\gtrsim\psi(z_{\alpha/2})\wedge1\gtrsim_p \rate\wedge1 .
\]
Since $n^{-1/2}\le n^{-1/2+1/q}$ and $n^{1/2-1/q}\rate\ge\sqrt{\log4}\{\log(4n)\}^{1/2-1/q}\to\infty$,
\[
 \beta+n^{-1/2}\le2n^{-1/2+1/q}=o(t\wedge1).
\]
The average coverage probability is therefore strictly less than $p$ for large $n$, uniformly over the stated range of $s$ and $\beta$. This contradicts the coverage requirement in \eqref{eq:radius} and proves the lower bound in \eqref{eq:localrate}. Taking $s_0=2z_{\alpha/2}$ and using $s=\infty$ and $s=2z_{\alpha/2}$ as in Proposition~\ref{prop:reduction} gives the two lower bounds in \eqref{eq:global}.
\end{proof}

\begin{proposition}[Necessity of the dimension thresholds]\label{prop:dim-lb}
The necessity assertions in Theorem~\ref{th:main}\textup{(i)}, including \eqref{eq:far} and the equivalence for some fixed $M<\infty$, hold without restricting $\log d$.
\end{proposition}
\begin{proof}
The construction in Lemma~\ref{lem:shift} requires $\log d=o(n)$. To treat arbitrarily large $d$, we use only $d_0$ coordinates to make the shift hard to find. We choose $n/2\le d_0\le d$ with $\log d_0=o(n)$ and use the construction for $2d_0\ge n$ with $s=s_0=2z_{\alpha/2}$.

We want the remaining columns to convey no additional information about $J$ and to change the benchmark as little as possible. Exact copies would make the correlation matrix singular. Instead, we add a small amount of independent noise to each copy of the first column and restore unit variance, obtaining
\[
 X_{ik}=\frac{X_{i1}+\eta\epsilon_{ik}}{\sqrt{1+\eta^2}},\qquad
 \eta=\frac1{n\sqrt{\log(2d)}},\qquad d_0<k\le d,
\]
where the $\epsilon_{ik}$ are independent Rademacher random variables independent of the earlier construction. Include them in $\mathcal D$ and allow the classifier to observe them. The enlarged correlation matrix is positive definite, and $\|Z_{ik}\|_q\le\|Z_{i1}\|_q+\eta$ (including $q=\infty$) satisfies the moment bound once $\eta\le\varepsilon_*$. Comparing the standardized columns with exact copies in their joint $L^2$ span by \eqref{eq:lip} gives
\begin{equation}\label{eq:extend}
 \begin{aligned}
 \|Z_{ik}-Z_{i1}\|_2^2
 &=2\{1-(1+\eta^2)^{-1/2}\}\le\eta^2\qquad(k>d_0),\\
 |c_R-c_{R_{d_0}}|&\lesssim_p\eta\sqrt{\log(2d)}=n^{-1}.
 \end{aligned}
\end{equation}
The extra columns can be generated from the first $d_0$ columns and independent signs. Any classifier using all $d$ columns can therefore be implemented using the first $d_0$ columns and independent randomization. Hence \eqref{eq:identify} still holds, and we can apply \eqref{eq:joint} to the first $d_0$ intervals. In the rest of the proof $t,\sigma,H,h_0$ refer to the construction in dimension $d_0$, so $H\le\sigma W_P(I)$. We compute $\widehat J$ from the first $d_0$ reported intervals.

We first show that vanishing relative excess width requires \eqref{eq:threshold}. If this condition fails, $\log d\ge2\kappa n^{\gamma_q}$ along a subsequence for some $\kappa>0$. Taking $d_0=\lfloor\exp(\kappa n^{\gamma_q})\rfloor$ gives $\log n=o(\log d_0)$ and $\log d_0=o(n)$. By \eqref{eq:shift},
\[
 \Delta_{n,d_0}\sim n^{-1/2+1/q}(\log d_0)^{1-1/q}\longrightarrow\kappa^{1-1/q},
 \qquad t\longrightarrow t_*>0 .
\]
Choose $\eps_0>0$ so small that $(1+\eps_0)(z_{\alpha/2}+t_*/128)<z_{\alpha/2}+t_*/32$. Then \eqref{eq:narrow} and \eqref{eq:extend} give, for large $n$,
\[
 (1+\eps_0)\sigma c_R
 \le(1+\eps_0)(z_{\alpha/2}+t/128+C/n)\le h_0 .
\]
Since the loss in \eqref{eq:joint} is bounded away from zero, uniformly over all procedures,
\begin{align*}
 \Prb\{\mu\in I,\ W_P(I)\le(1+\eps_0)c_R\}
 &\le\Prb\{\mu_{1:d_0}\in I_{1:d_0},\ H\le h_0\}\\
 &\le p-c
\end{align*}
for some $c>0$. This contradicts the lower bound $p-o(1)$ on the same average probability implied by \eqref{eq:first}.

For a fixed multiplicative allowance, a shift bounded away from zero may no longer suffice. We will choose $d_0$ so that the width constraint forces $2H<t$.

Suppose $\log d/n^{\gamma_q}\to\infty$. We can now choose $d_0$ large enough that $t$ diverges while $\log d_0=o(n)$. Specifically, let
\[
 d_0=\min\{d,\lfloor\exp(n^{(1+\gamma_q)/2})\rfloor\}.
\]
Then $2d_0\ge n$ eventually and $\log d_0/n^{\gamma_q}\to\infty$. By \eqref{eq:power}, \eqref{eq:shift}, \eqref{eq:narrow} and \eqref{eq:extend},
\begin{align*}
 \Delta_{n,d_0}&\asymp\big(\log d_0/n^{\gamma_q}\big)^{1-1/q}\longrightarrow\infty,
 \qquad t\longrightarrow\infty,\\
 H&\le M\sigma c_R\le M\sigma(2z_{\alpha/2}+O(n^{-1}))<t/2
\end{align*}
on $\{W_P(I)\le Mc_R\}$ for each fixed $M<\infty$ and all large $n$. If simultaneous coverage also holds, the first $d_0$ intervals are nonempty and bounded. If $\widehat J\ne J$, the midpoint inequalities preceding \eqref{eq:intersection} would then imply $t\le 2H$, a contradiction. Thus simultaneous coverage on this event requires $\widehat J=J$. Since the worst-case probability cannot exceed the average under the prior, \eqref{eq:identify} yields
\[
 \sup_I\inf_P\Prb_P\{\mu\in I,\ W_P(I)\le M c_R\}
 \le\sup_{\widehat J}\Prb(\widehat J=J)=o(1).
\]
This proves \eqref{eq:far}. If $\log d/n^{\gamma_q}$ is unbounded, it tends to infinity along a subsequence, which rules out \eqref{eq:first} with $1+\eps$ replaced by any fixed $M<\infty$.
\end{proof}

\appendix
\section{Calibration by the sample correlation matrix}\label{sec:emp}

Lemma~\ref{lem:emp} compares a random critical value with a fixed one. We first show that the estimated Gaussian critical value $c_{\hR}$ is concentrated near a deterministic number. Concentration alone does not tell us where this number lies. We locate it by applying Lemma~\ref{lem:sum} twice to the same randomly signed sum, once conditionally on the sample and once unconditionally. The proof of Lemma~\ref{lem:sum} in Appendices~\ref{sec:sum}--\ref{sec:middle} uses only the preliminary Gaussian estimates below.

It is convenient to start with the original columns. Removing one row can only decrease a smoothed Gaussian quantile for these columns. Centering and normalizing would destroy this monotonicity, so we postpone both operations. To pass back to the sample correlation matrix we will need a bound on how much a quantile changes when each column moves a short distance.

Given vectors $v_1,\ldots,v_d$ in a Euclidean space (allowing repeated vectors and arbitrary linear dependence), let $w_1,\ldots,w_m$ denote $v_1,\ldots,v_d,-v_1,\ldots,-v_d$ with $m=2d$. For standard Gaussian $g$, put
\[
 M=\max_{j\le m} w_j^\top g,\qquad F(t)=\Prb(M\le t),\qquad c=Q_p(M).
\]
Whenever $1/4\le|v_j|\le3$ for all $j$, each $w_j^\top g$ has a bounded density, so $F$ is continuous with $F(c)=p$, symmetry of the sign pairs gives $c>0$, and a union bound yields $c\lesssim_p\sqrt{\log m}$.

For the smoothing step, following \citet[(12)--(13)]{CCKK} and \citet[(3.6)--(3.8)]{He}, we use
\[
 f_h(x)=\left(1+\sum_{j=1}^m e^{x_j/h}\right)^{-1},\qquad
 a_j(x)=-\pp_j f_h(x),\qquad h>0 .
\]
Write $V=(w_j^\top g)_{j\le m}$ and $F_h(t)=\E f_h(V-t\one)$. This function increases strictly from zero to one. Let $z_h$ denote the unique solution to $F_h(z_h)=p$.

\begin{lemma}[Perturbations of a Gaussian quantile]\label{lem:qpert}
Suppose $1/4\le|v_j|\le3$ for all $j\le d$. Then there is a constant $\kappa_p>0$ such that, for every $0<u\le1$,
\begin{equation}\label{eq:increment}
 \min\{F(c+u)-p,\ p-F(c-u)\}\ge \kappa_pu .
\end{equation}
For $0<h\le c_p$, the smoothed quantile satisfies
\begin{equation}\label{eq:softq}
 |z_h-c|\le 5h\log m+C_phm^{-3}.
\end{equation}
At $V-z_h\one$ the gradient bound
\[
 \sum_j|\E[g a_j(V-z_h\one)]|\lesssim_p F_h'(z_h)\sqrt{\log m}
\]
also holds. Finally, if $1/2\le|v_j|\le2$ and $\max_j|v_j-v'_j|\le b_0\le1/4$, then
\begin{equation}\label{eq:lip}
 \left|Q_p\left(\max_{j\le d}|{v'_j}^\top g|\right)
       -Q_p\left(\max_{j\le d}|v_j^\top g|\right)\right|
 \lesssim_p b_0\sqrt{\log(2d)} .
\end{equation}
\end{lemma}
\begin{proof}
Since $g\mapsto M(g)$ is $3$-Lipschitz, the $u/3$-neighborhoods of $\{M\le c\}$ and $\{M\le c-u\}$ lie inside $\{M\le c+u\}$ and $\{M\le c\}$, respectively. With $a=\Phi^{-1}(p)$, Borell's Gaussian isoperimetric inequality \citep[Theorem~3.1]{Borell} gives
\begin{align*}
 F(c+u)-p&\ge\Phi(a+u/3)-\Phi(a)\ge \kappa_p u,\\*
 p-F(c-u)&\ge\Phi(a)-\Phi(a-u/3)\ge \kappa_p u
\end{align*}
(the second line being automatic if $F(c-u)=0$), proving \eqref{eq:increment} (compare~\citealp[Lemma~D.3]{Zin} and~\citealp[Assumption~1 and Lemma~1]{Kenioua}). Moreover, restricting the Gaussian density to the convex set $\{(g,t):w_j^\top g\le t,\ j\le m\}$ and applying Pr\'ekopa's theorem \citep[Theorem~6]{Prekopa} (see also~\citealp[Theorem~3.3]{Logconcave}) shows that $F$ is log-concave.

To estimate the smoothing error, note first that
\begin{equation}\label{eq:soft}
 0\le a_j(x)=-\pp_j f_h(x)
 =\frac{e^{x_j/h}}{h(1+\sum_{k=1}^m e^{x_k/h})^2}
 =h^{-1}f_h(x)^2e^{x_j/h}\le h^{-1}e^{-|x_j|/h}.
\end{equation}
For a random vector $V$ in $\R^m$ with $M_V=\max_j V_j$, $T(t)=\Prb(M_V>t)$, and $T_h(t)=1-\E f_h(V-t\one)$, suppose $\sup_{j,y}\Prb(|V_j-y|\le h)\le Ch$. A union bound over $j$ and summation over intervals of length $h$ give $\sup_y\E e^{-|M_V-y|/h}\le Cmh$. With $b=5h\log m$ (so $e^{-b/h}=m^{-5}$),
\begin{align*}
 \E[f_h(V-t\one)\one_{\{M_V>t+b\}}]
 &\le e^{-b/h}\E e^{-|M_V-t-b|/h}\le Chm^{-4},\\
 \E[(1-f_h(V-t\one))\one_{\{M_V\le t-b\}}]
 &\le m e^{-b/h}\E e^{-|M_V-t+b|/h}\le Chm^{-3},
\end{align*}
which implies
\begin{equation}\label{eq:smooth}
 T(t+b)-Chm^{-3}\le T_h(t)\le T(t-b)+Chm^{-3}.
\end{equation}
For the Gaussian vector $V$ in the lemma, \eqref{eq:smooth} applies to $T_h=1-F_h$ and $T=1-F$. Choose $C_p>C/\kappa_p$, with $C$ from \eqref{eq:smooth}, and then take $c_p$ small enough that $u=C_phm^{-3}\le1$ whenever $0<h\le c_p$. At $z_h$, \eqref{eq:increment} and \eqref{eq:smooth} yield
\begin{align*}
 F(z_h-b)&\le p+Chm^{-3}<F(c+u)\implies z_h-c<b+u,\\
 F(z_h+b)&\ge p-Chm^{-3}>F(c-u)\implies z_h-c>-b-u,
\end{align*}
proving \eqref{eq:softq}.

To control the effect of moving the columns, we will differentiate the equation $F_h(z_h)=p$. This requires a lower bound on the slope of $F_h$ and an upper bound on its derivatives with respect to the columns.

At $x=V-z_h\one$, put $a_j=a_j(x)$ and $f=F_h'(z_h)=\sum_j\E a_j$ ($0<h\le c_p$). The sign pairs give $F_h(t)\le e^{t/h}$ ($z_h\ge h\log p$), while a Gaussian union bound and \eqref{eq:smooth} give $F_h(t_0)\ge(1+p)/2$ at $t_0=C_p(\sqrt{\log m}+h\log m)$ for small $c_p$. By Pr\'ekopa's theorem, $\log F_h$ is concave, whence
\begin{align*}
 \frac fp&\ge\frac{\log((1+p)/(2p))}{t_0-z_h}
 \ge\frac{\log((1+p)/(2p))}{t_0-h\log p},\\
 f^{-1}&\lesssim_p\sqrt{\log m}+h\log m\lesssim_p\log m .
\end{align*}
We next control the numerator that will arise in implicit differentiation. For $|u|\le1$ and $\lambda>0$, completing the square in the Gaussian density and using \eqref{eq:soft} and $|w_j|^2\ge1/16$ give (compare \citealp[Lemma~6.1]{He})
\[
 \E[a_j e^{\lambda|u^\top g|}]
 \le e^{\lambda^2/2}\sum_{\pm}
 \E\!\left[h^{-1}e^{-|w_j^\top(g\pm\lambda u)-z_h|/h}\right]
 \le C e^{\lambda^2/2}.
\]
The measure $a_j\,\dd\Prb/f$ on pairs $(g,j)$ has total mass one. Under this measure, Jensen's inequality applied to $\exp(\lambda|u_j^\top g|)$ with $|u_j|\le1$ and $\lambda=\sqrt{\log m}$ gives
\begin{equation}\label{eq:grad}
 \frac{\sum_j|\E[g a_j]|}{f}
 \le \sup_{|u_j|\le1}\frac{\sum_j \E[a_j|u_j^\top g|]}{f}
 \le\frac{\log(Cm/f)}{\lambda}+\frac{\lambda}{2}
 \lesssim_p\sqrt{\log m}.
\end{equation}

Finally, if $1/2\le|v_j|\le2$ and $\max_j|v_j-v'_j|\le b_0\le1/4$, linear interpolation on $[0,1]$ keeps $|w_j|\in[1/4,3]$ with $|\dot w_j|\le b_0$. Implicitly differentiating $F_h(z_h)=p$ via \eqref{eq:soft} and \eqref{eq:grad} yields
\[
 |\dot z_h|=\frac{|\sum_j \dot w_j^\top\E[g a_j]|}{f}\lesssim_p b_0\sqrt{\log m},
\]
and integrating over $[0,1]$ as $h\downarrow0$ via \eqref{eq:softq} proves \eqref{eq:lip}.
\end{proof}

\begin{proof}[Proof of Lemma~\ref{lem:emp}]
We first bound the effect of setting a single row to zero. We need both a bound for each row and a bound for the sum of squared changes across all rows.

Write $X=(\xi_{ij})$, $w_j=v_j$, $w_{j+d}=-v_j$ ($j\le d$), and take $g\sim N(0,I_N)$ independent of $X$. Set
\[
 h=\delta\sqrt{t/\log m},\qquad
 \mathcal F_X(u)=\E_g f_h((w_j^\top g-u)_{j\le m}),\qquad \mathcal F_X(Z)=p ,
\]
so $\delta\le h\le c_p$ and $h\log m=\delta\sqrt{t\log m}$. Let $Z_i$ solve the same equation after setting row $i$ to zero. Fixing $X$, define
\[
 H_i(u,y)=\E_{g_{-i}} f_h\left(\left(w_{ij}y+
            \sum_{k\ne i}w_{kj}g_k-u\right)_{j\le m}\right),
 \qquad H(y)=H_i(Z,y),\quad f=\mathcal F_X'(Z).
\]
For $Y\sim N(0,1)$, $\E H(Y)=p=H_i(Z_i,0)$. By Pr\'ekopa's theorem, $H_i$ is jointly log-concave in $(u,y)$. By symmetry, $H_i(u,\cdot)$ is even and non-increasing on $[0,\infty)$, so
\[
 H_i(u,0)\ge\mathcal F_X(u),\qquad Z_i\le Z,\qquad
 b_i:=-\E[YH'(Y)]/f\ge0 .
\]
The tangent plane to $\log H_i$ at $(Z,y)$ bounds $\log H_i(Z_i,0)=\log p$ from above. After we multiply by $H(y)$ and average at $y=Y$ (with $\E\pp_u H_i(Z,Y)=f$), we obtain
\begin{align*}
 (Z-Z_i)f&=\E[(Z-Z_i)\pp_u H_i(Z,Y)]
 \le\E[-YH'(Y)+H(Y)\log(H(Y)/p)]\\
 &\le b_i f+p\log(H(0)/p)\le b_i f+H(0)-p .
\end{align*}
It thus suffices to bound $H(0)-p$ by a constant times $b_i f$. We do this by comparing the average decrease of $H$ with a weighted integral of its derivative.

Let $\varphi=\Phi'$ denote the standard normal density. Pick $a>0$ depending only on $p$ with $\Prb(|Y|\le a)\le p/2$, so $p=\E H(Y)\le p/2+H(a)$ and $H\ge p/2$ on $[0,a]$. Writing $\ell=-\log H$ (with $\ell'$ nondecreasing), pairing $y$ with $a-y$ on $[0,a]$, and using $1-\Phi(y)\le\varphi(y)/y$ on $[a,\infty)$ give
\begin{align*}
 \int_0^a y(-H'(y))\varphi(y)\dd y
 &\gtrsim_p\int_0^a y\ell'(y)\dd y
 \ge\tfrac a2\{\ell(a)-\ell(0)\}\gtrsim_p H(0)-H(a),\\*
 \int_a^\infty(H(a)-H(y))\varphi(y)\dd y
 &=\int_a^\infty(-H'(y))(1-\Phi(y))\dd y
 \lesssim_p\int_a^\infty y(-H'(y))\varphi(y)\dd y ,
\end{align*}
whence $H(0)-p\le H(0)-H(a)+2\int_a^\infty(H(a)-H(y))\varphi(y)\dd y\lesssim_p b_i f$. 

For an individual row we use a second derivative bound. From \eqref{eq:soft}, $|D_v\log a_j|\le3\sn v/h$ implies $|D_v^2 f_h|\le3h^{-1}\sn v^2\sum_j a_j$. We take $v=(w_{ij})_{j\le m}$ and evaluate all $a_j$ at $(w_k^\top g-Z)_{k\le m}$. Integration by parts in $Y$ gives
\begin{equation}\label{eq:delete}
 0\le Z-Z_i\lesssim_p b_i
 =\frac{\sum_j w_{ij}\E_g[g_i a_j]}{f}
 =-\frac{\E H''(Y)}{f}\lesssim\frac{\delta^2}{h}.
\end{equation}
Summing the squares of these individual bounds would introduce a factor $N$. We instead use the gradient estimate \eqref{eq:grad} before summing. On $\mathcal A=\{1/2\le|v_j|\le2,\ j\le d\}$, the Euclidean triangle inequality over $i$ gives
\begin{equation}\label{eq:square}
 \left(\sum_i b_i^2\right)^{1/2}
 \le\delta\frac{\sum_j|\E_g[g a_j]|}{f}
 \lesssim_p\delta\sqrt{\log m}\qquad\text{on }\mathcal A .
\end{equation}

\pdfbookmark[2]{Concentration and the location of the critical value}{location}
The squared changes are controlled on $\mathcal A$. To apply the concentration inequality we must also control the contribution of $\mathcal A^c$ after exponential weighting. We therefore truncate the smoothed quantile at a level it cannot exceed on $\mathcal A$.

Since $Z\le C_p\sqrt{\log m}$ on $\mathcal A$ by \eqref{eq:softq}, cap $Z,Z_i$ at $C_p\sqrt{\log m}$ to form $Z^*,Z_i^*$ and set $d_i=Z^*-Z_i^*$. By \eqref{eq:delete}, \eqref{eq:square}, and Bernstein's inequality (using $\sum_i\Var(\xi_{ij}^2)\le\delta^2$),
\[
 0\le d_i\le C_p\delta^2/h,\qquad
 \one_{\mathcal A}\sum_i d_i^2\le C_p\delta^2\log m,\qquad
 \Prb(\mathcal A^c)\le me^{-c/\delta^2}.
\]
Because $h\log p\le Z^*\le C_p\sqrt{\log m}$, for $|\lambda|\le c_p h/\delta^2$ we have $\sup e^{\lambda Z^*}/\inf e^{\lambda Z^*}\le\exp(C_p\sqrt t/\delta)$. Using $Nm\le e^t$, $\delta^4/h^2\le\delta^2$, and small $\delta\sqrt t$ gives
\begin{equation}\label{eq:tilt}
 \frac{\E[e^{\lambda Z^*}\sum_i d_i^2]}{\E e^{\lambda Z^*}}
 \le C_p\delta^2\log m+
 C_pNm\frac{\delta^4}{h^2}
 \exp\left(C_p\frac{\sqrt t}{\delta}-\frac c{\delta^2}\right)
 \lesssim_p\delta^2\log m .
\end{equation}
Each $Z_i^*$ depends only on the rows other than $i$. Writing $\Ent(V)=\E[V\log V]-\E V\log\E V$, we apply the modified log-Sobolev inequality of Boucheron, Lugosi and Massart~\citeyearpar[Theorem~2]{BLM09}. For $0<|\lambda|\le c_p h/\delta^2$, taking $c_p$ small enough that $|\lambda d_i|\le1$ and using \eqref{eq:tilt}, we obtain
\begin{align*}
 \Ent(e^{\lambda Z^*})
 &\le \E\!\left[e^{\lambda Z^*}\sum_i(e^{-\lambda d_i}-1+\lambda d_i)\right]
 \lesssim_p\lambda^2\delta^2\log m\,\E e^{\lambda Z^*},\\
 \frac{\dd}{\dd\lambda}\left(\frac{\log\E e^{\lambda Z^*}}{\lambda}\right)
 &=\frac{\Ent(e^{\lambda Z^*})}{\lambda^2\E e^{\lambda Z^*}}
 \lesssim_p\delta^2\log m .
\end{align*}
The quotient in the derivative tends to $z_*=\E Z^*$ at zero. For $\lambda>0$ integrate from $0$ to $\lambda$, and for $\lambda<0$ from $\lambda$ to $0$. Multiplying by $\lambda$ with the appropriate sign gives $\log\E e^{\lambda(Z^*-z_*)}\lesssim_p\lambda^2\delta^2\log m$. Evaluating the Chernoff bound at $\lambda=\pm\lambda_0 h/\delta^2$ (small $\lambda_0>0$, using $h^2\log m/\delta^2=t$) and picking $D_p$ with $\lambda_0 D_p\ge C_p\lambda_0^2+9$ yields, via $t\ge\log2$,
\begin{equation}\label{eq:concentration}
 z_*=\E Z^*,\qquad
 \Prb\{|Z^*-z_*|>D_p h\log m\}\le 2e^{(C_p\lambda_0^2-\lambda_0 D_p)t}\le e^{-8t}.
\end{equation}

We can now undo the smoothing and normalize the columns. Applying Bernstein's inequality to $\xi_{ij}^2-\E\xi_{ij}^2$ and $\xi_{ij}$ (with $1=\sum_i\E\xi_{ij}^2\le N\delta^2$) yields, except on an event of probability at most $4de^{-10t}\le e^{-8t}$,
\begin{equation}\label{eq:norms}
 \max_j\big||v_j|-1\big|\lesssim\delta\sqrt t,\qquad
 \max_j|v_j^\circ-v_j|=N^{-1/2}\sn S
 \lesssim\sqrt{t/N}\le\delta\sqrt t .
\end{equation}
On \eqref{eq:norms}, $\mathcal A$ holds, $Z^*=Z$, every $v_j^\circ\ne0$, and both $v_j/|v_j|$ and $v_j^\circ/|v_j^\circ|$ (with Gram matrices $R_X$ and $\hR$) lie within $C\delta\sqrt t\le1/4$ of $v_j$. By \eqref{eq:softq}, \eqref{eq:lip}, and \eqref{eq:concentration}, outside an event $\mathcal E_0^c$ of probability at most $2e^{-8t}$, both \eqref{eq:norms} and
\begin{equation}\label{eq:center}
 |c_{R_X}-z_*|+|c_{\hR}-z_*|\lesssim_p h\log m
\end{equation}
hold simultaneously.

The two Gaussian critical values $c_{R_X}$ and $c_{\hR}$ are now close to $z_*$. To identify its location, we need a statistic whose conditional covariance reflects the observed columns and whose unconditional covariance is $R$. Independent signs achieve this without changing the column lengths.

Let $\epsilon_i$ be i.i.d.\ Rademacher random variables independent of $X$ and set $S^\epsilon=\sum_i\epsilon_i\xi_i$ \citep[Appendix~E, proof of Theorem~3.2, Step~2]{Moderate}.

On $\mathcal E_0$, conditionally on $X$, the rows $(\epsilon_i\xi_{ij}/|v_j|)_{j\le d}$ are independent and centered with maximum norm at most $2\delta$, and their sum has conditional covariance $R_X$. Putting $D=\max_j|S^\epsilon_j|/|v_j|$, $r=\max_j\big||v_j|-1\big|$, and $u_\pm=c_{R_X}\pm2C_p\delta\log m$, we have from \eqref{eq:norms}, \eqref{eq:center}, and $h\ge\delta$,
\begin{align*}
 (1-r)D&\le\sn{S^\epsilon}\le(1+r)D,\qquad
 rc_{R_X}\lesssim_p\delta\sqrt{t\log m}=h\log m,\\
 (1+r)u_+&\le z_*+K_p h\log m,\qquad
 (1-r)u_-\ge z_*-K_p h\log m
\end{align*}
for large $K_p$. Applying Lemma~\ref{lem:sum} conditionally on $X\in\mathcal E_0$ (noting $\{\sn{S^\epsilon}\le z_*-K_ph\log m\}\subseteq\{D\le u_-\}$) gives, after adjusting constants,
\begin{align*}
 \Prb_\epsilon\{\sn{S^\epsilon}\le z_*+C_p h\log m\mid X\}
 &\ge p+c_p\min\{\delta\log m,1\},\\
 \Prb_\epsilon\{\sn{S^\epsilon}\le z_*-C_p h\log m\mid X\}
 &\le p-c_p\min\{\delta\log m,1\}.
\end{align*}
Averaging over $X$ changes either bound by at most the probability of $\mathcal E_0^c$. Since $N\ge\delta^{-2}$ is large for small $\delta\sqrt t$,
\[
 \Prb(\mathcal E_0^c)\le2e^{-8t}\le2(Nm)^{-8}
 <c_p N^{-1/2}\le c_p\min\{\delta\log m,1\}.
\]
The unconditional probabilities therefore remain strictly above and below $p$, respectively.

The same signed sum also has an unconditional quantile close to $c_R$. Applying Lemma~\ref{lem:sum} unconditionally to the independent rows $\epsilon_i\xi_i$ (each bounded by $\delta$ in maximum norm and with $\Cov(S^\epsilon)=R$) and combining with \eqref{eq:center} yields
\begin{align*}
 |z_*-Q_p(\sn{S^\epsilon})|&\lesssim_p h\log m,\qquad
 |Q_p(\sn{S^\epsilon})-c_R|\lesssim_p\delta\log m,\\
 |c_{\hR}-c_R|&\le|c_{\hR}-z_*|+|z_*-Q_p(\sn{S^\epsilon})|+|Q_p(\sn{S^\epsilon})-c_R|\lesssim_p h\log m .
\end{align*}
Together with \eqref{eq:norms} and $2e^{-8t}\le e^{-5t}$, this proves Lemma~\ref{lem:emp}.
\end{proof}

\section{Quantile comparison at moving thresholds}\label{sec:sum}

Set $m=2d$ and $F(t)=\Prb(\sn{G_R}\le t)$. In the case of small $\delta\log m$, the upper tail estimate in Lemma~\ref{lem:sum} will follow from a comparison that retains the actual gain in Gaussian coverage. For $B=C_0\delta\log m$ with $C_0$ sufficiently large, our aim is to show that
\[
 \Prb(\sn S\le c_R+5B)\ge p+\tfrac12\{F(c_R+B)-p\}.
\]
The gain in braces is at least a constant times $B$ by \eqref{eq:increment} when $B\le1$. It can be much larger. Keeping it in this form lets us control the comparison error in terms of the very same probability. We will also need a bound on the other side of $c_R$ to locate the quantile in Appendix~\ref{sec:emp}.

The argument follows the interpolation of \citet[Section~4]{GZ}. The threshold moves as the Gaussian vector is gradually replaced by the original sum. Its motion cancels a derivative in the comparison bound. The remaining term involves the probability that the Gaussian maximum falls in a short interval. The derivative estimates in Appendices~\ref{sec:entropy}--\ref{sec:middle} build on \citet[Appendices~G and~H]{CCKK} and \citet[Sections~3--5]{He}.

We first explain why it suffices to study small $\delta\log m$. Suppose \eqref{eq:sum} holds at every fixed level whenever $\delta\log m$ is sufficiently small, and fix $\eta_p\in(0,1)$ so that it applies simultaneously at $p$, $p_-=p/2$, and $p_+=(1+p)/2$ whenever $\delta\log m\le\eta_p$. When $\delta\log m>\eta_p$, we add the same independent noise to every coordinate and rescale to unit variance. Rescaling reduces the bound on each summand. Using a common noise keeps the change in the maximum under control regardless of the dimension. Set
\begin{align*}
 b&=\delta\log m/\eta_p,&
 \ell&=\lceil b^2/\delta^2\rceil,&
 W&=\ell^{-1/2}\sum_{i=1}^\ell\epsilon_i,\\
 S'&=\frac{S+bW\one}{\sqrt{1+b^2}},&
 G'&=\frac{G_R+bg\one}{\sqrt{1+b^2}},
\end{align*}
for i.i.d.\ Rademacher random variables $\epsilon_i$ and $g\sim N(0,1)$ independent of the rows and $G_R$. Because $b/\sqrt\ell\le\delta$, the vector $S'$ is a sum of independent centered vectors bounded in maximum norm by $\delta'=\delta/\sqrt{1+b^2}$. The sum has covariance $\Cov(G')$ with unit diagonal, and $\delta'\log m\le\eta_p$.

Since $\sn{G_R}$ is a $1$-Lipschitz function of a standard Gaussian vector, the Gaussian Poincar\'e inequality yields $\Var(\sn{G_R})\le1$, and Chebyshev's inequality gives $|\E\sn{G_R}-c_R|\lesssim_p1$. Because adding $bg\one$ alters the maximum by at most $b|g|$ and $b>1$, another application of Chebyshev's inequality gives
\begin{align*}
 \E(\sn{G_R+bg\one}-c_R)^2
 &\le2\E(\sn{G_R}-c_R)^2+2b^2\lesssim_p1+b^2,\\
 \left|\sqrt{1+b^2}\,Q_{p_\pm}(\sn{G'})-c_R\right|
 &\lesssim_p 1+b\lesssim_p\delta\log m .
\end{align*}
Since $\E W^2=1$, we can choose $A_p$ so that $\Prb(|W|>A_p)\le\min(p,1-p)/4$. On $\{|W|\le A_p\}$ we have $|\sqrt{1+b^2}\sn{S'}-\sn S|\le bA_p\lesssim_p\delta\log m$.

Writing $q_\pm=Q_{p_\pm}(\sn{G'})$ and using $\sqrt{1+b^2}\delta'=\delta$, we may choose $C_p$ large enough that on $\{|W|\le A_p\}$,
\begin{align*}
 \sn{S'}\le q_++C_{p_+}\delta'\log m
 &\ \Longrightarrow\ \sn S\le c_R+C_p\delta\log m,\\
 \sn S\le c_R-C_p\delta\log m
 &\ \Longrightarrow\ \sn{S'}\le q_--C_{p_-}\delta'\log m .
\end{align*}
Applying the assumed bounds in \eqref{eq:sum} to $S'$ at $p_+$ and $p_-$ and accounting for $\{|W|>A_p\}$ yields
\begin{align*}
 \Prb(\sn S\le c_R+C_p\delta\log m)&\ge p_+-(1-p)/4=p+(1-p)/4,\\
 \Prb(\sn S\le c_R-C_p\delta\log m)&\le p_-+p/4=p-p/4 ,
\end{align*}
which gives \eqref{eq:sum} with fixed margins. Henceforth we fix $p$ and take $\delta\log m$ sufficiently small depending only on $p$.

To handle absolute values, we include both signs of every coordinate. Set $\eta_i=(\xi_i,-\xi_i)\in\R^m$ and factor the covariance matrix of $\sum_i\eta_i$ (allowing singular $R$) as
\[
 \Omega=(\rho_{jk})_{j,k\le m}=\sum_i\E\eta_i\eta_i^\top=UU^\top,
 \qquad U=(u_1,\ldots,u_m)^\top.
\]
Here $r=\rank\Omega$ and $u_j\in\R^r$ has norm one. We gradually remove rows by multiplying them by Bernoulli variables, as in \citet[Section~4, display before (17)]{Aronow} and \citet[(3.3)--(3.4)]{He}. The Gaussian component replaces the covariance of the removed terms. Near the original sum we also keep the coefficient of the third moments constant so that the cubic term in the derivative vanishes.

We use the two stages of \citet[Sections~4.1--4.2]{GZ}, parametrized by $2s$ on $[0,1/2]$ and $2s-1$ on $[1/2,1]$. The two independent Gaussian terms in that construction have sum with covariance $s\Omega$. For each $s\in[0,1]$, let $B_i\sim\Bern(\varpi_s)$ be mutually independent and independent of the rows. With $g\sim N(0,I_r)$ independent of both, put
\begin{equation}\label{eq:path}
 \begin{aligned}
 (a_s,\varpi_s)&=
 \begin{cases}
 ((1-s)^{-1},(1-s)^3),&0\le s\le1/2,\\
 (2\sqrt{2(1-s)},1/8),&1/2\le s\le1,
 \end{cases}\\
 M_s&=a_s\sum_i B_i\eta_i,\qquad V_s=M_s+\sqrt s\,Ug .
 \end{aligned}
\end{equation}
The two formulas agree at $s=1/2$. Since $\varpi_s a_s^2=1-s$, $\Cov(V_s)=\Omega$ along the whole path. Also $\varpi_s a_s^3=1$ on $[0,1/2]$, the identity used in Appendix~\ref{sec:middle}. The comparison starts at the Gaussian end $s=1$, where $\max_j V_{1j}\stackrel{\mathrm d}{=}\sn{G_R}$, and ends at $s=0$, where $\max_j V_{0j}=\sn S$.

We now use the smoothing function $f_h$ from Appendix~\ref{sec:emp} with $h=A\delta$ for a large absolute constant $A$. Set
\[
 T_s(t)=1-\E f_h(V_s-t\one),\qquad
 (\av_b T)(t)=\frac1b\int_t^{t+b}T(u)\dd u\qquad(b>0).
\]
The estimates on the two ends of the path use different sources of regularity. Near zero we use smoothing at scale $h$. Farther from zero we can use the Gaussian component of scale $\sqrt s$. The regularization bounds in Appendix~\ref{sec:entropy}, following \citet[p.~20 and Appendices~G and~H]{CCKK}, use $\sqrt s/h\le m^3$ near $0$ and $s^{-1/2}\le m^3$ away from $0$, splitting $[0,1]$ at
\[
 s_+=m^{-6},\qquad s_-=\min\{h^2m^6,s_+\} .
\]
If $s_-=s_+$, each outer interval retains its own auxiliary functions at the shared endpoint. If $h<m^{-6}$, neither estimate covers the whole interval $[s_-,s_+]$. We then compare the original smoothed tails at its endpoints. For $0<s<1$, set
\begin{equation}\label{eq:speed}
 w_s=2\sqrt{\frac{s}{\log m}},\qquad
 k_s=C\delta\left(\frac{\log m}{\sqrt{s(1-s)}}+
             \frac{\one_{\{s\le h^2m^6\}}}{h^2m^6}\right),
 \qquad\int_0^1 k_s\dd s\lesssim\delta\log m ,
\end{equation}
where the integral bound holds because the first kernel integrates to $\pi\log m$ and the second to at most $1$.

The integral of $k_s$ controls the continuous part of the threshold displacement. We allow a separate jump when crossing the intermediate interval. The next lemma gives the differential inequality that determines its speed.

\begin{lemma}[Smoothed tails]\label{lem:path}
On each of $[0,s_-]$ and $[s_+,1]$ there exist functions $T_s^-(t),\allowbreak T_s^+(t)$, decreasing in $t$, jointly continuous in $(s,t)$, and $C^1$ on the open subintervals obtained by splitting at $1/2$, such that for $R_*=Ch\log m$,
\begin{equation}\label{eq:bracket}
 T_s(t+R_*)\le T_s^-(t)\le T_s(t)\le T_s^+(t)\le T_s(t-R_*).
\end{equation}
On these open pieces, for $\sigma=\pm1$ and $b\ge R_*$,
\begin{equation}\label{eq:trans}
 -\sigma\pp_s\av_bT_s^\sigma(t)
 \le k_s\left(1-\pp_t\av_bT_s^\sigma(t)
       +\frac{\av_bT_s^\sigma(t)-\av_bT_s^\sigma(t+w_s)}{w_s}\right).
\end{equation}
Across the intermediate interval $[s_-,s_+]$, the original tails satisfy
\begin{equation}\label{eq:gap}
 \sup_t|T_{s_+}(t)-T_{s_-}(t)|\le C\delta .
\end{equation}
\end{lemma}

Throughout, we take $R_*\ge5h\log m$. Appendices~\ref{sec:entropy} and~\ref{sec:faces} construct $T_s^\pm$ by adapting the implicit entropy correction in~\citet[Proposition~H.1]{CCKK} and~\citet[Sections~4--5]{He} (compare also~\citealp[Lemma~3.2 and Section~7]{He} for averaging over moving thresholds), retaining the threshold derivative and forward difference in \eqref{eq:trans} until both tails can be compared with the probability that the Gaussian maximum lies near $c_R$. Appendix~\ref{sec:middle} proves \eqref{eq:gap} via the projection estimates and angle decomposition of~\citet[Appendix~G]{CCKK}. Neither $k_s$ nor the difference quotient is needed at $s=0,1$, and $T_s^\pm$ are continuous across $s=1/2$.

\begin{proof}[Proof of Lemma~\ref{lem:sum} subject to Lemma~\ref{lem:path}]
There are two terms to control besides the constant in \eqref{eq:trans}. The threshold derivative can be canceled by moving the threshold. To see how much motion is needed, we first separate off a second copy of that derivative from the forward difference.

For continuous non-increasing $T$ and $b,w>0$, cancellation gives
\begin{align}
 \frac{\av_b T(t)-\av_b T(t+w)}w
 &=\frac1{bw}\int_0^{b\wedge w}\{T(t+u)-T(t+(b\vee w)+u)\}\dd u \nonumber\\
 &\le\frac{T(t)-T(t+b)}{b\vee w}+\frac{T(t+b)-T(t+b+w)}{b\vee w} \nonumber\\
 &\le -\pp_t\av_b T(t)+\frac{T(t+b)-T(t+b+w)}{b\vee w}.\label{eq:strip}
\end{align}
We compare the two tails after averaging over intervals of different lengths. The longer interval on the lower side leaves room for the two thresholds to move in opposite directions. We take $B=C_0\delta\log m\ge R_*$, $\Uavg_s=\av_B T_s^+$, and $\Lavg_s=\av_{4B} T_s^-$. Monotonicity and \eqref{eq:bracket} yield
\[
 T_s^\sigma(t+b)-T_s^\sigma(t+b+w)\le\Uavg_s(t+b-B)-\Lavg_s(t+b+w)\qquad(\sigma=\pm1).
\]
As we move from $s=1$ to $s=0$ we therefore use speed $2k_s$. Starting from $v(1)=0$, define $v(s)=v(s_0)+2\int_s^{s_0}k_u\dd u$ on each outer interval with right endpoint $s_0$, with jump $v(s_-)=v(s_+)+2R_*$ (keeping two copies if $s_-=s_+$). Splitting open pieces at $1/2$ and at interior $h^2m^6$ gives $v'=-2k_s$, and by \eqref{eq:speed} we choose $C_0$ large enough that
\[
 0\le v(s)\le v(0),\qquad
 v(0)+2R_*\le 2\int_0^1 k_s\dd s+4R_*\le B/8 .
\]

For a fixed $a\in\R$ consider $D_s(t)=\av_b T_s^\sigma(t)$ for $(\sigma,t,b)=(1,x+v(s),B)$ ($x\ge a+B$) and $(-1,y-v(s),4B)$ ($y\ge a$). By \eqref{eq:trans} and \eqref{eq:strip}, the $-\pp_t D_s(t)$ terms cancel against $2k_s\pp_t D_s(t)$, yielding
\begin{align}
 \frac{\dd}{\dd(1-s)}\{\sigma D_s(t)\}
 &=-\sigma\pp_s D_s(t)+2k_s\pp_t D_s(t) \nonumber\\*
 &\le k_s\left(1+\frac{\Uavg_s(t+b-B)-\Lavg_s(t+b+w_s)}{b\vee w_s}\right),\label{eq:move}
\end{align}
where $t+b-B\ge a+B+v(s)$ (as $v\le B$) and $t+b+w_s\ge a-v(s)$ in both cases. Across $[s_-,s_+]$, \eqref{eq:bracket} and \eqref{eq:gap} give
\begin{align*}
 T_{s_-}^+(u+2R_*)&\le T_{s_-}(u+R_*)\le T_{s_+}(u+R_*)+C\delta\le T_{s_+}^+(u)+C\delta,\\*
 T_{s_-}^-(u-2R_*)&\ge T_{s_-}(u-R_*)\ge T_{s_+}(u-R_*)-C\delta\ge T_{s_+}^-(u)-C\delta ,
\end{align*}
adding at most $C\delta$ after averaging.

We compare the tails in \eqref{eq:move} with their values at the Gaussian endpoint. Here $s$ ranges over both closed outer intervals, with separate copies of the common endpoint if $s_-=s_+$. The largest one-sided error is
\[
 E=\sup_s\max\left\{
 \sup_{x\ge a+B}\big[\Uavg_s(x+v(s))-\Uavg_1(x)\big],\
 \sup_{y\ge a}\big[\Lavg_1(y)-\Lavg_s(y-v(s))\big]\right\}\in[0,1].
\]
At $s=1$, \eqref{eq:bracket} and \eqref{eq:smooth} give $T_1^+(u)\le1-F(u-2R_*)+C\delta$ and $T_1^-(u)\ge1-F(u+2R_*)-C\delta$. By monotonicity at $s=1$,
\begin{align*}
 \Uavg_s(t+b-B)-\Lavg_s(t+b+w_s)
 &\le 2E+\Uavg_1(t+b-B-v)-\Lavg_1(t+b+w_s+v)\\
 &\le 2E+C\delta+F(z_2)-F(z_1),
\end{align*}
where $z_1=t+b-B-v-2R_*\ge a+3B/4$ and $z_2=t+b+w_s+v+4B+2R_*\le z_1+6B+w_s$.
We shall choose a Gaussian probability $M$ separately for the upper and lower tails. We need only verify the two estimates
\[
 M\ge c_p B,\qquad F(z_2)-F(z_1)\le C_p M(1+w_s/B).
\]
Here $c_p,C_p$ are independent of $C_0$. Indeed, $(1+w_s/B)/(B\vee w_s)\le2/B$ and $\delta\lesssim B$, so \eqref{eq:move} is bounded above by $k_s\{1+C_p(E+M)/B\}$. Integrating over the open pieces and including the jump $C\delta$ gives, by \eqref{eq:speed} and $\delta\log m=B/C_0$,
\begin{equation}\label{eq:absorb}
 E\lesssim_p\delta\log m\left(1+\frac{E+M}{B}\right)
 =\frac{B+E+M}{C_0}
 \quad\Longrightarrow\quad E\le C_p M/C_0 .
\end{equation}

At the original end of the path we must remove the smoothing. At $s=0$, $\sum_i\E\eta_{ij}^2=1$ and $\sum_i\E|\eta_{ij}|^3\le\delta$ give $\sup_y\Prb(|V_{0j}-y|\le h)\lesssim h+\delta\lesssim h$ by Berry--Esseen, so \eqref{eq:smooth} yields
\[
 \Prb(\sn S>u+R_*)-C\delta\le T_0(u)\le\Prb(\sn S>u-R_*)+C\delta .
\]
After fixing $A$ and the constants in Lemma~\ref{lem:path}, we choose $C_0$ sufficiently large and then restrict $\delta\log m$ so that $7B\le1$. By \eqref{eq:increment}, $M\ge c_p B$ in both cases below, so \eqref{eq:absorb} makes $E+C'\delta\le M/32$ (where $C'\delta$ sums all endpoint errors).

For the upper tail, take $a=c_R+2B$ and $M=F(c_R+B)-p$. For this choice $z_1\ge c_R+B$. By log-concavity of $F$, for $u\ge c_R+B$,
\begin{align*}
 F'_+(u)&\le(\log F)'_+(u)\le\frac{\log F(c_R+B)-\log p}{B}\le\frac{M}{pB},\\
 F(z_2)-F(z_1)&\le\frac{M(6B+w_s)}{pB}.
\end{align*}
Using $a+2B+v(0)+R_*\le c_R+5B$ and $a+B-2R_*\ge c_R+B$,
\begin{align*}
 \Prb(\sn S>c_R+5B)
 &\le T_0(a+2B+v(0))+C\delta
  \le \Uavg_0(a+B+v(0))+C\delta\\
 &\le \Uavg_1(a+B)+E+C\delta
  \le 1-p-M+E+C'\delta\le1-p-M/2 .
\end{align*}

Taking complements gives the comparison stated at the beginning of the appendix,
\[
 \Prb(\sn S\le c_R+5B)\ge p+\frac12\{F(c_R+B)-p\}.
\]
This is the gain in coverage used in Remark~\ref{rem:prob-to-width}.

For the lower tail we use the Gaussian probability between $a+B/2$ and $c_R$, where $a=c_R-6B$. Thus $M=p-F(a+B/2)$. If $M\ge p/2$, then $F(z_2)-F(z_1)\le1\le2M/p$. Otherwise $F(a+B/2)=p-M>p/2$. The interval $[z_1,z_2]$ starts to the right of $a+B/2$. Its part below $c_R$ has mass at most $M$, and log-concavity controls the mass above $c_R$. Specifically,
\begin{align*}
 F'_+(u)&\le\frac{\log p-\log(p-M)}{c_R-a-B/2}\lesssim_p\frac{M}{B}\qquad(u\ge c_R),\\
 F(z_2)-F(z_1)&\le M+C_p\frac{M}{B}(6B+w_s)\lesssim_p M(1+w_s/B).
\end{align*}
The first sixteenth of the averaging interval $[a,a+4B]$ retains the full gain $M$ up to the smoothing error. Since $t+2R_*\le c_R$ on $[a,a+4B]$ and $t+2R_*\le a+B/2$ for $t\le a+B/4$,
\begin{align*}
 T_1^-(t)&\ge 1-F(t+2R_*)-C\delta\ge 1-p+M\one_{\{t\le a+B/4\}}-C\delta,\\
 \Lavg_1(a)&\ge 1-p+M/16-C\delta .
\end{align*}
Finally, using $a-v(0)-R_*\ge c_R-7B$,
\begin{align*}
 \Prb(\sn S>c_R-7B)
 &\ge T_0(a-v(0))-C\delta
  \ge \Lavg_0(a-v(0))-C\delta\\
 &\ge \Lavg_1(a)-E-C\delta
  \ge 1-p+M/16-E-C'\delta\ge1-p+M/32 .
\end{align*}
Taking complements and using monotonicity to replace the upper displacement $5B$ by $7B$ proves \eqref{eq:sum} subject to Lemma~\ref{lem:path}.
\end{proof}

\section{Differentiation with respect to the interpolation parameter}\label{sec:entropy}

Our goal is the differential inequality \eqref{eq:trans}. Direct differentiation of $T_s$ produces two second-order terms. One comes from the changing Gaussian covariance and the other from the rows being removed. Their leading parts cancel because the total covariance is constant. The Hessians, however, are evaluated at different arguments. Bounding their difference by a uniform third derivative estimate would introduce powers of $h^{-1}$ that are too large at $h=A\delta$.

We follow the proof of Proposition~H.1 in \citet{CCKK} and modify the tail so that the two second-order terms leave a quadratic form of a favorable sign. We first give the estimates needed to compare Hessians at nearby points. We then construct the modification and isolate the term to be bounded in Appendix~\ref{sec:faces}.

We begin by averaging over the Gaussian part of \eqref{eq:path}. With $f_h$ and $a_j$ as defined at the start of Appendix~\ref{sec:emp}, let
\[
 P_s(x)=\E_g[1-f_h(x+\sqrt s\,Ug)],\qquad
 \mathbf p=\nabla P_s=(p_j)_{j\le m},\qquad Q=\sum_{j=1}^m p_j,
\]
and $T_s(t)=\E P_s(M_s-t\one)$. In particular, $Q$ measures the change in $P_s$ when every threshold moves by the same amount.

We write $D_v$ for a directional derivative and $\preceq$ for the order on symmetric matrices given by $A\preceq B$ if $B-A$ is positive semidefinite. For a symmetric matrix $B$, write $B[v,w]=v^\top Bw$ and $B[v]=B[v,v]$. 

To compare the Hessians we keep track of the sizes of their rows relative to the corresponding first derivatives. With $D=\diag(\mathbf p)$ and $H=\nabla^2 P_s$, define
\begin{align*}
 S_j&=\nabla\log p_j,& C_j&=-\nabla^2\log p_j,\\
 \cI&=HD^{-1}H=\sum_{j=1}^m p_j S_j S_j^\top,&
 \cK&=\cI+\sum_{j=1}^m p_j C_j=2\cI-\nabla^2 Q,
\end{align*}
where the last equality follows from $\nabla^2 p_j=p_j(S_jS_j^\top-C_j)$. Only the diagonal matrix $D$ is inverted here. Its entries $p_j=\E_g a_j(x+\sqrt s\,Ug)$ are strictly positive even when $\Omega$ is singular.

The weights $\pi_0=f_h$ and $\pi_k(x)=f_h(x)e^{x_k/h}$ ($1\le k\le m$) sum to $1$, and $a_j=\pi_0\pi_j/h$ yields, with $v_0=0$,
\begin{equation}\label{eq:softder}
 \nabla\log a_j=\frac{e_j-2(\pi_k)_{k=1}^m}{h},\qquad
 -D_v^2\log a_j
 =\frac{2}{h^2}\min_{u\in\R}\sum_{k=0}^m\pi_k(v_k-u)^2 .
\end{equation}
Denoting expectation and variance under the distribution of $g$ reweighted by $a_j(x+\sqrt s\,Ug)/p_j(x)$ by $\E_j$ and $\Var_j$, differentiation gives
\[
 \|S_j\|_1\le3/h,\qquad
 C_j[v]=\E_j[-D_v^2\log a_j]-\Var_j(D_v\log a_j)\le2\sn v^2/h^2,
\]
so $e^{-3a}\le p_j(x+z)/p_j(x)\le e^{3a}$ whenever $\sn z\le ah$ with $0\le a\le1$. Here $\|v\|_1=\sum_j|v_j|$. The next lemma records the weighted curvature and translation bounds in the form needed below, adapting~\citet[Step~3 of the proof of Proposition~H.1, (H.2)--(H.4)]{CCKK}.

\begin{lemma}[Weighted curvature and translation bounds]\label{lem:curv}
For every $x,z\in\R^m$ with $\sn z\le ah$ and $0\le a\le1$,
\begin{equation}\label{eq:vary}
 0\preceq e^{-5a}(p_jC_j)(x)\preceq
 (p_jC_j)(x+z)\preceq e^{5a}(p_jC_j)(x),
\end{equation}
\begin{equation}\label{eq:forms}
 0\preceq\cI\preceq\cK\preceq12h^{-2}D,\qquad
 \sum_{j=1}^m |D^2p_j[v,w]|\le\sqrt{\cK[v]\cK[w]} ,
\end{equation}
and
\begin{equation}\label{eq:short}
 \big|(B(x+z)-B(x))[v]\big|
 \le Ca\,\cK(x)[v]\qquad(B=\cI,\cK,\nabla^2 Q).
\end{equation}
\end{lemma}

\begin{proof}
At $s=0$, translation by $z$ alters each $\pi_k$ by a factor in $[e^{-2a},e^{2a}]$ and $a_j$ by $[e^{-3a},e^{3a}]$, so \eqref{eq:softder} gives \eqref{eq:vary}. We show that averaging in a single Gaussian direction preserves this comparison with exactly the same constants. This allows us to iterate over the $r$ directions without a factor growing with $r$.

For the one-dimensional argument (compare~\citealp[(H.3)]{CCKK} and~\citealp[(A.6)]{He}), let $w$ denote $a_j$ after any number of one-dimensional Gaussian averages, set $\tilde w(x)=\int w(x+bt)\varphi(t)\dd t$ ($b\in\R^m$), $C_w=-\nabla^2\log w$, $C_{\tilde w}=-\nabla^2\log\tilde w$, and $W(t)=w(x+bt)\varphi(t)$. 

We express the curvature after averaging as an infimum of nonnegative integrals. With $\ell_v(t)=D_v\log w(x+bt)$, $\bar\ell_v=\int W\ell_v/\int W$, and $\mathcal D f=(Wf)'/W$, integration by parts for $f\in C_c^\infty(\R)$ gives
\begin{align*}
 \int_\R W\ell_v\,\mathcal D f&=\int_\R W C_w[v,b]f,\\
 \int_\R W(\mathcal D f)^2&=\int_\R W\big\{(f')^2+(1+C_w[b])f^2\big\},\\
 \int_\R W\big\{C_w[v+bf]+f^2+(f')^2\big\}
 &=\int_\R W\big\{C_w[v]-(\ell_v-\bar\ell_v)^2\big\}+\int_\R W(\ell_v-\bar\ell_v+\mathcal D f)^2\\
 &=\tilde w(x)C_{\tilde w}(x)[v]+\int_\R W(\ell_v-\bar\ell_v+\mathcal D f)^2 ,
\end{align*}
with $C_w$ evaluated at $x+bt$. Thus the integral on the left of the last identity is bounded below by $\tilde w(x)C_{\tilde w}(x)[v]$. To approach this bound, we first solve $\mathcal D f=\bar\ell_v-\ell_v$ without the compact support restriction. The solution is
\[
 f(t)=W(t)^{-1}\int_{-\infty}^t W(u)(\bar\ell_v-\ell_v(u))\dd u
 =-W(t)^{-1}\int_t^\infty W(u)(\bar\ell_v-\ell_v(u))\dd u
 =O(|t|^{-1})
\]
as $|t|\to\infty$, since $\|\nabla\log w\|_1\le3/h$ keeps $\ell_v$ bounded and $(\log W)'=-t+O(1)$. To approximate $f$ by compactly supported functions, let $\chi_T$ be smooth for $T\ge1$, compactly supported, equal to one on $[-T,T]$, with $0\le\chi_T\le1$ and uniformly bounded derivatives. Then
\[
 \ell_v-\bar\ell_v+\mathcal D(\chi_T f)
 =(1-\chi_T)(\ell_v-\bar\ell_v)+\chi_T'f
 \longrightarrow0 \quad\text{in }L^2(W\,\dd t)
\]
by dominated convergence. Taking the infimum over compactly supported test functions thus gives
\[
 \tilde w(x)C_{\tilde w}(x)[v]
 =\inf_{f\in C_c^\infty(\R)}
 \int_\R W(t)\big\{C_w(x+bt)[v+bf(t)]+f(t)^2+f'(t)^2\big\}\dd t .
\]
Translating $x$ by $z$ scales $wC_w$ within $[e^{-5a},e^{5a}]$ by induction and the other two nonnegative terms within $[e^{-3a},e^{3a}]$. Taking the infimum and iterating over the $r$ columns of $\sqrt s\,U$ proves \eqref{eq:vary}.

For \eqref{eq:forms}, Jensen's inequality, \eqref{eq:softder}, $(\sum_j a_j)\pi_k\le a_k$, and Cauchy--Schwarz on $\nabla^2 p_j=p_jS_jS_j^\top-p_jC_j$ yield
\begin{align*}
 h^2\cK[v]&\le\E_g\sum_{j=1}^m a_j\left\{2v_j^2+10\sum_{k=1}^m\pi_k v_k^2\right\}\le 12D[v],\\
 \sum_{j=1}^m |D^2p_j[v,w]|
 &\le\sum_{j=1}^m p_j(|S_j^\top v||S_j^\top w|+\sqrt{C_j[v]C_j[w]})
 \le\sqrt{\cK[v]\cK[w]},
\end{align*}
which also gives $|H[v]|\le\sqrt{D[v]\cI[v]}\le\sqrt{12}\,D[v]/h$.

It remains to compare the quadratic forms before and after translation. The bound on $p_jC_j$ is already available from \eqref{eq:vary}. To handle $\cI$ we must also control the change in each score. Put $\Delta S_j=S_j(x+z)-S_j(x)$. Using $D_z S_j=-C_j z$, $C_j[z]\le2a^2$, and \eqref{eq:vary},
\begin{align*}
 \sum_{j=1}^m p_j(x)|v^\top\Delta S_j|^2
 &\le\sum_{j=1}^m p_j(x)\int_0^1 C_j(x+uz)[v]\,C_j(x+uz)[z]\dd u
 \lesssim a^2\sum_{j=1}^m p_j(x)C_j(x)[v],\\
 \big|(\cI(x+z)-\cI(x))[v]\big|
 &\lesssim a\,\cI(x)[v]+a\sqrt{\cI(x)[v]\cK(x)[v]}+a^2\cK(x)[v]
 \lesssim a\,\cK(x)[v].
\end{align*}
Combining with \eqref{eq:vary} and $\nabla^2 Q=2\cI-\cK$ yields \eqref{eq:short} (compare \citealp[(4.1), (A.19)]{He}, where $I$ and $J=I+K$ correspond to $\cI$ and $\cK$ here).
\end{proof}

We seek a Hessian correction of either sign, comparable in magnitude to a regularized version of $h\cI$. The form $\cI=HD^{-1}H$ suggests using $\sum_j p_j\log p_j$, since its Hessian with respect to $\mathbf p$ is $D^{-1}$. We use the implicit change of variables in \citet[Step~4 of the proof of Proposition~H.1]{CCKK} and \citet[(4.6a)--(4.12)]{He}, with $a=-\lambda$ in the latter notation.

To keep the displacement of each threshold of order $h\log m$, we regularize the entropy near zero. We choose the parameters separately on the two outer intervals,
\[
 (\tau,\gamma)=
 \begin{cases}
 (m^{-60}/h,h/4),&0\le s\le s_-,\\
 (m^{-60},c_0m^{-4}),&s_+\le s\le1 .
 \end{cases}
\]
On the first interval $\pi_0\pi_j\le1/4$ gives $p_j\le1/(4h)$. On the second, integration of \eqref{eq:soft} against the $N(0,s)$ density gives $p_j\le C/\sqrt s\le Cm^3$. A small absolute constant $c_0$ therefore ensures $-C\log m\le\log\{\gamma(u+\tau)\}\le0$ for all $0\le u\le p_j$ on both intervals. Define
\begin{equation}\label{eq:transform}
 \begin{aligned}
 \Psi(\mathbf p)&=\sum_{j=1}^m\int_0^{p_j}\log\{\gamma(u+\tau)\}\dd u,\qquad
 Y=x+\lambda\nabla\Psi(\mathbf p(Y)),\\
 u_\lambda(s,x)&=P_s(Y)+\mathbf p(Y)^\top(x-Y)+\lambda\Psi(\mathbf p(Y)).
 \end{aligned}
\end{equation}
We first check that this construction gives a unique $Y$ close to $x$. Set $D_\tau=D+\tau I$ and take $|\lambda|\le\kappa h$ with a small absolute constant $\kappa$. Since row $j$ of $D_\tau^{-1}H$ is $p_jS_j^\top/(p_j+\tau)$, the fixed-point map defining $Y$ is $3\kappa$-Lipschitz in the maximum norm. Its unique fixed point satisfies
\[
 J=D_xY=(I-\lambda D_\tau^{-1}H)^{-1},\qquad
 \|J-I\|_{\infty\to\infty}\le\frac{3\kappa}{1-3\kappa}\le1/4,\qquad
 \sn{Y-x}\le C h\log m ,
\]
where the derivatives of $P_s$ are evaluated at $Y$ and the matrix norm is the operator norm induced by the maximum norm. By uniform contraction and bounded convergence down to $s=0$ (for fixed $h$), $Y$ is jointly continuous in $(s,x,\lambda)$ on each closed outer interval and smooth for $s>0$ by implicit differentiation.

The reason for the linear term in \eqref{eq:transform} is that it simplifies the first derivatives. In $\dd u_\lambda$, the terms $\mathbf p^\top\dd Y$ cancel and the coefficient of $\dd\mathbf p$ is $x-Y+\lambda\nabla\Psi=0$. Combining this identity with Gaussian integration by parts $\pp_s P_s(y)=\tfrac12\tr(\Omega\nabla^2 P_s(y))$ gives
\begin{equation}\label{eq:hj}
 \begin{aligned}
 \nabla_x u_\lambda&=\mathbf p,&
 \pp_\lambda u_\lambda&=\Psi(\mathbf p),&
 \pp_s u_\lambda&=\tfrac12\tr(\Omega H),\\
 \nabla_x^2u_\lambda&=HJ=H+\lambda H(D_\tau-\lambda H)^{-1}H .
 \end{aligned}
\end{equation}
The last term of \eqref{eq:hj} has the sign of $\lambda$ as a quadratic form for sufficiently small $\kappa$, as verified below. To obtain the two required signs after differentiation of the tails, we take
\begin{equation}\label{eq:two}
 \lambda=-\sigma\kappa h,\qquad
 T_s^\sigma(t)=\E u_\lambda(s,M_s-t\one).
\end{equation}

In what follows, take $X=M_s-t\one$ and $Y=Y(s,X)$ at $\lambda=-\sigma\kappa h$. The use of $D_\tau$ in place of $D$ changes the quadratic form. To measure this error we use the notation
\[
 \cI_\tau=HD_\tau^{-1}H,\qquad
 \langle B\rangle=\E\tr\{\Omega B(Y)\},\qquad
 e_s=\langle\cI-\cI_\tau\rangle ,
\]
where $B$ is a matrix-valued function and we suppress the dependence of $e_s$ on $t$ and $\sigma$.

\begin{lemma}[Derivative of the modified tail probability]\label{lem:drift}
For the transformed tails $T_s^\sigma(t)$ in \eqref{eq:two} with $\kappa$ sufficiently small and $A$ sufficiently large, the regularity and comparison bounds \eqref{eq:bracket} hold on each outer interval, and on each open smooth piece
\begin{equation}\label{eq:drift}
 -\sigma\pp_s T_s^\sigma(t)
 \le C\delta e_s+\frac{C\delta}{1-s}\E|M_s^\top\nabla Q(Y)| .
\end{equation}
Moreover, $\delta e_s\lesssim k_s$ uniformly in $t$ on the interiors of both outer intervals.
\end{lemma}

\begin{proof}
To prove \eqref{eq:bracket}, we compare changes in $\lambda$ with shifts of the threshold. At $x=M_s-t\one$ (with the rows and the Bernoulli variables $B_i$ fixed), \eqref{eq:hj} gives
\begin{align*}
 -C(\log m)Q&\le\pp_\lambda u_\lambda\le0,\qquad
 \pp_t u_\lambda=-Q,\\
 3/4&\le-\pp_t Y_j=(J\one)_j\le5/4,\\
 \frac{\dd}{\dd\lambda}\,u_\lambda(s,M_s-(t-C\lambda\log m)\one)
 &=\pp_\lambda u_\lambda+C(\log m)Q\ge0 .
\end{align*}
Hence $T_s^\sigma$ is decreasing, and integrating along the line from $(\lambda,t)$ to $(0,t+C\lambda\log m)$ brackets $u_\lambda(s,M_s-t\one)$ between $P_s(M_s-t\one)$ and $P_s(M_s-(t+C\lambda\log m)\one)$. Taking expectations yields \eqref{eq:bracket} with $R_*=Ch\log m\ge\max\{5h\log m,C|\lambda|\log m,\sn{Y-x}\}$.

For fixed $N,m,h$, the rows are bounded. For each configuration of the $B_i$, the integrand and its first derivatives are bounded on compact subsets of any open smooth piece with $t$ in a compact interval. Averaging over the finitely many configurations gives joint continuity of $T_s^\sigma(t)$ on each closed outer interval times $\R$, $C^1$ regularity on open pieces, and agreement at $s=1/2$ (with separate copies if $s_-=s_+$).

We next estimate the change in the Hessian when one summand is replaced. Since $|\lambda H[v]|\le\sqrt{12}\,\kappa D_\tau[v]$ and $(J-I)v=\lambda D_\tau^{-1}HJv$, \eqref{eq:forms} gives for small $\kappa$
\begin{align*}
 \tfrac12\cI_\tau&\preceq H(D_\tau-\lambda H)^{-1}H\preceq2\cI_\tau,\\
 \cK[(J-I)v]&\le12h^{-2}D_\tau[(J-I)v]=12(\lambda/h)^2\cI_\tau[Jv]\le12\kappa^2\cK[Jv],
\end{align*}
so $\cK[Jv]\le2\cK[v]$.

Differentiating $HJ$ in direction $z$ (with $\dot H=D_{Jz}H$, $\dot D=\diag(HJz)$, $J^\top=I+\lambda HJD_\tau^{-1}$, and $|(HJz)_j|\le3p_j\sn{Jz}/h$) gives the third derivative of the regularized function \citep[(4.18)]{He} and, via \eqref{eq:forms},
\begin{align*}
 D_z(HJ)&=\dot HJ+\lambda HJD_\tau^{-1}(\dot H-\dot D D_\tau^{-1}H)J
 =J^\top\dot HJ-\lambda (HJ)^\top D_\tau^{-1}\dot D D_\tau^{-1}HJ,\\
 D^3u_\lambda[v,v,z]&=D^3P_s[Jv,Jv,Jz]
 -\lambda\sum_{j=1}^m\frac{(HJv)_j^2(HJz)_j}{(p_j+\tau)^2},\\
 |D^3u_\lambda[v,v,z]|
 &\le\sn{Jz}\sum_{j=1}^m|D^2p_j[Jv,Jv]|+3|\lambda|h^{-1}\sn{Jz}\cI_\tau[Jv]
 \lesssim\sn z\,\cK[v].
\end{align*}
If $\sn{x'-x}\le4\delta$, the segment $[x,x']$ maps within $5\delta=5h/A$ of $Y=Y(s,x)$, so \eqref{eq:short} gives
\begin{equation}\label{eq:hshift}
 \big|(\nabla^2u_\lambda(s,x')-\nabla^2u_\lambda(s,x))[v]\big|
 \lesssim\delta\,\cK(Y)[v] .
\end{equation}
The same estimates give a one-sided bound in which $\cK$ has a negative coefficient. We will need this sign to control the accumulated error from changing rows. With $\mathcal V(x)=\nabla Q(Y(s,x))$, $Y'=Y(s,x')$, and $J'=D_xY(s,x')$, \eqref{eq:forms} and \eqref{eq:short} likewise give, for small $\kappa$ and large $A$,
\begin{equation}\label{eq:vshift}
 \begin{aligned}
 v^\top D\mathcal V(x')v
 &=\nabla^2 Q(Y')[v,v]+\nabla^2 Q(Y')[v,(J'-I)v]\\
 &\le(2\cI-\cK)(Y)[v]+C(\kappa+A^{-1})\cK(Y)[v]
 \le 2\cI(Y)[v]-\tfrac12\cK(Y)[v].
 \end{aligned}
\end{equation}

We can now differentiate row by row on an open smooth piece (\citealp[Lemma~5.1, (5.3a)--(5.4)]{He}; \citealp[(B.10) and proof of (H.7)--(H.8)]{CCKK}). Writing $a=a_s$, $\varpi=\varpi_s$, $X=M_s-t\one$, $X_{-i}=X-aB_i\eta_i$, and $f_i(v)=u_\lambda(s,X_{-i}+v\eta_i')$ for copies $\eta_i'$ independent of the original rows and the $B_i$ (with $\E f_i'(0)=0$),
\begin{equation}\label{eq:rows}
 \E\{\dot\varpi[f_i(a)-f_i(0)]+\varpi\dot a f_i'(a)\}
 =\int_0^a K_s(v)\E f_i''(v)\dd v ,
\end{equation}
where $K_s(v)=\dot\varpi(a-v)+\varpi\dot a$ satisfies
\[
 \int_0^a K_s(v)\dd v=\tfrac12(\varpi a^2)'=-\tfrac12,\qquad
 \int_0^a|K_s(v)|\dd v\le\tfrac12|\dot\varpi|a^2+\varpi|\dot a|a\lesssim1 .
\]
Because $a\le2$, $\sn{X_{-i}+v\eta_i'-X}\le4\delta$. Since $\langle B\rangle=\sum_i\E B(Y)[\eta_i']$, \eqref{eq:hshift} replaces $f_i''(v)$ by $(HJ)[\eta_i']$ with total error at most $C\delta\langle\cK\rangle$ after summation and integration. 

The integral of $K_s$ is $-1/2$, so the leading row contribution is $-\langle HJ\rangle/2$. Adding $\langle H\rangle/2$ from \eqref{eq:hj} and using $\sigma\lambda=-\kappa h$ gives
\begin{equation}\label{eq:heat}
 -\sigma\pp_s T_s^\sigma(t)
 \le\tfrac{\sigma}{2}\langle HJ-H\rangle+C\delta\langle\cK\rangle
 \le-\tfrac14\kappa h\langle\cI_\tau\rangle+C\delta\langle\cK\rangle .
\end{equation}
The negative term in \eqref{eq:heat} controls $\langle\cI_\tau\rangle$, whereas the error involves $\langle\cK\rangle$. To compare them, we use \eqref{eq:vshift} at the same points as in the row expansion. Conditioning on $B_i=1$, subtracting $\mathcal V(X_{-i})$, and inserting \eqref{eq:vshift} yields
\begin{align*}
 \E[M_s^\top\nabla Q(Y)]
 &=a\varpi\sum_i\int_0^a\E[(\eta_i')^\top D\mathcal V(X_{-i}+v\eta_i')\eta_i']\dd v
 \le(1-s)\{2\langle\cI\rangle-\tfrac12\langle\cK\rangle\},\\*
 \langle\cK\rangle
 &\le 4\langle\cI_\tau\rangle+4e_s+\frac{2}{1-s}\E|M_s^\top\nabla Q(Y)|.
\end{align*}
Substituting into \eqref{eq:heat} gives coefficient $\delta(4C-\kappa A/4)\le0$ on $\langle\cI_\tau\rangle$ for large $A$, proving \eqref{eq:drift}.

There are two terms left in \eqref{eq:drift}. Appendix~\ref{sec:faces} handles the one involving $M_s$. To bound the regularization error $e_s$ (\citealp[Step~6 of the proof of Proposition~H.1]{CCKK}; \citealp[(6.5)--(6.7)]{He}), note from $\Omega=UU^\top$ and $\nabla p_j=p_jS_j$ that
\begin{equation}\label{eq:reg}
 e_s=\sum_{j=1}^m\E\left[\frac{\tau p_j}{p_j+\tau}|U^\top S_j|^2\right]
 \le\sqrt\tau\sum_{j=1}^m\E[\sqrt{p_j}\,|U^\top S_j|^2] .
\end{equation}
For $s\le s_-$, put $b=h+\sqrt s$ ($b/h\le1+m^3$). Convolving the bound in \eqref{eq:soft} with the $N(0,s)$ density gives $p_j(y)\le Cb^{-1}e^{-c|y_j|/b}$. Indeed, after multiplication of each kernel by $e^{c|\cdot|/b}$ for $0<c<1/2$, the wider kernel has supremum $O(1/b)$ and the narrower one has bounded integral. At $s=0$ use \eqref{eq:soft} directly. By the Berry--Esseen inequality applied to $M_{sj}$ (variance $1-s\ge1/2$, summands bounded in absolute value by $2\delta$), $\sn{Y-X}\le R_*$, $|U^\top S_j|\le3/h$, and $\tau=m^{-60}/h$,
\begin{align*}
 \E\sqrt{p_j(Y)}
 &\lesssim b^{-1/2}\sum_{k\ge0}e^{-ck}\Prb\{|M_{sj}-t|\le R_*+(k+1)b\}
 \lesssim b^{-1/2}(R_*+b+\delta)\lesssim\sqrt b\,\log m,\\
 e_s&\lesssim m^{-29}h^{-2}\sqrt{b/h}\,\log m\lesssim h^{-2}m^{-6}.
\end{align*}
For $s\ge s_+$, applying He and Cheng~\citeyearpar[Lemma~6.1, (6.2)]{He} at $y=Y$ with $M=m^3\ge s^{-1/2}$ gives $p_j\le M$ and $|U^\top S_j|^2\le Cs^{-1}(1+\log(M/p_j))$. By monotonicity of $u(1+\log(M/u))$ on $(0,M]$ and $\tau=m^{-60}$,
\begin{align*}
 e_s&\le Cs^{-1}\sum_{j=1}^m\E\big[(\tau\wedge p_j)\{1+\log(M/p_j)\}\big]\\
    &\le Cms^{-1}\tau\{1+\log(M/\tau)\}\lesssim m^{-53}\log m\lesssim1 .
\end{align*}
Thus $\delta e_s\lesssim k_s$ uniformly in $t$ on both open outer intervals.
\end{proof}

\section{Gaussian integrals over faces of a polyhedron}\label{sec:faces}

It remains to bound $\E|M_s^\top\nabla Q(Y)|$ in \eqref{eq:drift}. We will separate the contribution of a single normal direction from that of a pair of constraints. Gaussian integration by parts in the first term gives a factor $s^{-1/2}$ and leads to a threshold derivative. In the second term we bound the probability of crossing a thin strip. This is the source of the forward difference in \eqref{eq:trans}.

For $j\ne k$, set $r_{jk}(y)=-\pp_kp_j(y)=2h^{-2}\E_g[(\pi_0\pi_j\pi_k)(y+\sqrt s\,Ug)]$. Writing the coefficient of each derivative in $\pp_j Q=\sum_k\pp_k p_j$ as $\rho_{jk}+(1-\rho_{jk})$ and pairing off-diagonal terms (using $\Omega_{jj}=1$) as in~\citet[(H.11)]{CCKK} and~\citet[(7.18)--(7.20)]{He} yields
\begin{equation}\label{eq:pair}
 \begin{aligned}
 v^\top\nabla Q(y)
 &=\sum_{j=1}^m v_jD_{\Omega e_j}p_j(y)
  -\sum_{j<k}(v_j+v_k)(1-\rho_{jk})r_{jk}(y),\\
 \sqrt s\,D_{\Omega e_j}p_j(y)&=\E_g[(u_j^\top g)a_j(y+\sqrt s\,Ug)],
 \qquad \sum_{j<k}r_{jk}(y)\le Q(y)/h ,
 \end{aligned}
\end{equation}
where the second line uses Gaussian integration by parts along $u_j$ and $2\sum_{j<k}\pi_j\pi_k\le(\sum_j\pi_j)^2\le\sum_j\pi_j$.

\pdfbookmark[2]{A bound at an intersection}{intersection}
To see the geometry of the second sum in \eqref{eq:pair}, we express the smooth function as the probability of satisfying linear inequalities with random thresholds. Following the representation of $f_h$ in terms of exponential random variables in~\citet[(13)]{CCKK} and~\citet[(3.8)]{He}, introduce i.i.d.\ exponential variables $E_0,\ldots,E_m$ of mean one, independent of the rows, the $B_i$ and $g$, and put
\[
 A_j=h\log(E_j/E_0),\qquad
 \sgnmax(y)=\max_{j\le m}(y_j+\sqrt s\,u_j^\top g-A_j).
\]
Conditionally on $E_0$ the thresholds $A_j$ are independent with $\Prb(A_j\ge x_j\ \forall j\mid E_0)=\exp(-E_0\sum_j e^{x_j/h})$. Integrating over $E_0$ gives $\Prb(A_j\ge x_j\ \forall j)=f_h(x)$, so $P_s(y)=\Prb_{g,E}(\sgnmax(y)>0)$.

Let $P_{jk}$ denote orthogonal projection onto $\operatorname{span}(u_j,u_k)$ (allowing $j=k$) and set $\Lambda(x)=\max\{\sqrt{\log m},\max_{j,k}|P_{jk}x|\}$. The next lemma controls the pairwise intersection weights by the probability of a thin Gaussian strip around the boundary.

\begin{lemma}[Intersections of faces]\label{lem:sector}
For $s>0$ and every $y\in\R^m$,
\begin{equation}\label{eq:sector}
 \sum_{j<k}(1-\rho_{jk})\sqrt{1+\rho_{jk}}\,r_{jk}(y)
 \le\frac Cs\,\E_{g,E}\!\left[
 \Lambda(g)^2\one_{\{0<\sgnmax(y)\le\sqrt s/\Lambda(g)\}}\right].
\end{equation}
\end{lemma}
\begin{proof}
If $r=1$, all pairs have $|\rho_{jk}|=1$ and the left side is zero. For $r\ge2$, only pairs with $|\rho_{jk}|<1$ contribute. We restrict the sums in this proof to such pairs. We attach a small exterior sector to each intersection. The sectors are disjoint because points in a sector have a unique nearest point on the polyhedron. This lets us sum their Gaussian measures without paying for the number of pairs.

Following the disjoint outward normal cones of Fang et al.~\citeyearpar[(5.14) and Lemma~C.2]{Fang} and Gao and Zhang~\citeyearpar[Lemmas~28--29]{GZ} and the truncated sectors of~\citet[proof of (H.12), pp.~125--126]{CCKK} and~\citet[(7.25)--(7.35)]{He}, set
\[
 \omega=\arccos\rho_{jk},\qquad
 b_i=\frac{A_i-y_i}{\sqrt s},\qquad
 D=\{x\in\R^r:u_i^\top x\le b_i,\ i\le m\},
\]
and let $F_{jk}\subset D$ be the possibly empty set where exactly constraints $j$ and $k$ hold with equality. Write $\varphi_r$ for the $N(0,I_r)$ density and $\mathcal H^{r-2}$ for Hausdorff measure of dimension $r-2$ (counting measure for $r=2$).

We first express $r_{jk}$ as a Gaussian integral over $F_{jk}$. Given $E_0$, the $A_i$ are independent with density $\ell(z)=h^{-1}E_0 e^{z/h}\exp(-E_0 e^{z/h})\le1/(eh)$. This continuity excludes additional ties almost surely for fixed $x$. Writing $z_i=y_i+\sqrt s\,u_i^\top x$ and changing variables to $(z_j,z_k)$ in $\operatorname{span}(u_j,u_k)$ (Jacobian $s\sin\omega$) yields
\begin{align*}
 r_{jk}(y)&=\pp_j\pp_k(1-P_s(y))
 =\E_{E_0,(E_i)_{i\ne0,j,k}}\!
 \int_{\R^r}\varphi_r(x)\ell(z_j)\ell(z_k)\prod_{i\ne j,k}\one_{\{z_i<A_i\}}\dd x,\\
 s\sin\omega\,r_{jk}(y)
 &=\E_E\int_{F_{jk}}\varphi_r(x)\dd\mathcal H^{r-2}(x).
\end{align*}

Define the truncated exterior sector
\[
 S_{jk}=\big\{z=x+\xi:\ x\in F_{jk},\ \xi=au_j+bu_k,\ a,b>0,\ 0<|\xi|<1/(4\Lambda(x))\big\}.
\]
Since $\xi^\top(x'-x)\le0$ for every $x'\in D$, $x$ is the unique nearest point of $D$ to $z$, so the sets $S_{jk}$ are pairwise disjoint. Using $\Lambda(x)\ge\sqrt{\log m}\ge1$ and $|\Lambda(z)-\Lambda(x)|\le|\xi|$, every $z\in S_{jk}$ satisfies
\begin{align*}
 0<\max_{i\le m}(u_i^\top z-b_i)&\le|\xi|\le1/\Lambda(z),\qquad
 \Lambda(z)\asymp\Lambda(x),\\
 \varphi_r(z)/\varphi_r(x)&=e^{-\xi^\top P_{jk}x-|\xi|^2/2}\ge c .
\end{align*}
The normal sector has area $\omega/(32\Lambda(x)^2)$, so integrating $\Lambda(z)^2\varphi_r(z)$ over normal coordinates gives at least $c\omega\varphi_r(x)$.

Using $\omega\sin\omega=\omega\sqrt{1-\rho_{jk}}\sqrt{1+\rho_{jk}}\gtrsim(1-\rho_{jk})\sqrt{1+\rho_{jk}}$ and disjointness of $\{S_{jk}\}$ yields
\begin{align*}
 \sum_{j<k}(1-\rho_{jk})\sqrt{1+\rho_{jk}}\,r_{jk}(y)
 &\lesssim\sum_{j<k}\omega\sin\omega\,r_{jk}(y)
  =\frac1s\sum_{j<k}\E_E\int_{F_{jk}}\omega\varphi_r(x)\dd\mathcal H^{r-2}(x)\\
 &\lesssim\frac1s\sum_{j<k}\E_E\int_{S_{jk}}\Lambda(z)^2\varphi_r(z)\dd z\\
 &\le\frac Cs\,\E_{g,E}\!\left[\Lambda(g)^2\one_{\{0<\sgnmax(y)\le\sqrt s/\Lambda(g)\}}\right],
\end{align*}
proving \eqref{eq:sector}.
\end{proof}

\begin{proposition}[Differential inequality for the smoothed tails]\label{prop:trans}
For $\sigma=\pm1$ and $b\ge R_*$, the inequality \eqref{eq:trans} in Lemma~\ref{lem:path} holds on the open smooth pieces of $[0,s_-]$ and $[s_+,1]$, and may be integrated up to the endpoints along continuous, piecewise $C^1$ thresholds with speed at most $2k_s$ on the open pieces.
\end{proposition}
\begin{proof}
We first relate the strip in Lemma~\ref{lem:sector} to a change in the threshold. An increase of $w_s$ in $t$ decreases each coordinate of $Y(t)$ by at least $3w_s/4$, which is more than the strip width. With $Y(t)=Y(s,M_s-t\one)$, $-\pp_t Y_j=(J\one)_j\in[3/4,5/4]$ and $\sqrt s/\Lambda(g)\le w_s/2$ by \eqref{eq:speed}. Using the same $(g,E)$ at $t$ and $t+w_s$ and $-\pp_u T_s^\sigma(u)=\E Q(Y(u))$ from \eqref{eq:hj} gives
\begin{equation}\label{eq:forward}
 \begin{aligned}
 \Prb_{g,E}\{0<\sgnmax(Y(t))\le w_s/2\}
 &\le P_s(Y(t))-P_s(Y(t+w_s)),\\
 \E[P_s(Y(t))-P_s(Y(t+w_s))]
 &\le\tfrac54\int_t^{t+w_s}\E Q(Y(u))\dd u
 =\tfrac54\{T_s^\sigma(t)-T_s^\sigma(t+w_s)\}.
 \end{aligned}
\end{equation}

\pdfbookmark[2]{Contributions of the normal directions}{normals}
We need the factors multiplying the Gaussian weights in \eqref{eq:pair} to be small except on a rare event. Since the weights themselves can be large, a bound on the probability of that event alone would not suffice. When $s$ is small, we keep some rows independent of the event so that we can average the weights over them. When $s$ is large, the Gaussian component serves this purpose.

For $s\le1/2$, split the rows into two groups as in~\citet[Step~2 of the proof of Proposition~H.1]{CCKK}. Take independent $D_i\sim\Bern(1/2)$ for the group assignments. Since $\sum_i(\E\eta_{ij}^2)^2\le\delta^2$ and $\delta\log m$ is small, Hoeffding's inequality gives
\[
 \Prb\!\left(\max_{j\le m}\left|\sum_i(D_i-1/2)\E\eta_{ij}^2\right|>1/6\right)
 \le 2m e^{-c/\delta^2}<1,
\]
so we can fix a partition for which each group contributes between $1/3$ and $2/3$ of the variance of every coordinate of $\sum_i\eta_i$. For $s>1/2$, keep a single group.

Let $v$ be one group's contribution to $M_s$ and define
\[
 Z_v=\max_{j,k}
 \frac{|v_j+v_k|}{\sqrt{1-s}\{\sqrt{(1+\rho_{jk})\log m}+\delta\log m\}},\qquad
 Z_g=\frac{\Lambda(g)}{\sqrt{\log m}} .
\]
Since $a_s/\sqrt{1-s}\le\sqrt8$, the summands of $(v_j+v_k)/\sqrt{1-s}$ are bounded by $C\delta$ with total variance at most $2(1+\rho_{jk})$. Bernstein's inequality and Gaussian tails give $\Prb(Z_v\vee Z_g>x)\le Cm^2e^{-cx\log m}$ ($x\ge1$). For large $C_1$ and $\mathcal B=\{Z_v\vee Z_g>C_1\}$, integrating over $x>C_1$ gives
\begin{equation}\label{eq:bad}
 \E[(1+Z_v+Z_g)^4\one_{\mathcal B}]\le m^{-20}.
\end{equation}

From $|v_j|\lesssim Z_v\sqrt{(1-s)\log m}$, $|u_j^\top g|\le Z_g\sqrt{\log m}$, $\sum_{j<k}r_{jk}\le Q/h$, and $\delta\le h$, the first sum and the $\delta\log m$ piece of the second sum in \eqref{eq:pair} contribute in expectation at most
\begin{equation}\label{eq:normal}
 \frac{C\sqrt{1-s}\log m}{\sqrt s}\,
 \E\!\left[Z_v(1+Z_g)\sum_{j=1}^m a_j(Y(t)+\sqrt s\,Ug)\right]
 \lesssim \frac{\sqrt{1-s}\log m}{\sqrt s}(1+\E Q(Y(t))).
\end{equation}
On $\mathcal B^c$ the expectation is at most $C\E Q(Y(t))$. On $\mathcal B$ we verify an $O(1)$ bound in both regimes.

\emph{Case $s\le1/2$.} Condition on the chosen group and $g$. Each coordinate of the other group has variance at least $1/6$ and summands bounded by $2\delta$, so Berry--Esseen assigns probability at most $C(\ell+\delta)$ to any interval of length $\ell$. By \eqref{eq:soft}, $\sn{Y-X}\le R_*$, and \eqref{eq:bad},
\begin{align*}
 \E_{\rm other}\sum_{j=1}^m a_j(Y(t)+\sqrt s\,Ug)
 &\le\frac{Cm}{h}\sum_{k\ge0}e^{-k}\{R_*+(k+1)h+\delta\}\lesssim m\log m,\\
 \E\!\left[Z_v(1+Z_g)\one_{\mathcal B}\sum_{j=1}^m a_j(Y(t)+\sqrt s\,Ug)\right]
 &\lesssim m(\log m)\,m^{-20}\lesssim 1 .
\end{align*}

\emph{Case $s>1/2$.} Condition on $M_s=v$ and set $A_g=\sum_j a_j(Y(t)+\sqrt s\,Ug)$. For any unit $u$ and $a\ge0$, completing the square and using $p_j\lesssim s^{-1/2}\lesssim1$ yield $\E_g[e^{a|u^\top g|}a_j]\le e^{a^2/2}\sum_\pm p_j(Y(t)\pm a\sqrt s\,Uu)\lesssim e^{a^2/2}$.

Summing over $j$ and fixed orthonormal bases of the $O(m^2)$ lines and planes at $a=x\sqrt{(\log m)/2}$ ($x>1$) and integrating (with $\E_g A_g\lesssim m$) gives, for large $C_1$,
\begin{align*}
 \E_g[A_g\one_{\{Z_g>x\}}]&\lesssim m^3 e^{-cx^2\log m},\\
 \E_g[(1+Z_g)A_g]&\lesssim m,\qquad
 \E_g[(1+Z_g)A_g\one_{\{Z_g>C_1\}}]\le m^{-20}.
\end{align*}
Combining with \eqref{eq:bad} on $\{Z_v>C_1\}$ and $\{Z_v\le C_1,\,Z_g>C_1\}$ completes \eqref{eq:normal}.

For the $\sqrt{1+\rho_{jk}}$ part of \eqref{eq:pair}, Lemma~\ref{lem:sector} and $\Lambda(g)^2=Z_g^2\log m$ bound its expected contribution by
\[
 \frac{C\sqrt{1-s}(\log m)^{3/2}}s\,
 \E[Z_v Z_g^2\one_{\{0<\sgnmax(Y(t))\le w_s/2\}}] .
\]
On $\mathcal B^c$, \eqref{eq:forward} bounds this expectation by $C\{T_s^\sigma(t)-T_s^\sigma(t+w_s)\}$.

On $\mathcal B$ we need a bound of order $w_s$ to compensate for the factor $1/s$ above. For $s>1/2$, \eqref{eq:bad} gives this directly since $m^{-20}\lesssim w_s$. For $s\le1/2$ the strip can be arbitrarily narrow. We therefore average over $[t,t+b]$ ($b\ge R_*$) following He and Cheng~\citeyearpar[(7.36)--(7.38)]{He}. Conditioning on the chosen group, $g$, and $(A_j)$, let $I_b=\{u\in[t,t+b]:0<\sgnmax(Y(u))\le w_s/2\}$. Since $-\pp_u Y_j\ge3/4$, Berry--Esseen on the other group ($\delta\le R_*\le b$) gives
\begin{align*}
 |I_b|&\le C(b\wedge w_s),\\
 \Prb_{\rm other}(I_b\ne\emptyset)
 &\le\sum_{j=1}^m\Prb_{\rm other}\!\left(M_{sj}+\sqrt s\,u_j^\top g-A_j\in[t-R_*,t+b+w_s/2+R_*]\right)
 \lesssim m(b+w_s),\\
 \E_{\rm other}\frac{|I_b|}{b}
 &\lesssim m(b+w_s)\min(1,w_s/b)\lesssim m w_s ,
\end{align*}
so \eqref{eq:bad} gives the required $O(w_s)$ bound after averaging over the chosen group and the Gaussian vector.

The factor $w_s$ reduces the singularity in the strip estimate to the same order as that in the bound for a single normal direction. Summing over groups and using \eqref{eq:normal}, $\E Q(Y(u))=-\pp_u T_s^\sigma(u)$, and $w_s(\log m)^{3/2}/s=2\log m/\sqrt s$,
\begin{align*}
 &\frac1b\int_t^{t+b}\E|M_s^\top\nabla Q(Y(u))|\dd u\\*
 &\qquad\lesssim\frac{\sqrt{1-s}\log m}{\sqrt s}
 \left(1-\pp_t\av_bT_s^\sigma(t)
     +\frac{\av_bT_s^\sigma(t)-\av_bT_s^\sigma(t+w_s)}{w_s}\right).
\end{align*}
Inserting into \eqref{eq:drift} with $\delta e_s\lesssim k_s$ yields \eqref{eq:trans} on every open smooth piece.

To pass from the differential inequality to an integrated bound, it remains to justify the endpoints. Since $0\le T_s^\sigma\le1$,
\[
 0\le-\pp_t\av_bT_s^\sigma(t)\le\frac1b,\qquad 0\le\frac{\av_bT_s^\sigma(t)-\av_bT_s^\sigma(t+w_s)}{w_s}\le\frac1b\qquad(w_s>0),
\]
so along a threshold moving at speed at most $2k_s$, the chain rule adds at most $2k_s/b$. Integrating over compact subintervals (splitting at $1/2$ and any jump of $k_s$) and passing to the endpoints by joint continuity and $\int_0^1 k_s\dd s<\infty$ completes the proof.
\end{proof}

\section{Cancellation on the intermediate interval}\label{sec:middle}

The preceding argument compares tails on the two outer intervals. If $s_-<s_+$, we still have to compare the original smoothed tails at the two intervening endpoints. Here $s\le1/2$, so the choice $\varpi_s a_s^3=1$ in \eqref{eq:path} keeps the third moments of the row sum constant. This cancellation lets us work with a fourth-order remainder over a very short interval.

\begin{proposition}[Comparison across the intermediate interval]\label{prop:gap}
The original smoothed tails satisfy \eqref{eq:gap} in Lemma~\ref{lem:path}.
\end{proposition}
\begin{proof}
If $s_-=s_+$ there is nothing to prove. Assume $s_-=h^2m^6<s_+=m^{-6}$. We work in the range of $\Omega$ as in \citet[(3.1)]{He}. We use the endpoints of \citet[Appendix~G]{CCKK} and adapt the fourth-derivative estimates there and in \citet[Appendix~B, especially (B.9) and (B.21)]{He}. The latter paper uses endpoints $h^2m^8$ and $m^{-8}$ in (4.6a) and (6.1).

For every $w\in\ker\Omega$, $\sum_i\E(w^\top\eta_i)^2=0$. Applying this identity to a basis gives $\eta_i\in\operatorname{range}(U)$ almost surely for all $i$. The left inverse $(U^\top U)^{-1}U^\top$ therefore gives independent centered $\zeta_i\in\R^r$ with
\[
 \eta_i=U\zeta_i,\qquad \sn{U\zeta_i}\le\delta,\qquad
 \sum_i\E\zeta_i\zeta_i^\top=I_r .
\]
For each fixed array this left inverse is bounded, so $\E|\zeta_i|^4<\infty$. No bound on its operator norm enters the estimates below.

For $a=(1-s)^{-1}$, put $Z_0=a\sum_i B_i\zeta_i$, $Z=Z_0+\sqrt s\,g$, $F(z)=1-f_h(Uz-t\one)$, and $T_s(t)=\E F(Z)$.

\pdfbookmark[2]{An exact fourth-order remainder}{fourth}
Let $\zeta'=(\zeta_i')_i$ and $\zeta''=(\zeta_i'')_i$ be independent copies of $(\zeta_i)_i$, independent of the rows, the Bernoulli variables $B_i$, and $g$. For $0\le u\le a$ and $w\in\{\zeta',\zeta''\}$, set
\[
 d_i(u)=u\zeta_i'-aB_i\zeta_i,\qquad
 L_s(u,w)=\sum_i\E D_{w_i}^2D_{\zeta_i'}^2 F(Z+d_i(u)).
\]
Since the cubic term cancels, applying \citet[Lemma~18, (7)]{GZ} at time $2s$ (with $F\in C_b^4(\R^r)$, $u=az$, and coefficients $2(1-s)^5a^4/4=(1-s)/2$ and $2(1-s)^2a^4/4=a^2/2$) gives
\begin{equation}\label{eq:four}
 \pp_sT_s(t)=\int_0^1\left\{
 \frac{(1-s)(1-z)}2 L_s(az,\zeta'')
 +\frac{a^2z(1-z)^2}2 L_s(az,\zeta')\right\}\dd z
\end{equation}
(matching~\citealp[Lemma~B.1, (B.7)--(B.9)]{CCKK} at $\varepsilon=0$, $\gamma(s)=(1-s)^{-1}$). Here $a\le2$, $\sn{Ud_i(u)}\le4\delta$, and all shifts and directions are independent of $g$.

\pdfbookmark[2]{Nearly parallel normals}{parallel}
Let $\nu_{jk}=\sqrt{1-\rho_{jk}^2}$. When two normals are nearly parallel or opposite, $\nu_{jk}$ is small. We will combine two derivative bounds with opposite dependences on this quantity. With $\pi_j$ at $Uz-t\one$, set $W_j(z)=\pi_0\pi_j$ and $W_{jk}(z)=\pi_0\pi_j\pi_k$. Since $\sn{U(aB_i\zeta_i)}\le2\delta$ and $\Cov(Z_0)=(1-s)I_r$ ($1-s\ge1/2$), \citet[Lemma~G.1, (G.3)]{CCKK} at $h=A\delta$ (large $A$) yields, uniformly in $t$ and deterministic $y\in\R^r$ (hence conditionally on $g$ at $y=\sqrt s\,g$),
\begin{equation}\label{eq:local}
 \E W_j(Z_0+y)\lesssim h,\qquad
 \E W_{jk}(Z_0+y)\lesssim h^2/\nu_{jk}
 \quad(\nu_{jk}>0).
\end{equation}

The factor $1/\nu_{jk}$ in \eqref{eq:local} must be offset before we sum over pairs. For $v\in\R^r$ let $\tilde v=Uv$, so $\tilde v_j=u_j^\top v$. Then $D_v F=h^{-1}\sum_j \tilde v_j W_j$, and $hD_v W_j=\tilde v_j W_j-2\sum_k \tilde v_k W_{jk}$. Pairing off-diagonal terms as in~\citet[(G.4)--(G.5)]{CCKK} gives
\begin{equation}\label{eq:angle}
 \begin{aligned}
 D_v^2 F&=h^{-1}\sum_{j=1}^m \tilde v_j^2 D_{u_j}W_j
       -2h^{-2}\sum_{j<k}B_{jk}(v)W_{jk},\\
 B_{jk}(v)&=2\tilde v_j\tilde v_k-\rho_{jk}(\tilde v_j^2+\tilde v_k^2).
 \end{aligned}
\end{equation}
If $\nu_{jk}=0$, then $B_{jk}=0$. Otherwise, take $\epsilon=1$ if $\rho_{jk}\ge0$ and $\epsilon=-1$ if $\rho_{jk}<0$. With $c=1-|\rho_{jk}|$ and the unit vector $e=(u_j-\epsilon u_k)/\sqrt{2c}$, the identity in \citet[(G.9)]{CCKK} and $\sum_i\E\zeta_i'(\zeta_i')^\top=I_r$ yield
\begin{align*}
 B_{jk}(v)&=\epsilon c\{(u_j^\top v)^2+(u_k^\top v)^2-2(e^\top v)^2\},\\
 \sum_i\E|B_{jk}(\zeta_i')|&\le4c\le4\nu_{jk}^2,\qquad
 |B_{jk}(\zeta_i')|\le4\delta^2 .
\end{align*}

We insert \eqref{eq:angle} with $v=\zeta_i'$ into $L_s(u,w)$. The shift $d_i(u)$ may depend on both $Z_0$ and the copies. We keep it in the argument of every derivative.

For a pair with $\nu_{jk}>0$, direct differentiation at the shifted point using \eqref{eq:softder} gives $|D_{w_i}^2 W_{jk}|\lesssim(\delta/h)^2W_{jk}$. For a second bound, condition on all rows, Bernoulli variables and copies. Integrating twice by parts in $g$ gives \citep[proofs of Lemmas~B.2 and~G.2]{CCKK}
\[
 \E_g D_{w_i}^2 W_{jk}(Z+d_i(u))
 =s^{-1}\E_g\!\left[\{(g^\top w_i)^2-|w_i|^2\}W_{jk}(Z+d_i(u))\right].
\]
Only after taking absolute values do we use $W_{jk}(Z+d_i(u))\lesssim W_{jk}(Z)$, since each $\pi_\ell$ changes by a factor at most $e^{8\delta/h}$. The copies are independent of $(Z_0,g)$, so $\sum_i\E[(g^\top w_i)^2+|w_i|^2\mid g,Z_0]=|g|^2+r$. For the first estimate below we sum the bounds on $\E|B_{jk}(\zeta_i')|$. For the second we use $|B_{jk}(\zeta_i')|\le4\delta^2$ and the two integrations by parts. Applying \eqref{eq:local} at the unshifted points and taking the geometric mean yields
\begin{align*}
 \left|\sum_i\E\big[B_{jk}(\zeta_i')D_{w_i}^2 W_{jk}(Z+d_i(u))\big]\right|
 &\lesssim(\delta/h)^2\sum_i\E|B_{jk}(\zeta_i')|\,\E W_{jk}(Z)
 \lesssim\delta^2\nu_{jk},\\*
 \left|\sum_i\E\big[B_{jk}(\zeta_i')D_{w_i}^2 W_{jk}(Z+d_i(u))\big]\right|
 &\lesssim\frac{\delta^2}{s}\E[(|g|^2+r)W_{jk}(Z)]
 \lesssim\frac{\delta^2 h^2 r}{s\nu_{jk}},\\*
 h^{-2}\min\left\{\delta^2\nu_{jk},\,\frac{\delta^2 h^2 r}{s\nu_{jk}}\right\}
 &\le\frac{\delta^2\sqrt r}{h\sqrt s}.
\end{align*}
For the sum over $j$ in \eqref{eq:angle}, three Gaussian integrations by parts at the shifted point replace $D_{u_j}D_{w_i}^2$ by $s^{-3/2}[(u_j^\top g)\{(g^\top w_i)^2-|w_i|^2\}-2(u_j^\top w_i)(g^\top w_i)]$.

After taking absolute values we use $W_j(Z+d_i(u))\lesssim W_j(Z)$. Combining $(u_j^\top\zeta_i')^2\le\delta^2$, $\sum_i\E[|(u_j^\top w_i)(g^\top w_i)|\mid g,Z_0]\le|g|$, $\E_g|u_j^\top g|^2=1$, $\E_g|g|^4=r(r+2)$, and \eqref{eq:local}, we bound the contribution of each $j$ by
\[
 \frac{C\delta^2}{hs^{3/2}}\E\!\left[W_j(Z)\{|u_j^\top g|(|g|^2+r)+2|g|\}\right]
 \lesssim\frac{\delta^2 r}{s^{3/2}}.
\]

Summing over $m$ coordinates and at most $m^2/2$ pairs and integrating \eqref{eq:four} over $z\in[0,1]$ and $s\in[s_-,s_+]$ (with $r\le m$, $h=A\delta$) yields
\begin{align*}
 \sup_t|T_{s_+}(t)-T_{s_-}(t)|
 &\lesssim\delta^2\int_{h^2m^6}^{m^{-6}}
 \left(\frac{mr}{s^{3/2}}+\frac{m^2\sqrt r}{h\sqrt s}\right)\dd s\\
 &\lesssim\delta^2\left(\frac{mr}{hm^3}+\frac{m^2\sqrt r}{hm^3}\right)
 =\frac{\delta^2}h\left(\frac{r}{m^2}+\frac{\sqrt r}{m}\right)
 \lesssim\delta .
\end{align*}
This proves \eqref{eq:gap}. Together with Lemma~\ref{lem:drift} and Proposition~\ref{prop:trans}, it completes the proof of Lemma~\ref{lem:path} and hence of Lemma~\ref{lem:sum}.
\end{proof}

\section{Coverage and width from Gaussian approximation}\label{app:rectangle}

Remark~\ref{rem:moment-bounds} compares two procedures. We first invert the original test and bound the widths of the resulting intervals. We then determine how much additional width suffices for coverage at every sample size. We then compare Gaussian multiplier intervals for bounded observations and give the quantile calculations used in Remark~\ref{rem:prob-to-width}. Throughout this appendix,
\[
 F_R(t)=\Prb(\sn{G_R}\le t),\qquad
 g_R=\E\sn{G_R},\qquad c_R=c_R(p).
\]

\pdfbookmark[2]{Intervals from a two-sided bootstrap test}{winsor}
For finite $q$, consider the two-sided test of \citet[(11)--(15), (25)--(26)]{Free} without contamination. We use fixed $\lambda,\lambda'>0$ and winsorization fractions $\lambda\log(dn)/n$ for the means and $\lambda'\log(d^2n)/n$ for the covariance matrix. Both are computed from the original sample.

To invert the test, subtract a candidate mean vector from every observation. The winsorized means shift by the same amount, while the estimated standard deviations and correlations are unchanged. Thus, whenever all the estimated standard deviations are positive, the set of candidate mean vectors that the test does not reject is $J=\prod_{j=1}^d J_j$, where
\[
 J_j=\left[\widehat\mu_j\pm\frac{\widehat\sigma_j c_{\hR}}{\sqrt n}\right],
 \qquad 1\le j\le d.
\]
If any estimated standard deviation vanishes, exact inversion leaves only the corresponding coordinates unrestricted. In this case we take $J=\R^d$.

At the true mean, invariance under positive coordinatewise rescaling lets us apply Theorem~5.1(1) of \citet{Free} to the standardized observations with $m=q$, $b_1=1$ and $b_2=K^{1/q}$. Under the dimension condition of that theorem, their Lemma~B.1, (B.4), bounds the probability of a zero estimated standard deviation by $24/n$ for large $n$. Our convention changes coverage by at most this amount. Their rejection probability bound (28) therefore gives
\[
 \sup_{P\in\mathcal P}\left|\Prb_P(\mu\in J)-p\right|=o(1)
 \quad\text{if}\quad
 \log d=o\left(n^{(q-2)/(5q-2)}\right).
\]
Proposition~\ref{prop:rect} gives the corresponding width bound. For $2<q\le4$ it extends both guarantees to a larger dimension range.

For the finite-sample adjustment we must account for two errors. The distribution of the maximum error of the estimated means is approximated by a Gaussian distribution. The critical value and the standard deviations in the interval widths are themselves estimated. To keep track of the two contributions, write
\[
 D=\left(\frac{\log(2nd)}n\right)^{1-2/(q\wedge4)},\qquad
 U=\log(2nd)\left(\frac{\log(2nd)}n\right)^{1/2-1/q},\qquad E=U+\sqrt{D\log(2d)}.
\]
The first contribution to the width bound is of order $U$, by \eqref{eq:increment}. The second is of order $\sqrt{D\log(2d)}$. We denote the resulting adjusted intervals by $I$. For bounded observations ($q=\infty$) the adjusted rule uses the ordinary sample means and covariance matrix.

\begin{proposition}[Width and coverage via Gaussian approximation]\leavevmode\label{prop:rect}
Fix $\lambda,\lambda'>0$. The following bounds are uniform over $\mathcal P$, with constants depending only on $p,q,K,\lambda,\lambda'$.

For finite $q$, the unadjusted intervals $J$ of Remark~\ref{rem:moment-bounds} satisfy, for all sufficiently large $n$ in the range $\log d=o(n^{(q-2)/(5q-2)})$ of \citet[Theorem~5.1(1)]{Free},
\[
 \sup_{P\in\mathcal P}\Prb_P\{|W_P(J)-c_R|>C\sqrt{D\log(2d)}\}\le(2nd)^{-3}.
\]
For $2<q\le4$ and $\log d=o(n^{(q-2)/(3q-2)})$, we have, for all sufficiently large $n$,
\begin{align*}
 \sup_{P\in\mathcal P}|\Prb_P(\mu\in J)-p|&\le CU+(2nd)^{-3}=o(1),\\
 \sup_{P\in\mathcal P}\Prb_P\{|W_P(J)-c_R|>C\rate\}&\le(2nd)^{-3} .
\end{align*}

For $2<q\le\infty$, there are constants $C_0,C_1>0$ depending only on $p,q,K,\lambda,\lambda'$ such that the adjusted rule $I=\prod_j I_j$ defined below satisfies
\[
 \inf_{P\in\cP}\Prb_P(\mu\in I)\ge p\qquad(n\ge1,\ d\ge2),
\]
and, whenever $E=o(1)$, for all sufficiently large $n$,
\[
 \sup_{P\in\cP}\Prb_P\{W_P>c_R+C_1 E\}\le(2nd)^{-3} .
\]
For $E=o(1)$ it suffices that $\log d=o(n^{(q-2)/(3q-2)})$ for $q<\infty$ and $\log d=o(n^{1/3})$ for $q=\infty$.
\end{proposition}

\begin{proof}
For the adjusted rule we return $\R^d$ if $n<48$ or $E$ exceeds a sufficiently small constant. These two restrictions apply only to $I$. In every range asserted for $J$, $E=o(1)$ as verified below, so all the estimates for the centers and the covariance matrix apply to $J$ for large $n$.

For finite $q$ and fraction $u$, winsorize each column at ranks $\lceil nu\rceil$ and $\lfloor n(1-u)\rfloor+1$. With $u=\lambda\log(dn)/n$, the column averages give $\widehat\mu_j$. Starting again from the original observations, use $u=\lambda'\log(d^2n)/n$ and center the resulting columns at their own averages to form $\widehat\Sigma$ with divisor $n$. These are the estimators in \citet[(12)--(14)]{Free} with $\lambda_2=\lambda$ and $\lambda'_2=\lambda'$. For $q=\infty$ use ordinary sample means and the sample covariance with divisor $n$. Since $\log(d^2n)/n\le2\log(2nd)/n$, smallness of $E$ ensures that both fractions lie in $(0,1/2)$ and
\[
 (2\lambda'+7+\sqrt{49+28\lambda'})\log(d^2n)/n<1 .
\]
Set $\widehat\sigma_j=\sqrt{\widehat\Sigma_{jj}}$. We return $\R^d$ if any $\widehat\sigma_j=0$. Otherwise let $\hR$ be the correlation matrix obtained from $\widehat\Sigma$ and put
\[
 I_j=\left[\widehat\mu_j\pm\frac{\widehat\sigma_j}{\sqrt n}(c_{\hR}+C_0E)\right],
 \qquad j\le d.
\]

For finite $q$, $J$ uses the same estimators with no addition to $c_{\hR}$.

We first bound the distributional error for the centers. Put $T=\max_j\sqrt n\,|\widehat\mu_j-\mu_j|/\sigma_j$. For a constant $A$ depending only on the parameters in the statement, we claim that
\[
 \sup_{x\in\R}\big|\Prb_P(T\le x)-F_R(x)\big|\le AU .
\]
For $2<q\le4$, \citet[Theorem~B.1, (B.4)--(B.5)]{Barrier} with no contamination, $b_1=1$ and $b_2=K^{1/q}$ gives an error of at most $Cn^{-1/2+1/q}\{\log(2nd)\}^{3/2-1/q}=CU$.

For $4<q<\infty$ we apply the substitution proposed in \citet[Section~1.5]{He} to the bound for sums of bounded random vectors in \citet[Lemma~B.2 and footnote~7 after Theorem~4.1]{Barrier}.

We need a two-sided estimate, so we append the negatives of all coordinates and use $\lambda\log(dn)/\log(2nd)\in[\lambda/2,\lambda]$ in dimension $2d$ as in \citet[Lemma~B.4]{Barrier}. This leaves the ranks used for winsorization unchanged. The two ranks sum to $n+1$, so negation interchanges the endpoints up to sign. For $\log(2nd)/n$ sufficiently small, conditions (B.8) and (B.25) there hold in both dimensions. By (B.6)--(B.10) the probabilities specifying the two tail quantiles are comparable to $\log(dn)/n$ uniformly over $[\lambda/2,\lambda]$. The moment bound therefore puts the population quantiles used for clipping in $[-C\{n/\log(dn)\}^{1/q},C\{n/\log(dn)\}^{1/q}]$.

By (B.11)--(B.16) and (B.27) in \citet{Barrier}, the two resulting clipped sums bound the scaled winsorized means from above and below except on an event of probability at most $4/n$. For each sum, (B.17) bounds the difference of each marginal variance from one by $C\{\log(dn)/n\}^{1-2/q}$. Thus these variances are at least $1/2$ and, before division by $\sqrt n$, the centered and standardized summands are bounded in maximum norm by $C'\{n/\log(dn)\}^{1/q}$.

Applying \citet[(1.3)]{He} to each sum and retaining the bias and covariance terms in (B.5) of \citet{Barrier} gives
\begin{align*}
 &\sup_{x\in\R}\big|\Prb_P(T\le x)-F_R(x)\big|\\
 &\quad\lesssim\frac{\{n/\log(dn)\}^{1/q}\log^{3/2}(2d)}{\sqrt n}+\sqrt{n\log d}\left(\frac{\log(2nd)}n\right)^{1-1/q}\\
 &\qquad\quad+(\log d)\left(\frac{\log(2nd)}n\right)^{1/2-1/q}+n^{-1}\\
 &\quad\lesssim n^{-1/2+1/q}\{\log(2nd)\}^{3/2-1/q}+U\lesssim U .
\end{align*}
For $q=\infty$, \citet[(1.3)]{He} directly yields $CK\log^{3/2}(2d)/\sqrt n\le CKU$.

We next show that
\[
 \mathcal G_Z=
 \left\{\max_{j,k}|(\widehat\Sigma_Z)_{jk}-R_{jk}|\le C_\Sigma D\right\}
 \quad\text{satisfies}\quad \Prb_P(\mathcal G_Z^c)\le(2nd)^{-3} ,
\]
where $\widehat\Sigma_Z$ is the same estimator computed from the standardized sample. For $q=\infty$ this follows from Bernstein's inequality and a union bound, since $D=\sqrt{\log(2nd)/n}$.

For finite $q$, the failure probability $24/n$ in the covariance estimate we use is too large for the width guarantee. To improve it, we concatenate $k=d^6n^3$ independent copies of the sample in dimension $dk$ \citep[proof of Theorem~2.2]{Moderate} and apply Kock and Preinerstorfer~\citeyearpar[Theorem~3.1, (9)--(10)]{Robust} (also~\citealp[Lemma~B.1, (B.1), (B.3)]{Free}) with parameter $\lambda'/7$. The copies are used only in the proof.

Since $\log((dk)^2n)=7\log(d^2n)$, the winsorization fraction is still $\lambda'\log(d^2n)/n$. The left side of condition~(9) in dimension $dk$ reduces to
\[
  \left(2\lambda'/7+1+\sqrt{1+4\lambda'/7}\right)\frac{\log((dk)^2n)}n
  =(2\lambda'+7+\sqrt{49+28\lambda'})\frac{\log(d^2n)}n<1
\]
by the choice of the cutoff on $E$. Also $\log(dkn)\le7\log(2nd)$, so the bound in dimension $dk$ holds with threshold $C_\Sigma D$ for a suitable $C_\Sigma$.

Set $x=\Prb_P(\mathcal G_Z^c)$. The $k$ events that at least one entry in the corresponding diagonal block has error greater than $C_\Sigma D$ are independent. Their union implies failure for the full matrix. Thus
\[
 1-(1-x)^k\le\frac{24}{n}
 \implies kx\le-\log\!\left(1-\frac{24}{n}\right)\le\frac{48}{n}
 \implies x\le\frac{48}{nk}\le(2nd)^{-3}
\]
for $n\ge48$ and $d\ge2$.

The diagonal entries of $\widehat\Sigma_Z$ are $(\widehat\sigma_j/\sigma_j)^2$, and the correlation matrix is $\hR$ whenever they are positive. Set $e_0=C_\Sigma D$ and $v=4e_0$, shrinking the cap on $E$ so $e_0\le1/2$, $\max\{2\sqrt v,AU+(2nd)^{-3}\}\le(1-p)/2$, and \eqref{eq:increment} applies (using $(2nd)^{-3}\le\sqrt{D\log(2d)}$ and $\sqrt v\le C\sqrt{D\log(2d)}$). On $\mathcal G_Z$, $s_j=\widehat\sigma_j/\sigma_j$ satisfies
\[
 s_j\in[\sqrt{1-e_0},\sqrt{1+e_0}],\qquad
 |s_j-1|\le e_0,\qquad
 |\hR_{jk}-R_{jk}|\le\frac{2e_0}{1-e_0}\le 4e_0=v .
\]
The next comparison is deterministic in the two correlation matrices. Fix $\hR,R$ satisfying $|\hR_{jk}-R_{jk}|\le v$ for all $j,k$. Following the perturbation in the proof of \citet[Lemma~3.2]{DRZ}, add a common $N(0,v)$ variable to $(G_{\hR},-G_{\hR})$ and independent $N(0,v)$ variables to $(G_R,-G_R)$, all independent of the original vectors. Denote the two resulting maxima by $M_1$ and $M_2$, respectively. The marginal variances agree and the first vector has larger or equal off-diagonal covariances. By Slepian's inequality \citep[Comment~2, before (3)]{CCKanti}, passing to singular matrices via vanishing independent noise, $\Prb(M_1\le u)\ge\Prb(M_2\le u)$.

To quantify the effect of this perturbation at a fixed threshold, put $h=\sqrt{2v\log(2d)}$. For independent $Y\sim N(0,1)$ and $\xi\sim N(0,v)$, conditioning on $\xi$ gives the first bound below. For a downward crossing the same argument uses $(-\xi-h)_+$ in place of $(\xi-h)_+$. Summing over the $2d$ coordinates on each side and using $2d\exp\{-\log(2d)\}=1$ gives
\begin{align*}
 \Prb(Y\le x,\,Y+\xi>x+h)&\le\frac{\E(\xi-h)_+}{\sqrt{2\pi}}
 \le\frac{\sqrt v}{2\pi}e^{-h^2/(2v)},\\
 F_{\hR}(z+2h)&\ge\Prb(M_1\le z+h)-\sqrt v
 \ge\Prb(M_2\le z+h)-\sqrt v\ge F_R(z)-2\sqrt v .
\end{align*}
Setting $z=c_R(p+2\sqrt v)$, repeating the comparison with $\hR$ and $R$ interchanged, and invoking \eqref{eq:increment} yields
\[
 |c_{\hR}-c_R|\le C(\sqrt v+h)\le C'\sqrt{D\log(2d)}.
\]

We can now prove the width and coverage bounds for $J$. For finite $q$, the estimate $|s_j-1|\le e_0$ on $\mathcal G_Z$ and \eqref{eq:range} give
\[
 \max_{j\le d}|s_jc_{\hR}-c_R|
 \le2|c_{\hR}-c_R|+e_0c_R\le C\sqrt{D\log(2d)}=:r_0.
\]
In particular $|W_P(J)-c_R|\le r_0$ outside an event of probability at most $(2nd)^{-3}$. Whenever $E=o(1)$ this holds for all sufficiently large $n$, in particular in the range of \citet[Theorem~5.1(1)]{Free}.

A bound on the largest half-width alone would not suffice for coverage. Here every standardized half-width lies between $c_R-r_0$ and $c_R+r_0$. Thus, even though the centers and radii use the same observations,
\begin{align*}
 \Prb_P(T\le c_R-r_0)-(2nd)^{-3}
 &\le\Prb_P(\mu\in J)\\*
 &\le\Prb_P(T\le c_R+r_0)+(2nd)^{-3} .
\end{align*}
Applying the Gaussian anti-concentration inequality of \citet[Theorem~3(i)]{CCKanti} to $(G_R,-G_R)$ gives
\[
 F_R(c_R+r_0)-F_R(c_R-r_0)
 \le4r_0(g_R+1)\lesssim r_0\sqrt{\log(2d)}.
\]
Since $F_R(c_R)=p$, the Gaussian approximation for $T$ at the two deterministic thresholds yields
\begin{align*}
 |\Prb_P(\mu\in J)-p|
 &\le AU+Cr_0\sqrt{\log(2d)}+(2nd)^{-3}\\
 &\le C'(U+\sqrt D\log(2d))+(2nd)^{-3} .
\end{align*}
For $2<q\le4$, we have $\sqrt D=\{\log(2nd)/n\}^{1/2-1/q}$, so $\sqrt D\log(2d)\le U$ and $\sqrt{D\log(2d)}=\rate$. This proves both assertions for $J$ in the larger dimension range once we verify below that $E=o(1)$.

For the adjusted intervals, we need only a lower bound on the coverage probability. Since $1/2\le s_j\le2$, $c_R\lesssim_p\sqrt{\log(2d)}$, and $D\sqrt{\log(2d)}\le\sqrt{D\log(2d)}$ hold on $\mathcal G_Z$, we have, for a constant $B$ independent of $C_0$,
\[
 c_R+(C_0/2-B)E\le s_j(c_{\hR}+C_0E)\le c_R+(2C_0+B)E .
\]
We choose a deterministic threshold whose Gaussian probability covers both sources of error. By \eqref{eq:increment},
\[
 z=c_R(p+AU+(2nd)^{-3})\le c_R+C_p(A+1)E .
\]
Choosing $C_0/2-B\ge C_p(A+1)$ and applying the rectangle bound at $z$ (compare \citealp[Section~4.2]{Geom} and the argument after (1.9) in \citealp{He}) gives
\[
 \Prb_P(\mu\in I)\ge\Prb_P(T\le z)-\Prb_P(\mathcal G_Z^c)
 \ge F_R(z)-AU-(2nd)^{-3}=p ,
\]
and the upper bound gives $W_P\le c_R+C_1 E$ on $\mathcal G_Z$ ($C_1=2C_0+B$), with $\R^d$ covering $n<48$ or large $E$.

Finally, $\log(2nd)=\log(2d)+\log n$, so $U=n^{-1/2+1/q}\{\log(2nd)\}^{3/2-1/q}$ tends to zero if and only if
\[
 \log d=o\left(n^{(1/2-1/q)/(3/2-1/q)}\right),
 \qquad
 \frac{1/2-1/q}{3/2-1/q}=\begin{cases}(q-2)/(3q-2)<1/3,&q<\infty,\\ 1/3,&q=\infty.\end{cases}
\]
This condition also gives
\[
 \sqrt{D\log(2d)}\le\begin{cases}
 U/\sqrt{\log(2nd)},&q\le4,\\
 \{\log^3(2nd)/n\}^{1/4},&q>4,
 \end{cases}
 \quad\longrightarrow 0.
\]
Hence $E=o(1)$.
\end{proof}

The adjusted rule combines estimates of \citet{Barrier}, \citet{He} and \citet{Robust}. For bounded standardized observations the resulting sufficient exponent is $1/3$, compared with the optimal $1/2$ in \eqref{eq:threshold}. These sufficient conditions give no lower bound on the adjustment needed by a particular bootstrap procedure.

For finite $q$, the exponent $(q-2)/(3q-2)$ also arises in the study of uniform Gaussian approximation. For $2<q\le4$, \citet[Theorem~4.2]{Barrier} establishes Gaussian approximation over rectangles for studentized winsorized means in this range. His Theorem~3.1 shows that, for every finite $q>2$, the same dimension condition is necessary in his model for approximating the distribution of the one-sided maximum uniformly over all thresholds, even when the statistic may be chosen arbitrarily and may be randomized. For coordinatewise self-normalized sums with finite $q>2$, \citet[Theorem~2.1]{SZ} determine the sharp worst-case approximation error over rectangles.

\pdfbookmark[2]{Gaussian multiplier intervals}{multipliers}
The preceding argument used a bound uniform over all thresholds. We now examine what Gaussian multiplier procedures give for the fixed-level requirement in \eqref{eq:first}. In the first two comparisons we assume that the standardized observations are bounded.

Suppose that $\sn{Z_i}\le K$ almost surely and $\log^7(dn)=o(n)$. For the intervals of \citet[(2.15)]{BCCK}, equivariance under coordinatewise rescaling allows us to work in population standard deviation units. The population weights are then one and the estimated weights are $\widehat v_j^{-1/2}$, where $\widehat v_j=n^{-1}\sum_i(Z_{ij}-\bar Z_j)^2$. Bernstein's inequality and a union bound give, with probability tending to one uniformly in $P$,
\[
 \max_{j\le d}\{|\bar Z_j|+|\widehat v_j-1|\}
 \le C_K\sqrt{\log(2nd)/n}.
\]
We return $\R^d$ if any sample variance vanishes, an event of uniformly vanishing probability.

In the notation of \citet{BCCK}, conditions M and E.1 hold with $B_n=2K$, since $\E|Z_{ij}|^{2+k}\le K^k$ for $k=1,2$, $\E\exp(|Z_{ij}|/B_n)\le e^{1/2}<2$ and $(B_n^2\log^7(dn)/n)^{1/6}=o(1)$.

The sample mean has zero linearization error, and the estimated influence functions differ from the population influence functions by $-\bar Z$. On the event above, $|\widehat v_j^{-1/2}-1|\lesssim|\widehat v_j-1|$ for every $j$. Since $\log(2nd)\sqrt{\log(2nd)/n}=o(1)$, their conditions A and W follow. Their alternative condition E.2 involves a moment bound on the maximum absolute coordinate.

By their Theorems~2.5 and~2.6, the intervals have simultaneous coverage $p+o(1)$ and, with probability tending to one, $W_P\le(1+o(1))c_R(p+\eps_n)$ for some $\eps_n\downarrow0$. By \eqref{eq:increment} and \eqref{eq:range},
\[
 \frac{c_R(p+\eps_n)}{c_R}\le1+\frac{C_p\eps_n}{z_{\alpha/2}}=1+o(1),
\]
which proves \eqref{eq:first}.

For the same-sample multiplier intervals of \citet[Section~5.1]{Moderate}, we retain the boundedness assumption and now suppose only that $\log d=o(n^{1/3})$. The following argument for fixed $p$ uses their Theorems~2.3 and~3.2(1) and the comparison in their Remark~3.5.

Let $e_1,\ldots,e_n$ be independent standard normal variables independent of the observations, and write
\[
 V_j=\frac{\sum_i Z_{ij}}{(\sum_i Z_{ij}^2)^{1/2}},\qquad
 V_j^*=\frac{\sum_i e_i(X_{ij}-\bar X_j)}
 {(\sum_i(X_{ij}-\bar X_j)^2)^{1/2}},
\]
with $0/0=0$. Conditional on the sample, $V^*$ is Gaussian with the sample correlation matrix whenever all sample variances are positive. Denote the conditional $p$-quantile of $\sn{V^*}$ given the data by $\widehat c_p$. For $s_j^2=(n-1)^{-1}\sum_i(X_{ij}-\bar X_j)^2$, their intervals are
\[
 I_j=\left[\bar X_j\pm\frac{s_j}{\sqrt n}h_n(\widehat c_p)\right],
 \qquad h_n(x)=x\sqrt{\frac{n-1}{n-x^2}} .
\]
A conditional Gaussian union bound gives $\widehat c_p\le\sqrt{2\log(2d/(1-p))}<\sqrt n$ for large $n$. The identity $\sqrt n(\bar X_j-\mu_j)/s_j=h_n(V_j)$ for $s_j>0$ shows that $\{\mu\in I\}=\{\sn V\le\widehat c_p\}$.

If $s_j=0$, the interval is a singleton and $|V_j|$ equals zero if $\bar X_j=\mu_j$ and $\sqrt n$ otherwise. The equivalence therefore still holds.

The critical value and the observed maximum are computed from the same sample. To avoid conditioning on one of them, we compare both distributions at two deterministic thresholds. Set
\[
 \eta_n=\log^{3/2}(2nd)/\sqrt n+n^{-2},\qquad v_n=\eta_n^{1/3},
 \qquad x_\pm=c_R(p\pm v_n).
\]
Since $\eta_n=o(1)$, the Gaussian probabilities of exiting the two cubes of radii $x_\pm$ are at least $(1-p)/2$ for large $n$. Applying Theorem~3.2(1) of \citet{Moderate} at each cube with this lower bound and relative error tolerance $v_n/2$ gives, except on an event of probability $O_{p,K}(\eta_n/v_n^2)=O_{p,K}(v_n)$,
\[
 \left|\Prb(\sn{V^*}\le x_\pm\mid X_1,\ldots,X_n)-(p\pm v_n)\right|\le v_n/2 .
\]
The conditional distribution function is therefore below $p$ at $x_-$ and above $p$ at $x_+$, so $x_-\le\widehat c_p\le x_+$. At these same two thresholds their Theorem~2.3, applied to the $Z_i$, gives
\[
 \Prb_P(\sn V\le x_\pm)=p\pm v_n+O_{p,K}(\eta_n),
\]
since $g_R\le\sqrt{2\log(2d)}$ and $\log(2e\,nd/(1-p))\asymp_p \log(2nd)$. Consequently, without assuming independence between $V$ and $\widehat c_p$,
\begin{align*}
 \Prb_P(\sn V\le x_-)-Cv_n&\le\Prb_P(\mu\in I)\\
 &\le\Prb_P(\sn V\le x_+)+Cv_n ,
\end{align*}
so $\Prb_P(\mu\in I)=p+o(1)$ uniformly in $P$.

To pass from $\widehat c_p$ to the actual width, note that \eqref{eq:increment} gives $|\widehat c_p-c_R|\le C_pv_n$ on the same event. Here $\widehat v_j=n^{-1}\sum_i(Z_{ij}-\bar Z_j)^2$ satisfies the same Bernstein bound as in the first comparison. Using the formula for $h_n$ gives
\begin{align*}
 W_P(I)&=\frac{\widehat c_p}{\sqrt{1-\widehat c_p^2/n}}
           \max_{j\le d}\sqrt{\widehat v_j},\\
 |W_P(I)-c_R|&\le|\widehat c_p-c_R|
       +C\widehat c_p\left(\frac{\widehat c_p^2}{n}
                    +\max_{j\le d}|\widehat v_j-1|\right)\\
 &\lesssim_{p,K}v_n+\frac{\log^{3/2}(2d)}n+\sqrt{\frac{\log(2d)\log(2nd)}n}=o(1)
\end{align*}
with probability tending to one uniformly in $P$. This proves \eqref{eq:first} at a fixed confidence level without a separation condition on the correlations.

For comparison, under the assumptions of their Proposition~4.1, including a moment bound on the maximum absolute coordinate and $\max_{j\ne k}|R_{jk}|\le\rho_0<1$ for fixed $\rho_0$, \citet[Propositions~4.1--4.2]{Wu} obtain multiplier intervals satisfying
\[
 W_P\le(1+o_{\Prb}(1))\sqrt{2\log(2d/(1-p))}.
\]
This upper bound uses the same benchmark for all $R$.

Under weaker moment conditions, existing approaches include tests based on truncated means \citep{HDmean}, bootstrap intervals based on trimmed means \citep[Section~4.1]{Resende} and bootstrap inference for linear contrasts \citep[Proposition~7 and Remark~5]{GieTest}. For the identity map and the maximum norm, the last approach requires moments of the largest absolute centered coordinate. In our setting the moment bound applies separately to each coordinate.

\citet{ML} use sample splitting and partial standardization under conditions including variance decay. \citet[Section~5.3]{COSI} obtain miscoverage bounds without explicit dependence on dimension. Their radius bounds involve both the accuracy of a preliminary estimator and the expected maximum of the absolute standardized sample averages. Gaussian and bootstrap approximations and multiple testing under contamination are studied by \citet{Robust,RobTest}.

\pdfbookmark[2]{From probability to width}{quantiles}
We now justify the quantile calculation in Remark~\ref{rem:prob-to-width}. When $R=I_d$, we have $F_{I_d}(t)=(2\Phi(t)-1)^d$ for $t\ge0$. At the quantile $c=c_{I_d}(r)$, uniformly over $r\in[p/2,(1+p)/2]$,
\[
 2\{1-\Phi(c)\}=1-r^{1/d}\asymp_p d^{-1}.
\]
The normal tail bounds give $c\asymp_p\sqrt{\log(2d)}$ and $\varphi(c)\asymp_p \sqrt{\log(2d)}/d$. Differentiation therefore yields
\begin{align*}
 F'_{I_d}(c)
 &=2d\varphi(c)(2\Phi(c)-1)^{d-1}\\*
 &=2d\varphi(c)r^{1-1/d}\\*
 &\asymp_p\sqrt{\log(2d)} .
\end{align*}
Integrating the derivative of the quantile function gives, for sufficiently small $\eps>0$,
\[
 c_{I_d}(p+\eps)-c_{I_d}
 =\int_p^{p+\eps}\frac{\dd r}{F'_{I_d}(c_{I_d}(r))}
 \asymp_p\frac{\eps}{\sqrt{\log(2d)}}.
\]

To see how this calculation affects a confidence interval, consider a sum $S=\sum_{i=1}^N\xi_i$ as in Lemma~\ref{lem:sum}. In particular, the summands are independent and centered, $\sn{\xi_i}\le\delta$ almost surely, and $R=\Cov(S)$ has unit diagonal.

The Gaussian approximation results of \citet[Theorem~1]{CCKK} and \citet[Theorem~1.1]{He} give
\[
 \sup_{t\in\R}\left|\Prb(\sn S\le t)-F_R(t)\right|
 \le C\delta g_R\log(2d) .
\]
For a standardized sample mean with bounded coordinates one can take $\xi_i=Z_i/\sqrt n$ and $\delta=K/\sqrt n$. With $\eps_0=C\delta g_R\log(2d)<1-p$,
\begin{align*}
 \Prb\{\sn S\le c_R(p+\eps_0)\}
 &\ge F_R(c_R(p+\eps_0))-\eps_0\\
 &=p .
\end{align*}

Under independence, $g_{I_d}\asymp\sqrt{\log(2d)}$ by the normal tail bounds. In the common component example of Remark~\ref{rem:prob-to-width}, Jensen's inequality in $g_0$ and the Gaussian union bound give $g_{I_d}/\sqrt2\le g_R\lesssim\sqrt{\log(2d)}$. The uniform bound therefore prescribes probability adjustments of the same order in the two examples.

For $\delta \log^{3/2}(2d)\to0$, the preceding quantile calculation and the short interval bound in Remark~\ref{rem:prob-to-width} together with \eqref{eq:increment} give
\[
 c_R(p+\eps_0)-c_R\asymp_p
 \begin{cases}
 \delta \log(2d),&R=I_d,\\
 \delta \log^{3/2}(2d),&R_{jk}=1/2\ \text{for }j\ne k.
 \end{cases}
\]
These are the increases in the critical value obtained by using the uniform bound. A smaller increase may suffice if the approximation is more accurate near the critical value.

Under additional assumptions, sharper probability bounds are available. For instance, if the absolute pairwise correlations are bounded away from one and
\[
 \sum_i\E[\xi_{ij}\xi_{ik}\xi_{il}]=0 \qquad\text{for all }j,k,l,
\]
\citet[Theorem~1(ii)]{Gap} obtain a rectangle probability bound of order $\delta \log(2d)$. Related approaches to conservative bootstrap calibration include the multiplicative adjustment of \citet[Theorems~1--2]{Deng} and the additive adjustment of \citet[Theorem~2.4]{CCKK22}.

\section{Preliminary estimates and averages with random signs}\label{app:construction}

The preliminary estimates in Sections~\ref{sec:upper} and~\ref{sec:adaptive} serve different purposes. In Section~\ref{sec:upper} we need an accurate estimate of the Gaussian critical value. In Section~\ref{sec:adaptive} it suffices to estimate the scales within constant factors.

\begin{lemma}\label{lem:preliminary}
Suppose $\log(2nd)\le\kappa n$ with $\kappa$ sufficiently small. With probability at least $1-(2nd)^{-3}$, all $\widehat\sigma_j$ in Section~\ref{sec:upper} are positive and \eqref{eq:scale} holds. For finite $q$, on the same event at most $C\log(2nd)$ observations in each column satisfy $|Z_{ij}|>A/2$.
\end{lemma}
\begin{proof}
To apply Lemma~\ref{lem:emp} we need independent rows. The entries of a winsorized column depend on two order statistics of the whole column. We therefore compare it with a column clipped at fixed endpoints. For this comparison only, let
\[
 B=\begin{cases}
 (16Kn/\log(2nd))^{1/q},&q<\infty,\\
 K,&q=\infty,
 \end{cases}
 \qquad T_{ij}^{(B)}=[Z_{ij}]_{[-B,B]} .
\]
The choice of $B$ makes both the clipping error in $L^2$ and the sampling error $B\sqrt{\log(2nd)/n}$ of order at most $\eta=(\log(2nd)/n)^{1/2-1/q}$. Indeed, for finite $q$,
\[
 \|T_{ij}^{(B)}-Z_{ij}\|_2\le K^{1/2}B^{1-q/2}\lesssim\eta ,
\]
and for $q=\infty$ no entry changes. Write $s_{Bj}^2=\Var(T_{ij}^{(B)})$ and $R_B=\Corr(T_i^{(B)})$. The argument leading to \eqref{eq:pop} now gives
\begin{align*}
 \max_j\big\{|\E T_{ij}^{(B)}|+|s_{Bj}-1|\big\}&\lesssim\eta,\\
 |c_{R_B}-c_R|&\lesssim\sqrt{\log(2d)}\,\eta=\rate .
\end{align*}
In particular $s_{Bj}\ge1/2$ for small $\kappa$. Set
\[
 \xi_{ij}=\frac{T_{ij}^{(B)}-\E T_{ij}^{(B)}}{\sqrt n\,s_{Bj}},
 \qquad \delta_B=4B/\sqrt n .
\]
Then $\sn{\xi_i}\le\delta_B$ and $\Cov(\sum_i\xi_i)=R_B$.

Let $\check s_j$ be the sample standard deviation of column $j$ of $T^{(B)}$ (divisor $n$). Write $\check R$ for the sample correlation matrix when all $\check s_j>0$. In Lemma~\ref{lem:emp} with $N=n$ and $t=\log(2nd)$,
\[
 |v_j^\circ|=\frac{\check s_j}{s_{Bj}},\qquad
 |v_j-v_j^\circ|=\frac{|\bar T_j^{(B)}-\E T_{ij}^{(B)}|}{s_{Bj}},
 \qquad \delta_B\sqrt{\log(2nd)}\le C\eta\le C\kappa^{1/2-1/q}\le c_p
\]
for small $\kappa$. By \eqref{eq:emp} and the preceding bounds, with probability at least $1-(2nd)^{-5}$ we have $\min_j\check s_j\ge1/2$ and
\begin{equation}\label{eq:check}
 \max_j\big\{|\bar T_j^{(B)}|+|\check s_j-1|\big\}\lesssim\eta,\qquad
 |c_{\check R}-c_R|\le|c_{\check R}-c_{R_B}|+|c_{R_B}-c_R|\lesssim\rate .
\end{equation}

For $q=\infty$, $V_i=X_i$ and $T_i^{(B)}=Z_i$. Thus \eqref{eq:check} already proves the lemma. For finite $q$, we count the observations beyond two thresholds. The count at $B$ locates the empirical cutoffs. The count at $A/2$ controls the final averages in \eqref{eq:reuse}.

Write $\widetilde V_{ij}=(V_{ij}-\mu_j)/\sigma_j$ and $N_j(x)=\sum_i\one_{\{|Z_{ij}|>x\}}$. Markov's inequality and the binomial bound $\Prb\{N_j(x)\ge v\}\le(e\E N_j(x)/v)^v$ for $v>\E N_j(x)$ give
\begin{align*}
 \E N_j(B)&\le \log(2nd)/16,&
 \Prb\{N_j(B)\ge 2\log(2nd)\}&\le(e/32)^{2\log(2nd)}\le (2nd)^{-9/2},\\*
 \E N_j(A/2)&\le 2^q K\log(2d),&
 \Prb\{N_j(A/2)\ge C\log(2nd)\}&\le(e2^q K/C)^{C\log(2nd)}\le (2nd)^{-9/2}
\end{align*}
for large $C$. By a union bound over $j\le d$, except on an event of probability at most $2d(2nd)^{-9/2}$,
\begin{equation}\label{eq:counts}
 \max_j N_j(B)\le r,\qquad \max_j N_j(A/2)\le C \log(2nd) .
\end{equation}
On \eqref{eq:counts}, at most $r$ observations fall outside $[-B,B]$ in each standardized column. The order statistics of ranks $r+1$ and $n-r$ therefore lie in $[-B,B]$. Between these ranks neither rule changes an entry. Elsewhere both values belong to $[-B,B]$, so they differ by at most $2B$.

Let $v_j$ and $w_j$ now denote the centered columns of $\widetilde V$ and $T^{(B)}$, respectively, divided by $\sqrt n$. Their lengths are $\widehat\sigma_j/\sigma_j$ and $\check s_j$. Hence
\begin{align*}
 \max_j\left|\frac{\widehat\sigma_j}{\sigma_j}-\check s_j\right|
 &=\max_j\big||v_j|-|w_j|\big|
  \le\max_j|v_j-w_j|\\
 &\le\max_j\left(\frac1n\sum_i|\widetilde V_{ij}-T_{ij}^{(B)}|^2\right)^{1/2}
  \le 2B\sqrt{2r/n}\lesssim\eta ,
\end{align*}
and Cauchy--Schwarz gives $\max_j|(m_j-\mu_j)/\sigma_j-\bar T_j^{(B)}|\lesssim\eta$.

When both \eqref{eq:counts} and \eqref{eq:check} hold, $|w_j|=\check s_j\ge1/2$ and $|v_j|\ge1/2$ for small $\kappa$, so
\[
 \max_j\left|\frac{v_j}{|v_j|}-\frac{w_j}{|w_j|}\right|
 \le\max_j\frac{2|v_j-w_j|}{|w_j|}\le C\eta\le1/4 .
\]
The Gram matrices of the normalized columns $v_j/|v_j|$ and $w_j/|w_j|$ are $\hR$ and $\check R$, respectively. Thus \eqref{eq:lip} bounds $|c_{\hR}-c_{\check R}|$ by $C\sqrt{\log(2d)}\,\eta$. Together with \eqref{eq:check} this proves \eqref{eq:scale}. The total failure probability is at most
\[
 (2nd)^{-5}+2d(2nd)^{-9/2}\le (2nd)^{-3}.\qedhere
\]
\end{proof}

\begin{lemma}\label{lem:rough}
For $t\ge1$, the estimates $u_j,s_j$ based on the first $2t$ observations in Section~\ref{sec:adaptive} satisfy
\[
 \Prb_P(\mathcal E^c)\le3d e^{-t/(24K_0^2)},
\]
where $\mathcal E$ is the event in \eqref{eq:pilot}.
\end{lemma}
\begin{proof}
To locate the order statistic defining $s_j$, we need a lower bound on the probability of a moderate difference and an upper bound on the probability of a large one.

Let $Z,Z'$ be i.i.d.\ copies of a standardized coordinate and set $U=|Z-Z'|$, so $\E U^2=2$. By H\"older's inequality ($q<\infty$) or boundedness ($q=\infty$), followed by Jensen's and Cauchy--Schwarz inequalities,
\begin{align*}
 1&=\E Z^2\le
 \begin{cases}
 (\E|Z|)^{(q-2)/(q-1)}K^{1/(q-1)},&q<\infty,\\
 K\,\E|Z|,&q=\infty,
 \end{cases}\\
 K_0^{-1}&\le\E|Z|\le\E U\le a+\sqrt{2\Prb(U>a)}\qquad(a>0).
\end{align*}
Evaluating at $a=1/(4K_0)$ and applying Markov's inequality at $8K_0$ yield
\[
 \Prb\{U>1/(4K_0)\}\ge\frac9{32K_0^2},\qquad
 \Prb\{U>8K_0\}\le\frac1{32K_0^2}.
\]
In column $j$, the $t$ ratios $D_{ij}/\sigma_j$ are i.i.d.\ copies of $U$, and $\Prb_P(|X_{ij}-\mu_j|>2\sigma_j)\le1/4$. By the definitions of $s_j$ and $u_j$,
\begin{align*}
 \{s_j<\sigma_j/2\}
 &\subseteq\left\{\sum_{i=1}^t\one_{\{D_{ij}/\sigma_j>1/(4K_0)\}}<\frac{t}{8K_0^2}\right\},\\*
 \{s_j>16K_0^2\sigma_j\}
 &\subseteq\left\{\sum_{i=1}^t\one_{\{D_{ij}/\sigma_j>8K_0\}}\ge\frac{t}{8K_0^2}\right\},\\*
 \{|u_j-\mu_j|>2\sigma_j\}
 &\subseteq\left\{\sum_{i=1}^{2t}\one_{\{|X_{ij}-\mu_j|>2\sigma_j\}}\ge t\right\}.
\end{align*}
Binomial tail bounds (noting $1/(8K_0^2)=\frac49\cdot\frac9{32K_0^2}$) and Hoeffding's inequality give
\begin{align*}
 \Prb_P(s_j<\sigma_j/2)
 &\le\exp\!\left\{-\left(1-\tfrac49\right)^2\frac{9t}{64K_0^2}\right\}
  =e^{-25t/(576K_0^2)},\\
 \Prb_P(s_j>16K_0^2\sigma_j)
 &\le(e/4)^{t/(8K_0^2)},\qquad
 \Prb_P(|u_j-\mu_j|>2\sigma_j)\le e^{-t/4}.
\end{align*}
Summing over the columns gives
\begin{align*}
 \Prb_P(\mathcal E^c)
 &\le d\left\{e^{-t/4}+e^{-25t/(576K_0^2)}+(e/4)^{t/(8K_0^2)}\right\}
 \le 3d e^{-t/(24K_0^2)} .
\end{align*}
\end{proof}

\begin{lemma}\leavevmode\label{lem:variance}
Fix any realization of the first $2t$ observations in $\mathcal E$. Conditional on these observations, for each $1\le h\le J$, the maxima $T_h,U_h$ in the proof of Lemma~\ref{lem:cov} satisfy
\[
 \max\{\Var T_h,\Var U_h\}\le V_h .
\]
\end{lemma}
\begin{proof}
Write $Y=Y^{(h)}$ and $A=A_h$. For $F=T_h$ or $U_h$, let $F^{(i)}$ be the value of $F$ after replacing row $i$ and its sign, if present, by an independent copy. Let $j_*$ be the first maximizing coordinate for $F$. Evaluating $F^{(i)}$ at this same coordinate gives
\[
 (F-F^{(i)})_+\le m^{-1/2}(|Y_{ij_*}|+|Y'_{ij_*}|)
\]
as in the proof of the second bound in \citet[Theorem~11.1]{Book}.

The index $j_*$ may depend on all the original rows, so we bound their contribution by a maximum over columns. It is independent of the replacement rows, for which \eqref{eq:bias} gives $\E|Y'_{ij_*}|^2\le20$. By exchangeability of $F$ and $F^{(i)}$, the Efron--Stein inequality \citep{ES} in the replacement form of \citet[Proposition~1]{BLM} yields
\begin{align*}
 \Var F
 &\le\sum_i\E(F-F^{(i)})_+^2\\
 &\le 2\E\max_j m^{-1}\sum_iY_{ij}^2+40 .
\end{align*}
Since $|Y_{ij}|\le A$, convexity and \eqref{eq:bias} give $\E e^{Y_{ij}^2/A^2}\le1+20(e-1)/A^2$. Jensen's inequality and independence across rows now give
\begin{align*}
 \Var F
 &\le \frac{2A^2}{m}\log\!\left(\sum_j\prod_i\E e^{Y_{ij}^2/A^2}\right)+40\\
 &\le \frac{2A^2\log d}{m}+40(e-1)+40\le V_h .\qedhere
\end{align*}
\end{proof}

\section{Proofs of the two lemmas for the lower bound}\label{app:lowerdetails}

\begin{proof}[Proof of Lemma~\ref{lem:post}]
Conditional on $\mathcal D$, the interval $I_0$ is fixed. We compare the posterior distribution of $a$ with a normal distribution of variance one centered at the posterior mean. For this comparison we bound the difference between their scores. The auxiliary variables in $\mathcal D$ do not affect the posterior.

The score for one observation is $S_\theta(w)=\pp_\theta\log p_\theta(w)$, with $S_0(w)=w$. Differentiating $\E_\theta(W-\theta)=0$ yields $\E_\theta[(W-\theta)S_\theta(W)]=1$. Since $\Var_\theta W=1$ and $S_\theta(w)-(w-\theta)=O_v(|\theta|)$ at all three support points, the Fisher information satisfies
\[
 \mathcal I(\theta):=\E_\theta S_\theta(W)^2
 =1+\E_\theta\{S_\theta(W)-(W-\theta)\}^2=1+O_v(\theta^2).
\]

Up to an additive constant, the log posterior density of $a$ given $\mathcal D$ on $|x|<n^{1/4}$ is
\[
 \ell_{\mathcal D}(x)=n\ell_n(x/\sqrt n)+4\log(1-x^2/\sqrt n),\qquad
 \ell_n(u)=\frac1n\sum_{i=1}^n\log p_u(W_i).
\]
Let $\widehat a=\E[a\mid\mathcal D]$ denote the posterior mean and set $r_n(x)=1-x^2/\sqrt n$. For large $n$, the first three derivatives of $\log p_u(w)$ are uniformly bounded on $|u|\le n^{-1/4}$, and $\E_\theta\ell_n''(\theta)=-\mathcal I(\theta)$, so independence gives
\[
 \E_\theta|1+\ell_n''(\theta)|^2
 =(1-\mathcal I(\theta))^2+\Var_\theta(\ell_n''(\theta))
 \lesssim\theta^4+n^{-1}\lesssim n^{-1}.
\]
To pass from the second derivative at $\theta$ to a bound on the posterior score, we compare two draws from the posterior. Let $a'$ be an independent copy of $a$ conditionally on $\mathcal D$. The posterior mean minimizes mean squared error, so we can bound the expected posterior variance using $\sqrt n\,\bar W$, where $\bar W=n^{-1}\sum_iW_i$. This and the form of the prior give
\begin{align*}
 \E(a-a')^2&=2\E\Var(a\mid\mathcal D)\le2\E(a-\sqrt n\,\bar W)^2=2,\\
 \E r_n(a)^{-4}&=\E r_n(a')^{-4}=\frac{2}{\int_{-1}^1(1-u^2)^4\dd u}.
\end{align*}
For every $x$ between $a$ and $a'$, $r_n(x)\ge\min\{r_n(a),r_n(a')\}$ and $|\ell_n'''|\le C$, whence
\begin{align*}
 \ell_{\mathcal D}''(x)&=\ell_n''(x/\sqrt n)-\frac8{\sqrt n}\frac{1+x^2/\sqrt n}{r_n(x)^2},\\
 |1+\ell_{\mathcal D}''(x)|&\le |1+\ell_n''(\theta)|+\frac{C|a-a'|}{\sqrt n}
   +\frac{16}{\sqrt n}\{r_n(a)^{-2}+r_n(a')^{-2}\}.
\end{align*}
The posterior score has conditional mean zero because the density vanishes at both endpoints. In particular, $\E[\ell_{\mathcal D}'(a')\mid\mathcal D]=0$. Conditioning on $(a,\mathcal D)$ and applying Cauchy--Schwarz yields
\begin{equation}\label{eq:score}
 \begin{aligned}
 \E|a-\widehat a+\ell_{\mathcal D}'(a)|
 &\le \E|a+\ell_{\mathcal D}'(a)-a'-\ell_{\mathcal D}'(a')|\\
 &\le\|a-a'\|_2\left\|\sup_{a\wedge a'\le x\le a\vee a'}|1+\ell_{\mathcal D}''(x)|\right\|_2
 \lesssim n^{-1/2}.
 \end{aligned}
\end{equation}

Conditionally on $\mathcal D$, the density $q_{\mathcal D}(x)\propto\exp \ell_{\mathcal D}(x+\widehat a)$ on $|x+\widehat a|<n^{1/4}$ extends to a $C^1$ function on $\R$ with fourth-order endpoint zeros, so $\int_{\R}(f'q_{\mathcal D})'=0$ for every test function $f$ in~\citet[(6)]{Post}.

We apply the total variation bound in \citet[Lemma~6, (27)]{Post} to the conditional distribution of $a-\widehat a$ and $N(0,1)$ (see also \citealp[Corollary~3.4, (3.10) and Example~3.7]{Ernst} and \citealp[Example~2.4 and Lemma~3.3]{Stein}).

The normal density is symmetric and unimodal, so a centered interval maximizes its mass at a fixed length \citep[Appendix~B.1]{Kuch}. Hence
\begin{align*}
 \Prb(a\in I_0\mid\mathcal D)
 &\le\int_{I_0-\widehat a}\varphi(x)\dd x+\sqrt{\pi/8}\,\E[|a-\widehat a+\ell_{\mathcal D}'(a)|\mid\mathcal D]\\
 &\le F_0(|I_0|/2)+\sqrt{\pi/8}\,\E[|a-\widehat a+\ell_{\mathcal D}'(a)|\mid\mathcal D].
\end{align*}
Multiplying by $\one_D$, taking expectations, and inserting \eqref{eq:score} proves \eqref{eq:post}.
\end{proof}

\begin{proof}[Proof of Lemma~\ref{lem:shift}]
We first give two estimates used in both cases. The first bounds the increase in the Gaussian critical value due to the marks. For $g\sim N(0,1)$ and an independent random variable $T\ge0$,
\begin{equation}\label{eq:scalar}
 Q_p(|g|+T)\le z_{\alpha/2}+C_p\E T .
\end{equation}
Indeed, $F_0$ is Lipschitz with constant $F_0'(0+)$, so for $0\le x\le1$,
\[
 \Prb(|g|+T\le z_{\alpha/2}+x)=\E F_0(z_{\alpha/2}+x-T)\ge p+F_0'(z_{\alpha/2}+1)x-F_0'(0+)\E T ,
\]
which gives \eqref{eq:scalar} at $x=F_0'(0+)\E T/F_0'(z_{\alpha/2}+1)$ whenever $x\le1$. For larger finite $\E T$, Markov's inequality and a union bound give
\[
 Q_p(|g|+T)\le Q_{(1+p)/2}(|g|)+2\E T/(1-p)\le z_{\alpha/2}+C_p\E T .
\]

The second estimate lets us bound the probability of an event under an alternative by its probability under a reference distribution. Fix $\theta$ and write $\Prb_j$ for the distribution of the observations available to the classifier given $\theta$ and $J=j$. Under $\Prb_0$ the rows remain independent and only the distribution of the marks on marked rows changes. Suppose the likelihood ratio of this distribution under $\Prb_j$ relative to that under $\Prb_0$ is at most $4/\lambda$ per marked row.

Under both measures $N=\sum_i B_i\sim\operatorname{Bin}(n,\pi_n)$. The full likelihood ratio can therefore exceed $(4/\lambda)^{2n\pi_n}$ only if $N>2n\pi_n$. By \citet[Lemma~A.1, (41)]{VJ} and $\E_j 2^N=(1+\pi_n)^n\le e^{n\pi_n}$, with $c=2\log2-1>0$,
\begin{equation}\label{eq:change}
 \Prb_j(D)\le\Prb_j(N>2n\pi_n)+(4/\lambda)^{2n\pi_n}\Prb_0(D)
 \le e^{-cn\pi_n}+(4/\lambda)^{2n\pi_n}\Prb_0(D)
\end{equation}
for every event $D$ determined by these observations.

To see the size of the factor multiplying $\Prb_0(D)$, recall that eventually $\log(2nd)/n\le1$, giving $1\le h\le\log(e+\sqrt{\log(2d)}/z_{\alpha/2})$, $n\pi_n\to\infty$ uniformly, and, for sufficiently small fixed $\eps>0$,
\begin{equation}\label{eq:cost}
 2n\pi_n\log(4/\lambda)
 =2\eps\log(2nd)\left(2+\frac{\log(4/\eps^2)}h\right)
 \le\tfrac14(1/2-1/q)\log(2nd).
\end{equation}

\emph{Case $2d\ge n$.} Under $\Prb_0$ no coordinate is shifted. Conditional on the common mark $V_0$ on a marked row, their marks are independent with distribution $(1-\lambda)\delta_{V_0}+\lambda P_*$. Under $\Prb_j$ only the distribution of coordinate $j$ changes. Even with $V_0$ revealed, the likelihood ratio is bounded by
\[
 \frac{P_u(V_j)}{(1-\lambda)\one_{\{V_j=V_0\}}+\lambda P_*(V_j)}\le 4/\lambda .
\]
Apply \eqref{eq:change} with $D=\{\widehat J=j\}$ and average over $j$. Since $\sum_j\Prb_0(\widehat J=j)=1$, \eqref{eq:cost} and $2nd\le(2d)^2$ give
\begin{equation}\label{eq:identify}
 \frac1d\sum_{j=1}^d\Prb_j(\widehat J=j)
 \le e^{-cn\pi_n}+\frac{(2nd)^{(1/2-1/q)/4}}d
 \le e^{-cn\pi_n}+\frac{(2d)^{(1/2-1/q)/2}}d=o(1).
\end{equation}

We next bound the critical value. Under $\Prb_j$, conditioning on the common mark on a marked row gives $\Cov_j(BV_k,BV_l)=\pi_n(1-\lambda)^2\E V_0^2=\pi_n(1-\lambda)^2/2$ ($k\ne l$, $k,l\ne j$) and $\Cov_j(BV_k,BV_j)=\pi_n(1-\lambda)u\E V_0=0$. Together with \eqref{eq:shift} this gives, for independent standard normals $g,g_0,g_1,\ldots,g_d$,
\begin{equation}\label{eq:common}
 \sigma G_R\ \stackrel{\mathrm d}{=}\ g\one+\frac b{\sqrt2}Y,\qquad
 Y_j=g_j,\quad Y_k=(1-\lambda)g_0+\sqrt{2\lambda-\lambda^2}\,g_k
 \quad(k\ne j).
\end{equation}
Since each coordinate contains its own independent normal component with a nonzero coefficient, $R$ is positive definite.

We need the contribution of $Y$ to be small compared with $t$ and also to keep $c_R$ below $s$. From $\E\max_{k\le d}|g_k|\le\sqrt{2\log(2d)}$, \eqref{eq:marks}, \eqref{eq:shift}, and $2d\ge n$,
\begin{align*}
 \E\sn Y&\le\E(|g_j|+|g_0|)+\sqrt{2\lambda}\,\E\max_{k\le d}|g_k|
 \lesssim 1+\sqrt{\lambda\log(2d)},\\*
 \frac bt&=4\sqrt{\frac h{\eps\log(2d)}}=o(1),\qquad
 \frac{b\sqrt{\lambda\log(2d)}}t
 =4\sqrt{\eps h}\,e^{-h}\lesssim\sqrt\eps,\\*
 b\sqrt{\lambda\log(2d)}
 &=\rho\eps^{3/2-1/q}\frac{\rate}{h^{1/2-1/q}(e+\rate/s)}
 \le\rho\eps^{3/2-1/q}s .
\end{align*}
Here $b=o(1)$ uniformly. For finite $s\ge s_0$ we have $s-z_{\alpha/2}\ge(1-z_{\alpha/2}/s_0)s$. Thus, taking $\eps$ sufficiently small and then $n$ large, \eqref{eq:scalar} applied to $|g|+b\sn Y/\sqrt2$ in \eqref{eq:common} gives
\begin{equation}\label{eq:narrow}
 \sigma c_R\le z_{\alpha/2}+C_p b\{1+\sqrt{\lambda\log(2d)}\}
 \le\min\{z_{\alpha/2}+t/128,s\}.
\end{equation}
Hence $c_R\le s$ and $\sigma(c_R+r)\le z_{\alpha/2}+t/64<h_0$, so $\Prb_j(H>h_0)\le\beta$, proving both width bounds in \eqref{eq:testing}.

\emph{Case $2d<n$.} Here $\rate=o(1)$ by \eqref{eq:power}, so $h=1+o(1)$ and $t=o(1)$. We use an independent draw for each coordinate on each marked row. We first compare the alternatives with the distribution $\Prb_*$ under which all marks on such a row are independent with distribution $P_*$. For $\Prb_j$ only coordinate $j$ has distribution $P_u$. With $\Lambda_j=\prod_{i:B_i=1}\{P_u(V_{ij})/P_*(V_{ij})\}$ and $n\pi_n u^2=\eps\log(2d)/(16h)$,
\begin{align*}
 \sum_x\frac{(P_u(x)-P_*(x))^2}{P_*(x)}
 &=(\pi_n u^2-u)^2+2\pi_n^2u^4+(\pi_n u^2+u)^2
 =2u^2+4\pi_n^2u^4,\\
 \E_*\Lambda_j^2
 &=\{1+\pi_n(2u^2+4\pi_n^2u^4)\}^n
 \le\exp(Cn\pi_n u^2)\le (2d)^{C\eps}.
\end{align*}
By Cauchy--Schwarz as in Guntuboyina~\citeyearpar[Example~II.5, (12)]{Gunt}, followed by $e^x-1\le xe^x$ for $x\ge0$, we obtain for sufficiently small $\eps$ with $C\eps\le1/2$,
\begin{align*}
 \frac1d\sum_{j=1}^d\Prb_j(\widehat J=j)
 &=\frac1d+\frac1d\sum_{j=1}^d\E_*[(\Lambda_j-1)\one_{\{\widehat J=j\}}]\\
 &\le\frac1d+\frac1d\left(\sum_{j=1}^d\E_*(\Lambda_j-1)^2\right)^{1/2}
              \left(\sum_{j=1}^d\Prb_*(\widehat J=j)\right)^{1/2}\\
 &\le\frac1d+\sqrt{\frac{(2d)^{C\eps}-1}{d}}
 \le\frac12+\sqrt{\frac{C\eps\sqrt2\log(2d)}{\sqrt d}}\le\frac23 .
\end{align*}

Under $\Prb_j$, $\Cov_j(BV_k,BV_l)=0$ for $k\ne l$. Since $b\sqrt{\log(2d)}=4t\sqrt{h/\eps}$, \eqref{eq:scalar} gives, for independent standard normals $g,g_1,\ldots,g_d$,
\begin{align*}
 \sigma G_R&\ \stackrel{\mathrm d}{=}\ g\one+\tfrac b{\sqrt2}(g_k)_{k\le d},\\*
 \sigma c_R&\le z_{\alpha/2}+C_pb\sqrt{\log(2d)}\le z_{\alpha/2}+Ct<s_0 .
\end{align*}
The independent components make $R$ positive definite. In particular, $c_R\le s$ and enlarging $C$ to absorb $\sigma r\le t/128$ gives $\Prb_j(H>z_{\alpha/2}+Ct)\le\beta$.

This last bound need not control the probability of $H>h_0$, since $C$ can exceed $1/32$. We transfer the width constraint from a second distribution, $\Prb_0$, by \eqref{eq:change} (compare the likelihood ratio argument in \citealp[Appendix~B.4, (B.9)]{Kuch}). On each marked row under $\Prb_0$, all coordinates share one $P_*$ draw with probability $1-\lambda$ and draw independently from $P_*$ with probability $\lambda$. Then $\Var_0(X_k)=1$, $\Cov_0(BV_k,BV_l)=\pi_n(1-\lambda)/2$ for $k\ne l$, and the positive definite correlation matrix $R_0$ satisfies
\begin{align*}
 \sigma G_{R_0}&\ \stackrel{\mathrm d}{=}\
 \sqrt{1+(1-\lambda)b^2/2}\,g\one+b\sqrt{\lambda/2}\,(g_k)_{k\le d},\\*
 \sigma c_{R_0}
 &\le z_{\alpha/2}\sqrt{1+(1-\lambda)b^2/2}+C_pb\sqrt{\lambda\log(2d)}\\*
 &\le z_{\alpha/2}+C_p\{b^2+b\sqrt{\lambda\log(2d)}\}
 \le z_{\alpha/2}+t/128<s_0 ,
\end{align*}
by \eqref{eq:scalar}, $b\sqrt{\lambda\log(2d)}/t=4\sqrt{\eps h}\,e^{-h}$, and $b^2/t=4b\sqrt{h/(\eps\log(2d))}=o(1)$ (for small fixed $\eps$ and large $n$).

Thus the distribution of a single row under $\Prb_0$ belongs to $\mathcal P(s)$ with $\sigma(c_{R_0}+r)<h_0$, giving $\Prb_0(H>h_0)\le\beta$.

On any marked row, $\Prb_0$ assigns mass at least $\lambda\prod_k P_*(v_k)$, so the likelihood ratio for that row is at most $P_u(v_j)/\{\lambda P_*(v_j)\}\le4/\lambda$. By \eqref{eq:change}, \eqref{eq:cost}, $2nd<n^2$, and $\beta\le n^{-1/2+1/q}$,
\[
 \Prb_j(H>h_0)\le e^{-cn\pi_n}+(2nd)^{(1/2-1/q)/4}\beta
 \le e^{-cn\pi_n}+n^{-(1/2-1/q)/2}=o(1).
\]
Averaging over $(\theta,J)$ yields \eqref{eq:testing}.
\end{proof}

\paragraph{AI Statement.}
\pdfbookmark[1]{AI Statement}{ai.statement}During the preparation of this manuscript, the author used ChatGPT and Codex (OpenAI) for language editing, \LaTeX{} formatting, checking references, notation, cross-references, and derivations, and assisting with the organization of proofs; Google Gemini was also used to reorganize the manuscript and revise the exposition and presentation of derivations. The author reviewed and revised the manuscript and takes full responsibility for its content.

\begingroup
\hypersetup{urlcolor=black}
\renewcommand{\bibpreamble}{\pdfbookmark[1]{References}{bibliography}\noindent When a preprint, technical report or book manuscript is listed alongside a published work, locators refer to the indicated preprint, report or manuscript.\medskip}

\endgroup
\end{document}